\documentclass[11pt]{amsart}
\usepackage[a4paper,margin=28mm]{geometry}
\usepackage{amsmath,amssymb,amsthm,amscd,mathtools,mathrsfs}
\usepackage[dvipsnames]{xcolor}
\usepackage[colorlinks=true,linkcolor=blue,citecolor=blue,urlcolor=blue]{hyperref}
\usepackage{enumitem}
\newtheorem{theorem}{Theorem}[section]
\newtheorem{lemma}[theorem]{Lemma}
\newtheorem{proposition}[theorem]{Proposition}
\newtheorem{corollary}[theorem]{Corollary}
\newtheorem{maintheorem}{Theorem}

\theoremstyle{definition}
\newtheorem{definition}[theorem]{Definition}

\theoremstyle{remark}
\newtheorem{remark}[theorem]{Remark}
\numberwithin{equation}{section}
\newcommand{\id}{\operatorname{id}}
\newcommand{\N}{\mathbb N}
\newcommand{\Z}{\mathbb Z}
\newcommand{\Q}{\mathbb Q}
\newcommand{\R}{\mathbb R}
\newcommand{\C}{\mathbb C}
\newcommand{\T}{\mathbb T}
\newcommand{\PP}{\mathbb P}
\newcommand{\CP}{\mathbb {CP}}

\newcommand{\CB}{\mathcal B}
\newcommand{\CA}{\mathcal A}
\newcommand{\CG}{\mathcal G}
\newcommand{\CL}{\mathcal L}
\newcommand{\CV}{\mathcal V}
\newcommand{\CI}{\mathcal I}
\newcommand{\CJ}{\mathcal J}
\newcommand{\CM}{\mathcal M}
\newcommand{\eu}{e_{\mathbb{S}}}
\newcommand{\End}{\operatorname{End}}
\newcommand{\Hom}{\operatorname{Hom}}
\newcommand{\spn}{\operatorname{span}}
\newcommand{\rank}{\operatorname{rank}}
\newcommand{\rad}{\operatorname{rad}}
\newcommand{\Alt}{\operatorname{Alt}}
\newcommand{\Tr}{\operatorname{Tr}}
\newcommand{\diag}{\operatorname{diag}}
\newcommand{\GL}{\operatorname{GL}}
\newcommand{\U}{\operatorname{U}}
\newcommand{\PU}{\operatorname{PU}}
\newcommand{\Fr}{\operatorname{Fr}}
\newcommand{\height}{\operatorname{height}}
\newcommand{\Aut}{\operatorname{Aut}}
\newcommand{\Ad}{\operatorname{Ad}}
\newcommand{\covol}{\operatorname{covol}}

\title[Multiwindow Gabor frames on rational lattices and vector bundle embeddings]{Multiwindow Gabor frames on rational lattices and vector bundle embeddings}

\author{Rui Liu}
	
	\address{R. Liu:  School of Mathematical Sciences and LPMC, Nankai University,
Tianjin, 300071, PR China.}
  \email{ruiliu@nankai.edu.cn}

\author{Xin Ma}
	\address{X. Ma:  Institute for Advanced Study in Mathematics, Harbin Institute of Technology, Harbin, China, 150001}
\email{xma17@hit.edu.cn}

\author{Jianjing Pan}
\address{J. Pan: School of Mathematical Sciences and LPMC, Nankai University,
Tianjin, 300071, PR China.}
\email{jianjingpan@mail.nankai.edu.cn}

\author{Yuxuan Zheng}
\address{Y. Zheng: School of Mathematical Sciences and LPMC, Nankai University,
Tianjin, 300071, PR China.}
\email{yuxuanzheng@mail.nankai.edu.cn}

\date{\today}

\begin{document}
\begin{abstract}
In this paper, we study the existence problem of Gabor frames with windows in the Feichtinger algebra $S_0(G)$ over rational lattices in  second countable locally compact abelian groups $G$. Using the Heisenberg bimodule, we associate to each such lattice a pair of vector bundles $E,F$ and establish the equivalence between the existence of a $k$-window frame and the existence of a bundle embedding $E\hookrightarrow F^{\oplus k}$. In addition, we prove that a stable cohomotopy Euler class on $\mathbb P(E)$ is a complete obstruction to this embedding, which provides a topological characterization for the existence of multiwindows with a prescribed number.
Furthermore, for a locally compact second countable abelian group $G\cong\mathbb R^a\times G_0$ ($G_0$ contains a compact open subgroup) and its one rational lattice $\Lambda$, we obtain the minimum number $k_{\min}(\Lambda)$ of windows in $S_0(G)$ needed to generate a Gabor frame over $\Lambda$ is
\[
 k_{\min}(\Lambda)
=
\left\lceil \covol(\Lambda)+\frac{a}{Q}\right\rceil,
\]
where $Q=[\Lambda: \Lambda\cap\Lambda^\circ]^{1/2}$. The same minimum holds for Parseval frames. These results lead to Balian--Low type obstructions that depend on both lattice density and the Euclidean factor of $G$.
\end{abstract}
\maketitle
\tableofcontents

\section{Introduction}\label{sec:introduction}
 The structure theory of Gabor frames has long been a central topic in time-frequency analysis.
 Let $G$ be a second countable locally compact abelian
(LCA) group with dual group $\widehat G$. For $z = (x, \omega) \in G \times \widehat{G}$ and window function $g \in L^2(G)$, the translation operator $T_x$, modulation operator $M_\omega$, and time-frequency shift $\pi(z)$ are defined as
\[   T_x g(t) = g(x^{-1}t), \ \ \ \ 
    M_\omega g(t) = \omega(t)g(t), \ \ \ \ 
    \pi(z) g(t) = M_\omega T_x g(t) =\omega(t) g(x^{-1}t).
\]
Let $\Lambda$ be a lattice
in the time-frequency plane $G\times\widehat G$ and $g_1,\dots,g_k \in L^2(G)$, the associated \textit{multiwindow Gabor system} is defined as $\CG(g_1\dots,g_k; \Lambda) = \{\pi(\lambda) g_j : \lambda \in \Lambda,1\leq j\leq k\}$. Such a system is called a \textit{multiwindow Gabor frame} if there exist constants $0 < A \leq B < \infty$ such that
$$
A \|f\|_2^2 \leq \sum_{j=1}^k\sum_{\lambda \in \Lambda} |\langle f, \pi(\lambda) g_j \rangle|^2 \leq B \|f\|_2^2 \quad \text{for all } f \in L^2(G).
$$
The frame is Parseval when $A=B=1$.
 We consider windows in the Feichtinger algebra $S_0(G)$, which expresses joint time-frequency localization \cite{F,J}. 
A longstanding problem in Gabor analysis is to determine whether a given lattice admits a Gabor frame with a well-localized window.
Enstad \cite{E20} emphasized the resulting question of when a single $S_0(G)$ window, suffices for a given lattice. In our paper,
we give a necessary and sufficient criterion for this question on rational lattices.

The existence of windows in $L^2(G)$ is governed by lattice density. Bekka proved the Euclidean single-window result \cite[Theorem~4]{B04}, while Enstad's density theorem \cite[Theorem 5.6]{E22} states that a $k$-window Gabor frame exists if and only if $\operatorname{covol}(\Lambda)\le k$ . Requiring the windows to lie in $S_0(G)$ introduces further obstructions. At critical density, Enstad, Jakobsen, Luef, and Omland proved a Balian--Low theorem excluding a single $S_0(G)$ window whenever the identity component of $G$ is noncompact \cite[Theorem 1.5]{EJLO}. 

In noncommutative geometry, projective modules over noncommutative $C^*$-algebras serve as a noncommutative analogue of vector bundles over manifolds. Rieffel introduced the Heisenberg modules for LCA groups \cite{Rieffel}, and Luef established the correspondence between  Schwartz Gabor frames to generators of Heisenberg modules \cite{Luef}. The correspondence in LCA case was developed in \cite{JL,AE}. This framework has led to many results on such existence. Following Gröchenig's question concerning smooth windows at covolume less than one \cite{Gro11}, Jakobsen and Luef \cite{JL} resolved the existence problem for Gabor frames with atoms in $S_0(\R^d)$ on non‑rational lattices less than one. Enstad, Thiel, and Vilata \cite{ETV} treated the rational lattice case for Schwartz Gabor frames and obtained sufficient conditions using bounds on the radius of comparison of noncommutative tori. More recently, the minimum number of Schwartz windows for every full-rank Euclidean lattice is determined in \cite[Theorem 1.5]{CP}.  
 The  articles \cite{BEV,EV} establishes the converses to the Balian–Low Theorem for smooth vectors in nilpotent Lie groups. Beyond lattice,
 Liu, Ma and Zheng \cite[Theorem A]{LMZ} considered the existence theorem in non-uniform sets.

Vector bundles provide a complementary description of localization obstructions. Balan used them to study multiwindow Gabor Riesz bases on $\mathbb R$ \cite{B01}. For product lattices $L\times L^\perp$ in time-frequency plane $G \times \widehat G$,  Enstad identified the Heisenberg module with the sections of a complex line bundle via the Zak transform and used its nontriviality to obtain a Balian--Low Theorem \cite[Theorems A--C]{E20}. De Dios Pont, Liehr, and Taylor developed a line-bundle approach for a special class of Euclidean rational lattices, showing that  in every dimension $d>1$, covolume less than one does not guarantee the existence of a single Schwartz or $S_0(\R^d)$ window \cite[Theorems~1.1 and~1.2]{DLT}. 
Our work extends this line-bundle approach to arbitrary rational lattices in LCA phase spaces. We characterize the existence of any prescribed number of $S_0(G)$ windows by the vanishing of a stable cohomotopy Euler class.

 Let $\Lambda^\circ$ be the adjoint
lattice of $\Lambda \subset G \times \widehat{G}$. Set $R=\Lambda\cap\Lambda^\circ$.
We say $\Lambda $ is \textit{rational} if $[\Lambda:R]<\infty$. This agree with saying that $c|_{\Lambda \times \Lambda}$ is not non-rational in sense of  \cite[Definition 3.12]{EV} (see \cite[Lemma 4.10]{EV}). In this case there are positive integers $P,Q$ such that
\[
 [\Lambda:R]=Q^2,\qquad [\Lambda^\circ:R]=P^2,\qquad
 \covol(\Lambda)=P/Q.
\]
Over the compact group $X=\widehat R$,  we construct a pair of vector bundles $E,F$ of ranks $P,Q$,  instead of line bundles.
The Heisenberg bimodule is identified  with the
space of continuous sections of $\Hom(E,F)$. Therefore, the frame condition for $k$-windows is equivalent to the existence of bundle embedding $E\hookrightarrow F^{\oplus k}$.

Let $\pi_Y:Y=\PP(E)\to X,(x,\ell) \mapsto x$ be the bundle of complex lines in $E$, which means $\ell  \subset E_x$ is a complex line.
The tautological line bundle  $\CL\subset\pi_Y^*E$ is given by
$\CL=\{((x,\ell),v)\mid (x,\ell)\in Y,\ v\in\ell\}$. We define the vector bundle
$\CV=\CL^*\otimes\pi_Y^*F \to Y$. Its fiber at $(x,\ell)$ is isomorphic to $\Hom_{\C}(\ell,F_x)$. 
 For a real vector bundle $\xi$, we write
$\eu(\xi)$ for its stable cohomotopy Euler class (see Section \ref{subsec:euler}) and
set
\[
 \ell_\Lambda^{\mathbb S}
   =\min\{j\ge1:\eu((\CV^{\oplus j})_{\R})=0\}.
\]

Our main result establish a topological characterization of the number of windows in $S_0(G)$ needed to generate a Gabor frame. We obtain that the stable cohomotopy Euler class of the corresponding  bundle embedding problem is a complete obstruction to the existence of well-localized Gabor frames. 
\begin{samepage}
\begin{maintheorem}\label{thm:main}
Let $\Lambda\subset G\times\widehat G$ be a rational lattice. For each
integer $k\geq1$, the following  are equivalent.
\begin{enumerate}[label=\textup{(\roman*)},nosep]
\item There is a $k$-multiwindow Gabor frame on $\Lambda$ with windows in $S_0(G)$.
\item There is a $k$-multiwindow Parseval Gabor frame on $\Lambda$ with windows in $S_0(G)$.
\item There is a complex vector bundle embedding $E\hookrightarrow F^{\oplus k}$.
\item $\eu((\CV^{\oplus k})_{\R})=0$.
\item $k \geq  \ell_\Lambda^{\mathbb S}$.
\end{enumerate}
Moreover, $\ell_\Lambda^{\mathbb S}$ is finite and independent of the choice of compatible splitting bundles $E,F$.
\end{maintheorem}
\end{samepage}
In \cite{E20,DLT}, the quasiperiodicity of the Zak transform was used to construct complex line bundles and thereby address the Gabor frame problem for lattices of the special form $L\times L^\perp$. The explicit construction via the Zak transform  suggests using the Zibulski–Zeevi representation to  construct the matrix algebra bundle (see Remark~\ref{rem:zak-pair}). However, this explicit description relies on the product structure of the lattice. 
To treat arbitrary rational lattices in $G\times \widehat{G}$, we turn to the Heisenberg bimodule $\CM_{\Lambda}$, inspired by Enstad’s viewpoint \cite[Theorem A]{E20}. Rationality allows us to  realize $C^*$-algebras
$C^*(\Lambda,c)$ and $C^*(\pi(\Lambda^\circ))^{\mathrm{op}}$
as section algebras of matrix algebra bundles over $X$.
Using Morita equivalence and the Serre–Swan theorem, we choose compatible splitting bundles $E$ and $F$ and obtain an isomorphism
$\CM_\Lambda\cong\Gamma(\Hom(E,F))$.
Under this identification, the existence of a $k$-window Gabor frame with windows in $S_0(G)$ is equivalent to the existence of a bundle embedding $E\hookrightarrow F^{\oplus k}$.
In general, the vanishing of the top Chern class $c_{kQ}(\CV^{\oplus k})$ need not rule out higher obstructions. The stable cohomotopy Euler class maps to this Chern class under the Hurewicz homomorphism. For the bundles arising from rational lattices, the vanishing of the rational top Chern class already suffices for the embedding (see Proposition \ref{prop:euler chern} and Remark \ref{rmk:under hypotheses}).

Write $G\cong\R^a\times G_0$, where the integer $a\geq 0$ is unique and  $G_0$ contains a compact open
subgroup \cite[Proposition~2.9]{EJLO}. Denote by $k_{\min}(\Lambda)$ 
the least number of windows in $S_0(G)$  needed to generate a Gabor frame over $\Lambda$. As an application of Theorem \ref{thm:main}, we  obtain the following formula for $k_{\min}(\Lambda)$ in terms of $\covol(\Lambda)+ a/Q$ and generalized the Balian-Low theorem in \cite[Theorem 1.5]{EJLO}.
\begin{maintheorem}\label{cor:main cor} 
 Let $G \cong\R^a\times G_0$ be a second countable LCA group, where $G_0$ contains a compact open subgroup. Let $\Lambda$ be a rational lattice in $G \times \widehat{G}$. Then the minimum number  $k_{\min} (
   \Lambda)$ of windows in $S_0(G)$ needed to generate a Gabor frame over $\Lambda$ satisfies 
   \[ k_{\min} (
   \Lambda)=\ell_{\Lambda}^{\mathbb{S}}= \lceil \covol(\Lambda
   )+a/Q\rceil,\]
    where $Q=[\Lambda: \Lambda\cap\Lambda^\circ]^{1/2}$. Thus, a $k$-multiwindow Gabor frame with windows in $S_0(G)$ exists if and only if \[\covol(\Lambda) \leq k-a/Q.\]
\end{maintheorem}
For windows in $S_0(\R^a)$ or $\mathcal{S}(\R^a)$, our result extends  \cite[Theorem~1.2]{DLT}  to arbitrary rational Euclidean lattices. Moreover, our result and  Caragea-Pfander's paper  \cite[Theorem 1.5]{CP} coincide in Euclidean spaces for Schwarz Gabor frames over rational lattices. 

\subsection*{Outline of the paper}
In Section \ref{sec:preliminaries}, we mainly recall necessary backgrounds on time-frequency analysis, Zak transform, Zeevi-Zibulski matrix and Heisenberg bimodule. In Section \ref{sec:construction}, we constructs a pair of vector bundles $E, F$ 
over $\widehat R$ and identifies the Heisenberg bimodule with the sections of $\Hom(E,F)$. Furthermore, we relates frame
existence to bundle embeddings. In Section \ref{sec:euler}, we prove Theorem \ref{thm:main} by using
stable Euler class criterion. In Section \ref{sec:heights}, we compute the height of the first Chern class and use it to prove Theorem \ref{cor:main cor} as an application of Theorem \ref{thm:main}. Finally, in Appendix~\ref{app:complement}, we establish the
existence of complements for certain pairs of projectively flat
bundles on tori. This result plays a key role in proving the
sufficiency of the Chern class condition in
Proposition~\ref{prop:euler chern}.

\section{Preliminaries}\label{sec:preliminaries}
 \subsection {Time–frequency analysis}
Throughout the paper, we will assume that $G$ is a second countable locally
compact abelian group. Let $\widehat G$ be the dual group of $G$. We use dual Haar measures on $G$ and $\widehat G$ and the product measure on $G\times\widehat G$.  The time–frequency shifts are given by
\[
\pi(z)g(t)=\omega(t)g(x^{-1}t), \qquad z=(x,\omega)\in G \times \widehat{G}.
\]
There operators satisfy the following  commutation relations 
\[ \pi (z_1)\pi(z_2)=c(z_1,z_2)\pi(z_1z_2), \ z_i=(x_i,\omega_i)\in G \times \widehat{G}, i=1,2, \]
where $c(z_1,z_2)=\overline{\omega_2(x_1)}$ is a symplectic $2$-cocycle on $G \times \widehat{G}$. The associated commutator bicharacter is 
\begin{equation}\label{def:b}
    b(z,w)=c(z,w)\overline{c(w,z)}
\end{equation}

For a window function $g \in L^2(G)$, the short-time Fourier transform (STFT) of $f\in L^2(G)$ with respect to $g$ is given by 
\[V_gf(z)=\langle f,\pi(z)g\rangle.\]
The \textit{Feichtinger algebra} \cite{F,J}  is the set $S_0(G)$ consisting of all functions $f\in L^2(G)$ such that $V_ff \in L^1(G \times \widehat{G})$. For a fixed nonzero $g\in S_0(G)$, the space $S_0(G)$ is endowed with a norm
\[\|f\|_{S_0}:=\|V_gf\|_{L^1(G \times \widehat{G})}.\] It follows from \cite[Proposition 4.10]{J} that
different choices of non-zero $g\in S_0(G)$  yield equivalent norms.  


\subsection{The Zak transform and Zeevi-Zibulski matrix}
For a lattice \(L\subset G\), the Zak transform of \(g\in S_0(G)\) is the continuous function on \(G\times\widehat G\) given by
\[
Z_Lg(t,\omega)=\sum_{\ell\in L}g(t+\ell)\omega(\ell).
\]
It satisfies \(Z_Lg(t+\ell,\omega)=\overline{\omega(\ell)}Z_Lg(t,\omega)\) for \(\ell\in L\). 

Let $\Lambda=\Gamma\times\Delta$ be a rational product lattice with
$L=\Delta^\perp=\{t\in G:\delta(t)=1\text{ for every }\delta\in\Delta\}$ and $H=\Gamma\cap L$.
Following Jakobsen and Lemvig \cite[Corollary~4.4]{JakobsenLemvig}, one 
chooses a Borel fundamental domain $\Omega\subset G$ for $L$ and representatives
$\gamma_1,\ldots,\gamma_Q$ of $\Gamma/H$. Denote by
$\chi_1,\ldots,\chi_P$ the characters of $L/H$, viewed as characters of $L$.
The normalized Zibulski--Zeevi matrix of $g$ in \cite[Corollary~4.4(iii)]{JakobsenLemvig} is
\[
 \Phi_g(t,\omega)=\frac{1}{\sqrt P}
 \bigl(Z_Lg(t+\gamma_i,\overline{\omega\chi_j})\bigr)_{1\le i\le Q,\,1\le j\le P}
 \in M_{Q\times P}(\C),\qquad (t,\omega)\in\Omega\times\widehat L.
\]
By the multiwindow form of \cite[Corollary~4.4(ii)]{JakobsenLemvig}, windows
$g_1,\ldots,g_k\in S_0(G)$ generate a frame $\{\pi(\lambda)g_j:\lambda\in\Lambda,\ 1\le j\le k\}$
for $L^2(G)$ if and only if there are $0<\alpha\le\beta<\infty$ such that
\[
 \alpha I_P\ \le\ \sum_{j=1}^k\Phi_{g_j}(t,\omega)^*\Phi_{g_j}(t,\omega)
 \ \le\ \beta I_P
 \qquad\text{for almost every }(t,\omega).
\]
\subsection{The Heisenberg bimodule}\label{sec:heisenberg}

Let $\Lambda$ be any lattice in $G \times \widehat{G}$. Its adjoint lattice is
$\Lambda^\circ=\{z\in G \times \widehat{G}:b(z,\lambda)=1\text{ for all }\lambda\in\Lambda\}$.
Denote by $A=C^*(\Lambda,c)$ the twisted group $C^*$-algebra with canonical
unitaries $u_\lambda=\pi(\lambda)$, and by $B=C^*(\pi(\Lambda^\circ))^{\mathrm{op}}$
the opposite of the $C^*$-algebra generated by the adjoint lattice shifts.
The generators act on $S_0(G)$ by
\[
 u_\lambda\cdot f=\pi(\lambda)f,\qquad
 f\cdot\pi(\mu)^{\mathrm{op}}=\pi(\mu)f
 \qquad(\lambda\in\Lambda,\ \mu\in\Lambda^\circ).
\]

For $f,g\in S_0(G)$, the $A$-valued and $B$-valued inner products are
\[
 \begin{aligned}
 {}_A\langle f,g\rangle
   =\sum_{\lambda\in\Lambda}\langle f,\pi(\lambda)g\rangle\,u_\lambda,\qquad
 \langle f,g\rangle_B
   =\left(\frac{1}{\operatorname{covol}(\Lambda)}\sum_{\mu\in\Lambda^\circ}
          \langle g,\pi(\mu)f\rangle\,\pi(\mu)\right)^{\mathrm{op}} .
 \end{aligned}
\]
For $h\in S_0(G)$, \({}_A\langle f,g\rangle h=f\cdot\langle g,h\rangle_B\).
The completion of $S_0(G)$ in the norm
$\|f\|_{\CM_\Lambda}=\|{}_A\langle f,f\rangle\|_A^{1/2}$ is the Heisenberg
$A$--$B$ equivalence bimodule $\CM_\Lambda$ \cite[Theorem~3.4]{JL}.

For $g_1,\ldots,g_k\in S_0(G)$, the Gabor frame operator acts on $\CM_\Lambda$
by right multiplication by $\sum_{j=1}^k\langle g_j,g_j\rangle_B$.
These windows generate a Gabor frame for $L^2(G)$ if and only if
$\CM_\Lambda=\operatorname{span}_A\{g_1,\ldots,g_k\}$,
and the frame is Parseval if and only if
$\sum_{j=1}^k\langle g_j,g_j\rangle_B=1_B$
\cite[Theorems~3.15 and~3.16]{AE}.
For every lattice $\Lambda$, such Parseval windows in $S_0(G)$ exist for some finite $k$,
by Luef \cite[Theorem~4.5]{Luef} for $G=\R^d$ and by Jakobsen and Luef
\cite[proof of Theorem~3.9]{JL} for general $G$.

For complex vector bundles $E,F\to X$, we denote by $\Gamma(E)$ the space
of continuous sections of $E$ and by $\Hom(E,F)$ the bundle with fiber
$\Hom_\C(E_x,F_x)$ at $x\in X$. We denote the ceiling function by $\lceil\cdot\rceil$.

\section{Frame existence and complex bundle embeddings}\label{sec:frames}\label{sec:construction}

\subsection{Matrix algebra bundles associated to the  twisted group \(C^*\)-algebras}\label{sec:matrix-bundles}

For an LCA group $G$ and a rational lattice $\Lambda\le G\times\widehat G$,
we identify the Heisenberg bimodule $\CM_\Lambda$ with the section bimodule of $\Hom(E,F)$,
a rank-$PQ$ bundle with fiber $M_{Q\times P}(\C)$.

Here $u_\lambda$ denotes the canonical unitary $\pi(\lambda)$ in $A$.
Since $c|_{R\times R}$ is symmetric, there exists a function $\kappa:R\to\T$ such that
\[
 \kappa:R\longrightarrow\mathbb T,\qquad \kappa(0)=1,\qquad
 c(r,s)=\frac{\kappa(r)\kappa(s)}{\kappa(r+s)}
 \quad(r,s\in R).
\]
We fix such a $\kappa$ throughout.

\begin{proposition}\label{prop:center}
The unitaries $v_r=\kappa(r)^{-1}u_r$, $r\in R$, identify
\[
 Z(A)=C^*(v_r:r\in R)\cong C(X).
\]
The identification $Z(A)\to Z(B)$ maps $v_r$ to
$(\kappa(r)^{-1}\pi(r))^{\mathrm{op}}$. In these coordinates both actions have
central character $x$ at the same $x\in X$.
\end{proposition}
\begin{proof}
For $r,s\in R$, the defining identity for $\kappa$ gives
 $v_rv_s=\frac{c(r,s)u_{r+s}}{\kappa(r)\kappa(s)}=v_{r+s} $.
Thus $r\mapsto v_r$ is a unitary representation of $R$. Since $R$ is the
symmetry group of $c$ (cf.~\cite[Section~1]{ER}), character orthogonality gives
\[
 \frac{1}{|\Lambda/R|}\sum_{\mu+R\in\Lambda/R}u_\mu u_\lambda u_\mu^*
 =\frac{1}{|\Lambda/R|}\sum_{\mu+R\in\Lambda/R}b(\mu,\lambda)u_\lambda
 =\mathbf 1_{\{\lambda\in R\}}u_\lambda .
\]
This implies
$Z(A)=C^*(u_r:r\in R)$. The Gelfand transform gives the identifications ,
\[
 Z(A)=C^*(v_r:r\in R)\cong C^*(R)\cong C(\widehat R),
 \qquad v_r\longmapsto [x\mapsto x(r)] .
\]
The same argument for $\Lambda^\circ$ identifies $Z(B)$ with $C(\widehat R)$.
Under these identifications, for every $r\in R$ and $h\in\CM_\Lambda$,
\[
 v_rh=\kappa(r)^{-1}\pi(r)h=h\cdot(\kappa(r)^{-1}\pi(r))^{\mathrm{op}}.
\]
Hence $fh=h\cdot f$ for all $f\in C(X)$ and $h\in\CM_\Lambda$.
\end{proof}

Restriction of characters to $R$ gives
\[
 p_A:\widehat\Lambda\to \widehat R,\qquad p_A(\chi)=\chi|_R,\qquad
 K_A=\ker p_A=\widehat{\Lambda/R}.
\]
Let $q_R:\Lambda\to D=\Lambda/R$ be the quotient map. Then  one identifies $\widehat D$ with the characters of $\Lambda$ trivial on $R$
via
\[
\eta\longmapsto\eta\circ q_R.
\]

Since $R=\Lambda\cap\Lambda^\circ$, the bicharacter descends to $D$ by
$b(\lambda+R,\lambda'+R)=b(\lambda,\lambda')$ and its nondegeneracy follows from $ b(\lambda+R,\cdot)=1
 \ \Longleftrightarrow\ \lambda+R=0 $, where $b$ defined in \eqref{def:b}.
Since $|D|=|\widehat D|<\infty$, the injective homomorphism
$d\mapsto b(d,\cdot)$ identifies $D$ with $\widehat D$.
Hence for each $\eta\in K_A$ there is a unique $\mu\in D$ with $\eta=b(\mu,\cdot)$.
Choose $\lambda_d\in d$ for each $d\in D$,
with $\lambda_0=0$. For $d=\mu$ this gives
\begin{equation}\label{eq:character-conjugation}
 u_{\lambda_\mu}u_\lambda u_{\lambda_\mu}^*
 =b(\lambda_\mu,\lambda)u_\lambda
 =\eta(\lambda)u_\lambda .
\end{equation}

For $\chi\in\widehat\Lambda$, let $\alpha_\chi:A\to A$ be the gauge
automorphism defined by $\alpha_\chi(u_\lambda)=\chi(\lambda)u_\lambda$.
By character orthogonality on $D$, the central conditional expectation satisfies
\begin{equation}\label{eq:central-expectation}
 E_R(a)=\frac1{|K_A|}\sum_{\eta\in K_A}\alpha_\eta(a),\qquad
 E_R(u_\lambda)=\begin{cases}u_\lambda,&\lambda\in R,\\0,&\lambda\notin R.\end{cases}
\end{equation}
In particular $E_R(u_\lambda u_{\lambda_d}^*)u_{\lambda_d}=\mathbf 1_{\{q_R(\lambda)=d\}}u_\lambda$.
Summing over $d$ and using density of the span of the $u_\lambda$ gives
\begin{equation}\label{eq:central-expansion}
 a=\sum_{d\in D}f_d u_{\lambda_d},\qquad f_d=E_R(au_{\lambda_d}^*)\in Z(A)\cong C(X).
\end{equation}
The coefficients are unique since $E_R(f_e u_{\lambda_e}u_{\lambda_d}^*)=\delta_{ed}f_e$ for $f_e\in Z(A)$.

\begin{proposition}[{\cite[p.~25]{ER}}]\label{prop:fiber}
For $x\in X$, let $I_x=\{f\in C(X):f(x)=0\}$ and $J_x=\overline{I_xA}$. Then
\[A_x=A/J_x\cong M_Q(\C),\qquad B_x=B/\overline{I_xB}\cong M_P(\C).
\]
\end{proposition}

Evaluating $f_d$ in \eqref{eq:central-expansion} at $x$ gives
\begin{equation}\label{eq:fiber-coordinates}
 a+J_x=\sum_{d\in D}f_d(x)(u_{\lambda_d}+J_x).
\end{equation}

At $1\in X$, fix an identification $A_1\cong M_Q(\C)$ as in Proposition~\ref{prop:fiber},
the corresponding quotient representation is
\[
\rho_0:A\to A_1\cong M_Q(\C),\qquad \rho_0(v_r)=I_Q,\qquad
 \rho_0(u_r)=\kappa(r)I_Q\quad(r\in R).
\]
The matrices $M_d=\rho_0(u_{\lambda_d})$ form a basis of $M_Q(\C)$ by Proposition~\ref{prop:fiber}.
With the normalized trace
$\operatorname{tr}_Q=Q^{-1}\operatorname{Tr}$ this basis satisfies
\[
 \operatorname{tr}_Q(M_d^*M_e)=\delta_{de}.
\]
In fact, if $e\ne d$, we choose $\eta=b(\mu,\cdot)\in K_A$
with $\eta(\lambda_d-\lambda_e)\ne1$. By \eqref{eq:character-conjugation}
\[
 \operatorname{tr}_Q(M_d^*M_e)
 =\operatorname{tr}_Q(M_\mu^* M_d^*M_e M_\mu)
 =\eta(\lambda_d-\lambda_e)\,\operatorname{tr}_Q(M_d^*M_e).
\]
Hence $\operatorname{tr}_Q(M_d^*M_e)=0$ for $e\ne d$.

\begin{proposition}\label{prop:cover}
The restriction map $p_A$  is a principal $K_A$-covering of degree $Q^2$.
For every $\eta\in K_A$ there is a unitary $W_\eta\in U(Q)$, unique up to
a scalar in $\mathbb T$, such that
\begin{equation}\label{eq:W}
 W_\eta\rho_0(u_\lambda)W_\eta^*
 =\eta(\lambda)\rho_0(u_\lambda).
\end{equation}
The assignment $\eta\mapsto\operatorname{Ad} W_\eta$ is a group homomorphism.
\end{proposition}
\begin{proof}
By Pontryagin duality, $p_A$ is a continuous surjective homomorphism of compact groups
with finite kernel $K_A$, hence a principal $K_A$-covering of degree $|K_A|=Q^2$.

Applying $\rho_0$ to \eqref{eq:character-conjugation} gives \eqref{eq:W}
with $W_\eta=M_\mu$ for $\eta=b(\mu,\cdot)$.
If $\widetilde W_\eta$ also satisfies \eqref{eq:W}, then, since the $M_d$ span $M_Q(\C)$,
\[
 [\widetilde W_\eta^*W_\eta,M_d]=0\quad(\forall d\in D)
 \quad\Longrightarrow\quad
 \widetilde W_\eta^*W_\eta\in Z(M_Q(\C))\cap U(Q)=\mathbb T I_Q ,
\]
where $U(Q)$ is the group of $Q\times Q$ unitary matrices.

Applying \eqref{eq:W}  gives
$\operatorname{Ad}(W_\eta W_\theta)(M_d)=(\eta\theta)(\lambda_d)M_d$.
Thus $W_\eta W_\theta\in\mathbb T W_{\eta\theta}$ and
$\operatorname{Ad} W_\eta\circ\operatorname{Ad} W_\theta=\operatorname{Ad} W_{\eta\theta}$.
\end{proof}

We define the matrix
algebra bundle $\CA\to X$ associated to the covering $p_A$ by
\begin{equation}\label{eq:matrixbundle}
 \CA=(\widehat\Lambda\times M_Q(\C))/K_A,\qquad
 (\chi,T)\sim(\chi\eta,W_\eta T W_\eta^*).
\end{equation}
The bundle projection is
\[
 \CA\longrightarrow X=\widehat R,\qquad [\chi,T]\longmapsto p_A(\chi)=\chi|_R .
\]
Its pullback along $p_A$ is, by definition,
\[
 p_A^*\CA
 =\bigl\{(\chi,[\chi',T'])\in\widehat\Lambda\times\CA
          : p_A(\chi)=p_A(\chi')\bigr\}.
\]

For $\lambda\in\Lambda$ and $\chi\in\widehat\Lambda$, set
\begin{equation}\label{eq:symbol}
 \sigma_A(u_\lambda)(p_A(\chi))
 =[\chi,\chi(\lambda)\rho_0(u_\lambda)].
\end{equation}
For $a=\sum_{\lambda\in\Lambda}a_\lambda u_\lambda$ in $\ell^1(\Lambda,c)$,
linear extension gives the uniformly convergent series
\begin{equation}\label{eq:fouriersymbol}
 (p_A^*\sigma_A(a))(\chi)
 =\sum_\lambda a_\lambda\chi(\lambda)\rho_0(u_\lambda).
\end{equation}
Each matrix term has norm $|a_\lambda|$, so the series converges uniformly.

\begin{theorem}\label{prop:symbol}
\leavevmode
\begin{enumerate}
\item[\textup{(i)}] The map $\sigma_A$ defined in \eqref{eq:symbol} extends to a $C(X)$-linear
$*$-isomorphism from $A$ onto $\Gamma(\CA)$.
\item[\textup{(ii)}] The pullback of $\CA$ along $p_A$ is the trivial matrix algebra bundle over
$\widehat\Lambda$,
\begin{equation}\label{eq:trivcover}
 p_A^*\CA\cong\widehat\Lambda\times M_Q(\C).
\end{equation}
\end{enumerate}
\end{theorem}
\begin{proof}
\textup{(i)} For $a=\sum_{d\in D}f_d u_{\lambda_d}\in A$ as in \eqref{eq:central-expansion},
extend \eqref{eq:symbol} by setting
\[
 \sigma_A(a)(x):=\sum_{d\in D} f_d(x)\,\sigma_A(u_{\lambda_d})(x)
 \qquad(x\in X).
\]
Fix $x\in X=\widehat R$ and choose $\chi\in\widehat\Lambda$ with $\chi|_R=x$.
If $\chi'$ is another extension of $x$, then $\eta=\chi'\chi^{-1}\in K_A$,
with $\eta=b(\mu,\cdot)$ for a unique $\mu\in D$.
For each $\lambda\in\Lambda$, \eqref{eq:W} and \eqref{eq:matrixbundle} give
\[
 \begin{aligned}
 [\chi',\chi'(\lambda)\rho_0(u_\lambda)]
   &= [\chi\eta,W_\eta\bigl(\chi(\lambda)\rho_0(u_\lambda)\bigr)W_\eta^*]
   &= [\chi,\chi(\lambda)\rho_0(u_\lambda)] .
 \end{aligned}
\]
Thus $\sigma_A:A\to\Gamma(\CA)$ is a well-defined $C(X)$-linear map.

Evaluation of $\sigma_A$ at $x$ induces the fiber map
\[
 \sigma_{A,x}:A_x\longrightarrow\CA_x,\qquad
 \sigma_{A,x}(a+J_x):=\sigma_A(a)(x).
\]
In the trivialization of this fiber determined by $\chi$, its value on
$a+J_x$ is $\rho_0(\alpha_\chi(a))$. Indeed,
$\rho_0(\alpha_\chi(v_r))=\chi(r)I_Q=x(r)I_Q$, so the representation
evaluates the central coefficients at $x$. Hence $\sigma_{A,x}$ is a
unital $*$-homomorphism.
By Proposition~\ref{prop:fiber}, $A_x$ is simple, so $\sigma_{A,x}$ is injective.
Since $\dim_\C A_x=Q^2=\dim_\C\CA_x$, $\sigma_{A,x}$ is surjective as well.

Since each $\sigma_{A,x}$ is a $*$-homomorphism, so is $\sigma_A$, and for $a\in A$ we have
\(
 \|\sigma_A(a)\|_\infty \le\|a\|.
\)
By \eqref{eq:fiber-coordinates}, we have
\[
 \ker\sigma_A
 =\{a\in A:a+J_x\in\ker\sigma_{A,x}\ \text{for all }x\in X\}
 =\bigcap_{x\in X}J_x=\{0\}.
\]
It remains to prove surjectivity. Fix $S\in\Gamma(\CA)$ and $\varepsilon>0$.
For each $x\in X$, fiberwise surjectivity gives $a_x\in A$ with $\sigma_A(a_x)(x)=S(x)$.
By continuity, $\|S(y)-\sigma_A(a_x)(y)\|<\varepsilon$ on a neighborhood $U_x$ of $x$.
Choose a partition of unity $(\phi_j)$ subordinate to a finite subcover $(U_{x_j})$. Then
\[
 \left\|S-\sigma_A\!\left(\sum_j\phi_j a_{x_j}\right)\right\|_\infty
 =\left\|\sum_j\phi_j\bigl(S-\sigma_A(a_{x_j})\bigr)\right\|_\infty\le\varepsilon .
\]
Thus $\sigma_A(A)$ is dense in $\Gamma(\CA)$ and is closed since $\sigma_A$ is isometric.

\noindent\textup{(ii)} By \eqref{eq:matrixbundle}, the mutually inverse maps
\[
 \begin{aligned}
 \Psi:\widehat\Lambda\times M_Q(\C)&\longrightarrow p_A^*\CA,
 &(\chi,T)&\longmapsto(\chi,[\chi,T]),\\
 \Psi^{-1}:p_A^*\CA&\longrightarrow\widehat\Lambda\times M_Q(\C),
 &(\chi,[\chi',T'])&\longmapsto(\chi,W_\eta^*T'W_\eta)
 \end{aligned}
\]
give the bundle isomorphism \eqref{eq:trivcover}, where $\eta=\chi^{-1}\chi'\in K_A$.
\end{proof}

The matrix trace on $\CA_x$ is well defined by \eqref{eq:matrixbundle}.
Since $M_0=I_Q$, orthogonality gives $\operatorname{tr}_Q(M_d)=\operatorname{tr}_Q(M_0^*M_d)=\delta_{0d}$.
For $a=\sum_{d\in D}f_d u_{\lambda_d}\in A$ and $x=p_A(\chi)$, \eqref{eq:symbol} gives
\begin{equation}\label{eq:central-trace}
 \frac1Q\Tr\bigl(\sigma_A(a)(x)\bigr)
 =\sum_{d\in D} f_d(x)\chi(\lambda_d)\operatorname{tr}_Q(M_d)
 =f_0(x)=E_R(a)(x).
\end{equation}

\subsection{Compatible splitting bundles}\label{sec:compatible-splittings}

We retain $X=\widehat R$ and the Heisenberg equivalence bimodule
${}_A(\CM_\Lambda)_B$ from Section~\ref{sec:heisenberg}
\cite[Theorem~3.4]{JL}. By Proposition~\ref{prop:center}, the central
actions agree: $fh=hf$ for $f\in C(X)$ and $h\in\CM_\Lambda$.
Applying the construction of Theorem~\ref{prop:symbol} to the opposite
algebra $B$ gives the corresponding matrix algebra bundle $\CB\to X$.
Thus, by Proposition~\ref{prop:fiber},
\[
 \begin{aligned}
 \sigma_A &: A\xrightarrow{\ \cong\ }\Gamma(\CA), & A_x&\cong M_Q(\C),\\
 \sigma_B &: B\xrightarrow{\ \cong\ }\Gamma(\CB), & B_x&\cong M_P(\C)
 \end{aligned}
 \qquad(x\in X).
\]
There is a finite Parseval frame for every finitely generated Hilbert module
over a unital $C^*$-algebra. See \cite[Propositions~2.2 and~2.3]{E20}
for the left-module form and \cite[Proposition~4.3]{Luef} for the Euclidean Heisenberg module.
\begin{theorem}\label{thm:finite-generators}
Let $Y$ be an algebraically finitely generated right Hilbert module over a unital
$C^*$-algebra $D$. There are $y_1,\ldots,y_n\in Y$ such that
\[
 y=\sum_{j=1}^n y_j\langle y_j,y\rangle_D \qquad(y\in Y).
\]
The matrix $p=(\langle y_i,y_j\rangle_D)_{i,j}$ is a projection in
$M_n(D)$, and $Y\cong pD^n$.
\end{theorem}

\subsubsection{The splitting bundle for the left algebra}
By Theorem~\ref{prop:symbol}, $A$ is the section algebra of an $M_Q$-bundle, hence is type~I.
Since $\Lambda/R$ is finite,
by \cite[Theorem~1]{ER}, there is an equivalence bimodule ${}_A W_{C(X)}$.

Let $\mathcal L_{C(X)}(W)$ denote the adjointable $C(X)$-linear operators
on the bimodule $W$. The left action gives a faithful $*$-homomorphism
$\lambda_A:A\to\mathcal L_{C(X)}(W)$ given by $\lambda_A(a)w=aw$.

For $w,u,z\in W$, the associativity condition gives
$\lambda_A({}_A\langle w,u\rangle)z=w\langle u,z\rangle_{C(X)}=\theta_{w,u}z$.
By fullness, $\lambda_A(A)=\overline{\operatorname{span}}\{\theta_{w,u}:w,u\in W\}
=\mathcal K_{C(X)}(W)$. Thus $\lambda_A:A\to\mathcal K_{C(X)}(W)$ is a $*$-isomorphism.
Since $A$ is unital, so is $\mathcal K_{C(X)}(W)$. Hence
$W$ is finitely generated over $C(X)$ \cite[Lemma~5.15]{TXL}. By
Theorem~\ref{thm:finite-generators}, there is a projection $p_W\in M_n(C(X))$ such that
 $W\cong p_W C(X)^n$. We define 
 \begin{equation}\label{def:F}
      F=\{(x,\xi)\in X\times\C^n:p_W(x)\xi=\xi\}
 \end{equation}
 Hence, we have $W \cong \Gamma(F)$ and $p_W M_n(C(X))p_W\cong\Gamma(\End F)$.
The $C(X)$-linear isomorphism $\lambda_A:A\to\mathcal K_{C(X)}(W)$ gives $A_x\cong\mathcal K(F_x)=\End(F_x)$ on fibers,
so $\dim F_x=Q$ by $A_x\cong M_Q(\C)$ from Proposition~\ref{prop:fiber}.

\begin{theorem}\label{thm:splitting-F}
There exists a rank-$Q$ Hermitian vector bundle $F\to X$ such that
\begin{equation}\label{eq:EndF}
 \CA\cong\End F,\qquad A\cong\Gamma(\End F).
\end{equation}
\end{theorem}
\begin{proof}
The bundle defined in \eqref{def:F} is a  rank-$Q$ Hermitian vector bundle. The left action gives $\lambda_A:A\cong\mathcal K_{C(X)}(W)\cong\Gamma(\End F)$,
and $\lambda_A\circ\sigma_A^{-1}$ induces $\CA\cong\End F$ on fibers.
\end{proof}

\subsubsection{The compatible right bundle and the Heisenberg bimodule}
Next we use the Heisenberg equivalence bimodule ${}_A(\CM_\Lambda)_B$ to choose a rank-$P$
Hermitian vector bundle $E\to X$ such that $B\cong\Gamma(\End E)$.

Let ${}_{C(X)}W^*_A$ denote the conjugate equivalence bimodule, with elements $\bar w$ for $w\in W$.
For $f\in C(X)$, $a\in A$ and $w,u\in W$,
\[
 f\cdot\bar w\cdot a=\overline{a^*wf^*},\qquad
 {}_{C(X)}\langle\bar w,\bar u\rangle=\langle w,u\rangle_{C(X)},\qquad
 \langle\bar w,\bar u\rangle_A={}_A\langle w,u\rangle .
\]
By \cite[Proposition~3.16]{RW}, Morita composition gives the equivalence bimodule
\begin{equation}\label{eq:compatibleE}
 {}_{C(X)}N_B:={}_{C(X)}W^*_A\mathbin{\widehat{\otimes}}{}_A(\CM_\Lambda)_B,
\end{equation}
where the tensor product is over $A$.
On its conjugate ${}_B V_{C(X)}=N^*\cong\CM_\Lambda^*\widehat{\otimes}_A W$,
left multiplication identifies
$B$ with $\mathcal K_{C(X)}(V)$. Since $B$ is unital, $1_V\in\mathcal K_{C(X)}(V)$.
As for $W$, it follows that $V$ is finitely generated projective over $C(X)$.
Let $E\to X$ be the corresponding Hermitian vector bundle, hence there is 
\begin{equation}\label{eq:sections-E}
    \Gamma(E)=N^*
\end{equation}
Under $V\cong\Gamma(E)$, left multiplication identifies $\CB$ with
$\End E$ fiberwise. In these coordinates,
\[
 \sigma_B:B\xrightarrow{\ \cong\ }\Gamma(\End E),\qquad
 \sigma_B(b)(x)v(x)=(bv)(x).
\]
The central actions on $N$ agree by
$f\cdot(\bar w\otimes m)=\bar w\otimes(fm)=\bar w\otimes(mf)$ in the tensor product over $A$.
Thus $\End E_x\cong B_x\cong M_P(\C)$ and $\dim E_x=P$ for every $x\in X$.

The natural $\Gamma(\End F)$--$\Gamma(\End E)$ equivalence bimodule $\Gamma(\Hom(E,F))$
has action $a\cdot H\cdot b=aHb$ and left and right inner products $HK^*$ and $H^*K$,
respectively. Products and adjoints are taken fiberwise, and $\|H\|=\sup_{x\in X}\|H(x)\|_{\mathrm{op}}$.

For these bundles over $X=\widehat R$, set
\begin{equation}\label{eq:hom-bundle}
 \mathcal H:=\Hom(E,F),\qquad \mathcal H_x=\Hom(E_x,F_x)\quad(x\in X),
 \qquad \rank\mathcal H=PQ.
\end{equation}
\begin{theorem}\label{thm:heisenberg-bimodule}
The Heisenberg module admits an isomorphism of equivalence bimodules
over $\sigma_A$ and $\sigma_B$,
\begin{equation}\label{eq:compatibility}
 \Theta:{}_A(\CM_\Lambda)_B\xrightarrow{\ \cong\ }\Gamma(\Hom(E,F)).
\end{equation}
Let $H_f$ denote $\Theta(f)$. Then for $a\in A$, $b\in B$ and $f,g\in\CM_\Lambda$ we have
\[
 \begin{aligned}
 H_{af}&=\sigma_A(a)H_f, &
 H_{fb}&=H_f\sigma_B(b),\\
 \sigma_A({}_A\langle f,g\rangle)&=H_fH_g^*, &
 \sigma_B(\langle f,g\rangle_B)&=H_f^*H_g .
 \end{aligned}
\]
\end{theorem}
\begin{proof}
The fiberwise
identification $F_x\otimes_{\C} E_x^*\cong\Hom(E_x,F_x)$ gives
\[
 \Phi:\Gamma(F)\widehat{\otimes}_{C(X)}\Gamma(E)^*
 \xrightarrow{\sim}\Gamma(\Hom(E,F)),\quad
 \Phi(w\otimes_{C(X)}\bar v)(x)e=\langle e,v(x)\rangle_{E_x}\,w(x)
\]
for $w\in\Gamma(F)$, $v\in\Gamma(E)$ and $e\in E_x$.

The $A$-valued inner product on ${}_A W_{C(X)}$ identifies $W\widehat{\otimes}_{C(X)}W^*$ with $A$.
Thus, by \eqref{eq:compatibleE},
\[
 \begin{aligned}
 W\widehat{\otimes}_{C(X)}N
 &=W\widehat{\otimes}_{C(X)}(W^*\widehat{\otimes}_A\CM_\Lambda)\\
 &\cong (W\widehat{\otimes}_{C(X)}W^*)\widehat{\otimes}_A\CM_\Lambda
 \cong A\widehat{\otimes}_A\CM_\Lambda\cong\CM_\Lambda .
 \end{aligned}
\]

Composing these identifications gives the isomorphism
\[
 U:W\widehat{\otimes}_{C(X)}N\xrightarrow{\ \cong\ }\CM_\Lambda,\qquad
 w\otimes_{C(X)}(\bar u\otimes_A f)\longmapsto {}_A\langle w,u\rangle f .
\]

Combining $U^{-1}$ and $\Phi$ via $W\cong\Gamma(F)$ and $N\cong\Gamma(E)^*$,
we see that there is an isomorphism $\Theta=\Phi\circ U^{-1}$,
\[
 \Theta:\CM_\Lambda\xrightarrow{\ \cong\ }\Gamma(\Hom(E,F)).
\]

Fix $x\in X$ and $e\in E_x$, and choose $\chi\in\widehat{\Lambda}$ with $p_A(\chi)=x$.
By \eqref{eq:sections-E} and $A_x=\End(F_x)$, we can choose $g\in\CM_\Lambda$
and $u\in W$ such that the section $v=\bar g\otimes_A u\in\Gamma(E)$ satisfies $v(x)=e$.
Using $\Theta=\Phi\circ U^{-1}$, we obtain $H_fv={}_A\langle f,g\rangle u$. Thus
\begin{equation}\label{eq:Hf-fiber}
 \begin{aligned}
 H_f(x)e
 &=(H_fv)(x)=({}_A\langle f,g\rangle u)(x)\\
 &=\big[\chi,\rho_0\big(\alpha_\chi({}_A\langle f,g\rangle)\big)\big]\,u(x),
 \end{aligned}
\end{equation}
where the class acts on $F_x$ by \eqref{eq:EndF}.

By \eqref{eq:Hf-fiber},
\[
 \begin{aligned}
 H_{af}v&=a\,{}_A\langle f,g\rangle u=\sigma_A(a)H_fv,\\
 H_{fb}v&={}_A\langle f,gb^*\rangle u
          =H_f(\overline{gb^*}\otimes_A u)=H_f\sigma_B(b)v .
 \end{aligned}
\]

Thus $\Theta(afb)=\sigma_A(a)\Theta(f)\sigma_B(b)$.
For $h\in\CM_\Lambda$ and $w\in W$, the tensor product inner product gives
$H_h^*w=\bar h\otimes_A w$. Hence
\[
 \begin{aligned}
 H_fH_h^*w&={}_A\langle f,h\rangle w=\sigma_A({}_A\langle f,h\rangle)w,\\
 H_f^*H_hv&=\bar f\otimes_A({}_A\langle h,g\rangle u)
          =\overline{g\langle h,f\rangle_B}\otimes_A u
          =\sigma_B(\langle f,h\rangle_B)v .
 \end{aligned}
\]

Thus $\Theta$ also preserves both inner products and is an isomorphism of equivalence bimodules.
\end{proof}

Applying \eqref{eq:central-trace} to the left inner product in
Theorem~\ref{thm:heisenberg-bimodule} gives, for $f,g\in\CM_\Lambda$ and $x\in X$,
\[
 E_R({}_A\langle f,g\rangle)(x)
 =\frac1Q\Tr_{F_x}\!\bigl(H_f(x)H_g(x)^*\bigr).
\]
Theorem~{\ref{thm:heisenberg-bimodule}} identifies the left and right actions on
$\CM_\Lambda$ with fiberwise composition on $\Gamma(\Hom(E,F))$. The three
isomorphisms fit into the commutative diagram
\[
 \begin{array}{ccccc}
  A & \curvearrowright & \CM_\Lambda & \curvearrowleft & B\\[2pt]
  \Big\downarrow\rlap{$\scriptstyle\,\sigma_A$} &&
  \Big\downarrow\rlap{$\scriptstyle\,\Theta$} &&
  \Big\downarrow\rlap{$\scriptstyle\,\sigma_B$}\\[2pt]
  \Gamma(\End F) & \curvearrowright & \Gamma(\Hom(E,F)) &
  \curvearrowleft & \Gamma(\End E).
 \end{array}
\]

\begin{remark}[An explicit formula for the bimodule isomorphism of Theorem~{\ref{thm:heisenberg-bimodule}} for product lattices]\label{rem:zak-pair}
Let $\Lambda=\Gamma\times\Delta$ be a rational product lattice, with lattices
$\Gamma\le G$ and $\Delta\le\widehat G$.
Denote $\Gamma\cap\Delta^\perp$ by $H$ and $\Gamma+\Delta^\perp$ by $D$.
Since $[\Gamma:H]=Q$ and $[\Delta^\perp:H]=P$, there exist coset representatives
$\gamma_1,\ldots,\gamma_Q\in\Gamma$ and
$\eta_1,\ldots,\eta_P\in\Delta^\perp$ such that
$\Gamma=\bigsqcup_{j=1}^{Q}(\gamma_j+H)$ and
$\Delta^\perp=\bigsqcup_{\ell=1}^{P}(\eta_\ell+H)$.
Hence $D=\bigsqcup_{j=1}^{Q}\bigsqcup_{\ell=1}^{P}(\gamma_j+\eta_\ell+H)$.
For each $d\in D$, fix a pair $(\gamma_d,\eta_d)\in\Gamma\times\Delta^\perp$
with $d=\gamma_d+\eta_d$. For $\omega\in\widehat H$, define
$L_d(\omega)\in U(Q)$ by
\[
 (L_d(\omega))_{jk}
   =\begin{cases}
      \overline{\omega(\gamma_j+\gamma_d-\gamma_k)},&
                 \gamma_j+\gamma_d-\gamma_k\in H,\\
      0,&\text{otherwise},
     \end{cases}
     \qquad (1\le j,k\le Q).
\]
For $R_d(\omega)\in U(P)$, replace $Q$ by $P$ and
$(\gamma_j,\gamma_d,\gamma_k)$ by $(\eta_j,\eta_d,\eta_k)$, and omit
the complex conjugation. We define
\begin{equation}\label{eq:zak-section-spaces}
\begin{aligned}
 \Gamma(F^{\mathcal Z})&=\left\{f\in C(G\times\widehat G,\mathbb C^Q)\,\middle|\,
 \begin{aligned}
  f(x+d,\nu)&=L_df(x,\nu)\;(d\in D),\\
  f(x,\nu\tau)&=f(x,\nu)\;(\tau\in H^\perp)
 \end{aligned}\right\},\\[2pt]
 \Gamma(\operatorname{End} F^{\mathcal Z})&=\left\{S\in C(G\times\widehat G,M_Q(\mathbb C))\,\middle|\,
 \begin{aligned}
  S(x+d,\nu)&=L_dS(x,\nu)L_d^{-1}\;(d\in D),\\
  S(x,\nu\tau)&=S(x,\nu)\;(\tau\in H^\perp)
 \end{aligned}\right\},\\[2pt]
 \Gamma(\operatorname{Hom}(E^{\mathcal Z},F^{\mathcal Z}))&=\left\{W\in C(G\times\widehat G,M_{Q\times P}(\mathbb C))\,\middle|\,
 \begin{aligned}
  W(x+d,\nu)&=L_dW(x,\nu)R_d^{-1}\;(d\in D),\\
  W(x,\nu\tau)&=W(x,\nu)\;(\tau\in H^\perp)
 \end{aligned}\right\}.
\end{aligned}
\end{equation}
Replacing $Q,L_d$ by $P,R_d$ gives the formulas for $E^{\mathcal Z}$
and $\operatorname{End} E^{\mathcal Z}$.

The isomorphism
$\mathcal Z_\Lambda:\mathcal M_\Lambda\to
  \Gamma(\operatorname{Hom}(E^{\mathcal Z},F^{\mathcal Z}))$
over $X\cong(G/D)\times\widehat H$ is given on $S_0(G)$ by the Zak sum of
{\ifcsname b@E20\endcsname\cite[(22)]{E20}\else\cite[(22)]{Enstad}\fi},
\begin{equation}\label{eq:zak-bimodule-map}
 (\mathcal Z_\Lambda f)_{ij}(x,\omega)
 =\sqrt{Q\,\operatorname{vol}(G/D)}\sum_{h\in H} f(x+\gamma_i+\eta_j+h)\omega(h).
\end{equation}
The translations $T_\gamma$ ($\gamma\in\Gamma$) and modulations $M_\delta$
($\delta\in\Delta$) generate $A=C^*(\Lambda,c)$, with
$u_{(\gamma,\delta)}=M_\delta T_\gamma$.
We define the $*$-isomorphism through its generators
$\sigma_A^{\mathcal Z}:A\to\Gamma(\operatorname{End} F^{\mathcal Z})$ satisfies
\begin{equation}\label{eq:zak-left-generators}
 \sigma_A^{\mathcal Z}(T_\gamma)(x,\omega)=L_{-\gamma}(\omega),\qquad
 \sigma_A^{\mathcal Z}(M_\delta)(x,\omega)
 =\operatorname{diag}\bigl(\delta(x+\gamma_i)\bigr)_{i=1}^{Q},
\end{equation}
where $L_{-\gamma}$ uses the decomposition $(-\gamma,0)$.
Denote the analogous right algebra isomorphism by
$\sigma_B^{\mathcal Z}:B\to\Gamma(\operatorname{End} E^{\mathcal Z})$.

For every rational product lattice $\Lambda=\Gamma\times\Delta$ in $G\times\widehat G$,
we can explicitly construct the Zak bundles $E^{\mathcal Z},F^{\mathcal Z}$ and the
isomorphisms $\sigma_A^{\mathcal Z},\mathcal Z_\Lambda,\sigma_B^{\mathcal Z}$
using the formulas above. These isomorphisms give the commutative diagram following
Theorem~\ref{thm:heisenberg-bimodule}.
Sections~\ref{sec:matrix-bundles} and~\ref{sec:compatible-splittings} construct
$E,F$ and $\sigma_A,\Theta,\sigma_B$ for every rational lattice in $G\times\widehat G$,
including those that admit no product reduction.
The bundles $E,F$ of Theorem~\ref{thm:heisenberg-bimodule} and the Zak bundles
$E^{\mathcal Z},F^{\mathcal Z}$ above differ by a common Hermitian line
bundle $\ell\to X$, with the following unitary identifications.
\begin{equation}\label{eq:zak-line-twist}
 E^{\mathcal Z}\cong E\otimes\ell,\qquad F^{\mathcal Z}\cong F\otimes\ell,\qquad
 \mathcal Z_\Lambda(f)=\Theta(f)\otimes\mathrm{id}_\ell\quad(f\in\mathcal M_\Lambda).
\end{equation}
Thus  the bimodule isomorphism of
Theorem~\ref{thm:heisenberg-bimodule} is equivalent under~\eqref{eq:zak-line-twist}
to the Zak form~\eqref{eq:zak-bimodule-map} of the Zibulski--Zeevi
representation~\cite[Corollary~4.4]{JakobsenLemvig}.
\end{remark}
\subsection{The equivalence of Gabor frame existence and complex bundle embeddings}

Let $\Lambda\subset G\times\widehat G$ be a rational lattice for a second countable
LCA group $G$. For $X=\widehat R$, where $R=\Lambda\cap\Lambda^\circ$, and let
$E,F\to X$ be the compatible bundles of ranks $P,Q$ from Section~\ref{sec:compatible-splittings}.
For $g\in\CM_\Lambda$, let $H_g=\Theta(g)\in\Gamma(\Hom(E,F))$.

\begin{lemma}\label{lem:gram-generators}
Let $k\ge1$ and $H_1,\ldots,H_k\in\Gamma(\Hom(E,F))$. Set
\begin{equation}\label{eq:stack}
 T=(H_1,\ldots,H_k)^T:E\longrightarrow F^{\oplus k},
 \qquad D=T^*T=\sum_{j=1}^k H_j^*H_j\in\Gamma(\End E).
\end{equation}
The following conditions are equivalent.
\begin{enumerate}
\item[\textup{(i)}] $T$ is a complex bundle embedding.
\item[\textup{(ii)}] $D$ is invertible in $\Gamma(\End E)$.
\item[\textup{(iii)}] $\Gamma(\Hom(E,F))=\operatorname{span}_{\Gamma(\End F)}\{H_1,\ldots,H_k\}$.
\end{enumerate}
\end{lemma}
\begin{proof}
\(\mathrm{(i)}\Leftrightarrow\mathrm{(ii)}\): For every $x\in X$ and $e\in E_x$,
\[
 \langle D_xe,e\rangle=\sum_{j=1}^k\|H_j(x)e\|^2,\qquad
 \ker D_x=\ker T_x=\bigcap_{j=1}^k\ker H_j(x).
\]
Thus \textup{(i)} means that $D_x\in\End(E_x)$ is positive definite for every $x\in X$.
By continuity and compactness, this is equivalent to $D$ being invertible in $\Gamma(\End E)$.

\noindent\(\mathrm{(ii)}\Rightarrow\mathrm{(iii)}\): For every $H\in\Gamma(\Hom(E,F))$,
\begin{equation}\label{eq:generate}
 H=HD^{-1}D=\sum_{j=1}^k(HD^{-1}H_j^*)H_j,\qquad
 HD^{-1}H_j^*\in\Gamma(\End F).
\end{equation}

\noindent\(\mathrm{(iii)}\Rightarrow\mathrm{(i)}\): Assume that $T$ is not a bundle embedding.
Then there is an $x\in X$ with $\ker T_x\ne\{0\}$. Fix $0\ne e\in\ker T_x$.
Then for all $a_j\in\Gamma(\End F)$,
$(\sum_j a_jH_j)(x)e=\sum_j a_j(x)H_j(x)e=0$.

Choose $L:E_x\to F_x$ with $Le\ne0$. Fix frames for $E$ and $F$ on any common trivializing neighborhood $U$ of $x$.
Take $\varphi\in C(X)$ with $\varphi(x)=1$ and $\operatorname{supp}\varphi\subset U$.
Using the matrix of $L$ in these frames, define $H\in\Gamma(\Hom(E,F))$ by
\[
 H(y)=
 \begin{cases}
   \varphi(y)L, & y\in U,\\
   0, & y\notin U.
 \end{cases}
\]
Then $H(x)e=Le\ne0$, contradicting \textup{(iii)}.
\end{proof}

\newtheorem*{citedtheorem}{Theorem \cite[Theorem~3.16]{AE}}
\begin{citedtheorem}
Let $g_1,\ldots,g_k\in\CM_\Lambda$. Then $\CM_\Lambda=\operatorname{span}_A\{g_1,\ldots,g_k\}$
if and only if $\{\pi(\lambda)g_j:\lambda\in\Lambda,\ 1\le j\le k\}$ is a frame for $L^2(G)$.
\end{citedtheorem}

\begin{theorem}\label{thm:embedding-frame}
For each integer $k\ge1$, the following are equivalent.
\begin{enumerate}
\item[\textup{(i)}] There is a $k$-window Gabor frame on $\Lambda$ with windows in $S_0(G)$.
\item[\textup{(ii)}] There is a $k$-window Parseval Gabor frame on $\Lambda$ with windows in $S_0(G)$.
\item[\textup{(iii)}] There is a complex vector bundle embedding $E\hookrightarrow F^{\oplus k}$.
\item[\textup{(iv)}] There is a $k$-window Gabor frame on $\Lambda$ with windows in $\CM_\Lambda$.
\end{enumerate}
\end{theorem}
\begin{proof}
By the bimodule isomorphism $\Theta$ of Theorem~\ref{thm:heisenberg-bimodule},
every bundle map $T:E\to F^{\oplus k}$ has components $H_{g_j}=\Theta(g_j)$
for unique $g_1,\ldots,g_k\in\CM_\Lambda$. Lemma~\ref{lem:gram-generators} gives
\[
 T\text{ is an embedding}
 \quad\Longleftrightarrow\quad
 \CM_\Lambda=\operatorname{span}_A\{g_1,\ldots,g_k\}.
\]
By \cite[Theorem~3.16]{AE}, these $g_j$ generate $\CM_\Lambda$ if and only if
their Gabor system is a frame for $L^2(G)$. This proves \textup{(iii)}$\Leftrightarrow$\textup{(iv)}.
Since $S_0(G)$ is dense in the module norm, any generating $k$-tuple can be
approximated by a generating $k$-tuple in $S_0(G)$
\cite[Proposition~3.3]{BEV}. Thus \textup{(iv)} implies \textup{(i)}.

Given frame windows $g_1,\ldots,g_k$ as in \textup{(i)}, the element
$D=\sum_{i=1}^k\langle g_i,g_i\rangle_B$ is positive and invertible in $B$
and belongs to $\ell^1(\Lambda^\circ,c)^{\mathrm{op}}$.
This algebra is spectrally invariant in $B$ and acts on $S_0(G)$
\cite[Propositions~3.13 and~3.14]{AL}. Hence the normalized windows
\begin{equation}\label{eq:parseval}
 h_j=g_j\cdot D^{-1/2}\in S_0(G),\qquad 1\le j\le k,
\end{equation}
generate a Parseval Gabor frame for $L^2(G)$
\cite[Propositions~2.6(ii)--(iii) and~4.10]{AL}. This proves \textup{(i)}$\Rightarrow$\textup{(ii)}.
Finally, \textup{(ii)} implies \textup{(iv)} since $S_0(G)\subset\CM_\Lambda$.
\end{proof}

\section{The stable cohomotopy Euler obstruction}\label{sec:euler}
In this section,  we show that the stable cohomotopy Euler class is a complete obstruction to the existence of a bundle embedding $E\hookrightarrow F^{\oplus k}$ in section \ref{sec:construction}  and use this criterion to prove our main Theorem \ref{thm:main}.
\subsection{Stable cohomotopy Euler class} \label{subsec:euler}
In this subsection, we associate a stable cohomotopy Euler class to the bundle embedding problem $E\hookrightarrow F^{\oplus k}$ and show that it vanishes whenever such an embedding exists.

First, we briefly recall the definition of twisted stable cohomotopy and stable cohomotopy Euler class over finite CW complexes in \cite[Part II, Definition 3.3,4.3]{CJ} .

Let
$\xi\to B$ be a real rank-$n$ bundle over a finite CW complex. Its
\emph{fiberwise one-point compactification} $S_B^\xi\to B$ has fiber
$\xi_b\cup\{\infty\}$ over $b \in B$.  Write $\varepsilon_B^m=B\times\R^m$ and $S_B^0=B\times S^0$. The \emph{twisted stable cohomotopy group} of $\xi \to B$ is
\begin{equation}\label{eq:twisted cohomotopy}
 \omega_B^0\{S_B^0;S_B^\xi\}
 =\varinjlim_m
[S_B^{\varepsilon_B^m},S_B^{\xi\oplus\varepsilon_B^m}]_B,
\end{equation}
where $[-,-]_B$ denotes the set of fiberwise pointed homotopy classes
of maps, and the direct limit is taken under fiberwise suspension.
\begin{definition}\label{def:stable cohomotopy euler class}
Let
$\xi\to B$ be a real rank-$n$ bundle over a finite CW complex. 
The zero section of $\xi$ determines a fiberwise pointed map over $B$,
\[
 z_\xi:S_B^0\longrightarrow S_B^\xi,\qquad
 z_\xi(b,0)=0_b,\quad z_\xi(b,\infty)=\infty_b.
\]
Its stable class 
\[
 \eu(\xi)=[z_\xi]\in\omega_B^0\{S_B^0;S_B^\xi\}.
\]
is called the \emph{stable
cohomotopy Euler class} of the vector bundle $\xi$.
\end{definition}
\begin{proposition}[{\cite[Part II, Propsition 4.4,4.7]{CJ}}] \label{prop:stable cohomotopy euler class}
   Let $\xi$ be a vector bundle
over $B$. 
\begin{enumerate}[label=\textup{(\roman*)}]
    \item Let $f: B' \to B$ be a map from a finite CW complex $B'$. Then $\eu(f^*\xi)=f^*\eu(\xi)$.
    \item Let $\eta$ be a  second vector bundle over $B$. Then $\eu(\xi\oplus\eta)=\eu(\xi)\eu(\eta)$.
    \item Suppose that $\xi$ admits a nowhere-zero section. Then $\eu(\xi)=0$. 
\end{enumerate}
\end{proposition}
For our embedding problem $E\hookrightarrow F^{\oplus k}$. Recall that
\[
 \pi_Y:Y=\PP(E)\longrightarrow X,\qquad
 \CL\subset\pi_Y^*E,\qquad \CV=\CL^*\otimes\pi_Y^*F.
\]
Note that the projective bundle $Y=\mathbb P(E)$ over $X=\widehat R$ need not be a finite CW complex. We adopt the following direct-limit definition of the stable cohomotopy Euler class of $\CV^{\oplus k}\to Y$.

By the structure of compact abelian groups, we write $X\cong\varprojlim_i X_i$, where each $X_i$ is a compact abelian
Lie quotient and hence a finite disjoint union of tori. Let $q_i:X\to X_i$
and $\gamma_{ji}:X_j\to X_i$ be the projections and bonding maps,
respectively. Applying \cite[Proposition 6.2]{KSS} to the  classifying maps
for  $E$ and $F$ into finite dimensional complex Grassmannians 
and using \cite[Theorem 1.6]{HVBK}, we obtain descended bundles $E_i,F_i$
over a $X_i$ such that
\[
E\cong q_i^*E_i,\qquad F\cong q_i^*F_i.
\]
 For $j \geq i$, define $E_j=\gamma_{ji}^*E_i,F_j=\gamma_{ji}^* F_i$.  Let $\pi_j:Y_j=\PP(E_j)\to X_j$ be the
projective bundle with tautological line bundle $\CL_j$, and define the vector bundle
\[
\xi_{k,j}:=(\CL_j^*\otimes\pi_j^*(F_j^{\oplus k}))_{\R} \longrightarrow Y_j.
\]
 By construction, all these objects are compatible with pullback and we have $Y\cong\varprojlim_{j\ge i}Y_j$.
Without loss of generality, we assume $E_i$ is smooth by the Whitney approximation theorem. Then $Y_j$ has a finite CW structure for each $j\geq i$. 

For any $j\ge i$, we  now define  the \emph{stable cohomotopy Euler class} of $\CV^{\oplus k}$ by
\begin{equation} \label{eq: stable cohonmotopu euler class}
\eu(\CV^{\oplus k}):=\iota_j\bigl(\eu(\xi_{k,j})\bigr)
\in \varinjlim_{\ell\ge i}
\omega_{Y_\ell}^0\{Y_\ell\times S^0;S_{Y_\ell}^{\xi_{k,\ell}}\},
\end{equation}
where $\iota_j$ is the canonical map from the $j$-th group to the direct limit. This definition  is independent of $j$ by Proposition \ref{prop:stable cohomotopy euler class} (i).

\begin{remark}\label{rmk:tensor line euler}
    Tensoring bundles $E$ and $F$ with the same line bundle $L\to X$ preserves the stable cohomotopy Euler class. Indeed, under the canonical
identification $\PP(E\otimes L)\cong\PP(E)$,  the tautological line
becomes $\CL\otimes\pi_Y^*L$. Consequently,
\[
 (\CL\otimes\pi_Y^*L)^*\otimes\pi_Y^*(F\otimes L)
 \cong\CL^*\otimes\pi_Y^*F.
\]
Thus the stable cohomotopy Euler classes agree over $Y_j$ for some index $j$, and hence in the direct limit.
\end{remark}

We end this subsection with the following Proposition.
\begin{proposition} \label{prop:embedding necessity}
Let $E,F$ be vector bundles over a compact abelian group $X$. Suppose $E\hookrightarrow F^{\oplus k}$. Then
$
 \eu(\CV^{\oplus k})=0$.
 \end{proposition}
\begin{proof}
  Suppose that $T:E\hookrightarrow F^{\oplus k}$ is a bundle embedding. There exists a subbundle $C=T(E)^\perp \subset F^{\oplus k}$ such that $E\oplus C\cong F^{\oplus k}$. By the same argument as for $E$ and $F$, we assume $C \cong q_i^*C_i$ for some bundle $C_i$. It follows from \cite[Proposition~6.2]{KSS} that $E_j\oplus C_j\cong F_j^{\oplus k}$ for some $j\geq i$. Then there is an embedding $T_j:E_j\hookrightarrow F_j^{\oplus k}$ and $T_j$
defines a section \[s_{T_j}(x,\ell)=T_{j,x}|_\ell\in\Hom_{\C}(\ell,F_{j,x}^{\oplus k})=(\xi_{k,j})_{(x,\ell)}.\] This section is nowhere zero because $T_{j,x}$ is injective. So $e_{\mathbb S}(\xi_{k,j})=0$ by Proposition \ref{prop:stable cohomotopy euler class} (iii). Passing to the direct limit gives
$\eu(\CV^{\oplus k})=\iota_j\bigl(e_{\mathbb S}(\xi_{k,j})\bigr)=0$.
\end{proof}
\subsection{Embeddings over low-dimensional bases}
In this subsection, we study the bundle embedding problem over a finite CW complex.
For integers $1\le P\le N$, let $V_P(\C^N)$ be the complex Stiefel
manifold of isometric linear maps $\C^P\to\C^N$. Define
\[
 J_{P,N}=\Gamma (\CP^{P-1},S(\CL^*\otimes\C^N)),
\]
where $S$ denotes the unit sphere bundle.
Restriction to lines defines
\begin{equation}\label{eq:linearization}
 \lambda_{P,N}:V_P(\C^N)\longrightarrow J_{P,N},\qquad
 T\longmapsto(\ell\longmapsto T|_\ell).
\end{equation}

\begin{lemma}\label{lem:connectivity}
If $r=N-P\ge0$, the map $\lambda_{P,N}$ is
$4r+1$-connected.
\end{lemma}
\begin{proof}
For $P=1$. Since $V_1(\C^N)=J_{1,N}=S^{2N-1}$, the map $\lambda_{1,N}$ is $\infty$-connected. 
For $P\ge2$, consider the map 
\[q:V_P(\C^N) \longrightarrow V_{P-1}(\C^{N}), \qquad (v_1,\dots,v_p) \longmapsto (v_1,\dots,v_{p-1}).\]
Then its fiber $q^{-1}(v_1,\dots,v_{p-1})=S(\spn_{\C}\{v_1,\dots,v_{p-1}\}^\bot )\cong S^{2r+1}$. Let $R:J_{P,N} \to J_{P-1,N}$ be the restriction map defined by $R(s)=s|_{\CP^{p-2}}$. Since $R\circ\lambda_{P,N}=\lambda_{P-1,N}\circ q$, the right-hand
square below commutes. Let $\iota_{P-1}:\C^{P-1}\hookrightarrow\C^N$ be the standard
inclusion, and let $s_0=\lambda_{P-1,N}(\iota_{P-1})$.
Taking homotopy fibers over $\iota_{P-1}$ and
 $s_0$, respectively,
one has the following homotopy-commutative diagram:
\begin{equation}\label{eq:fibrations}
\begin{CD}
 S^{2r+1} @>>> V_P(\C^N) @>q>> V_{P-1}(\C^N)\\
 @V\eta^{2P-2} VV @V\lambda_{P,N}VV @VV\lambda_{P-1,N}V\\
 \Omega^{2P-2}S^{2N-1} @>>> J_{P,N} @>R>> J_{P-1,N}.
\end{CD}
\end{equation}
Since $q$ is the projection of the standard complex Stiefel bundle, it is a  fibration by
\cite[Proposition 4.48]{HAT}. Since $\CP^{P-2}$ is a CW subcomplex of $\CP^{P-1}$,
the restriction map $R$
is a  fibration by \cite[Lemma 6.1.2]{W}. Note that \[\CP^{P-1}=\CP^{P-2} \cup_{\chi \setminus \partial D^{P-2}}D^{2P-2},\] where the characteristic map 
$\chi:D^{2P-2} \to \CP^{P-1}$ is defined by $a\mapsto [(a,\sqrt{1-\|a\|^2})]$.
 We trivialize the pull-back sphere bundle $S(\CL^*\otimes\C^N)$ over $\chi$. Then every section $s\in J_{P-1,N}$ determines a boundary map $\beta(s):\partial D^{P-2}\to S^{2N-1}$. Therefore, one has 
 \[R^{-1}(s)\cong\{h:D^{2P-2}\to S^{2N-1}: h|_{\partial D^{2P-2}}=\beta(s)\}.\] 
  It follows that the top-cell extension obstruction lies in $\pi_{2P-3}(S^{2N-1})=0$, which implies that $R$ is surjective. Moreover, $J_{P,N}$ and $J_{P-1,N}$ are path connected as $\pi_d(S^{2N-1})=0$ for all $d\leq 2P-2$.

We now show $R^{-1}(s_0)\simeq \Omega^{2P-2}S^{2N-1}$. 
Let $\Phi$ be the induced map on the fibers
\[
\Phi:q^{-1}(\iota_{P-1})\cong S^{2r+1}\longrightarrow R^{-1}(s_0),
\qquad T\longmapsto\lambda_{P,N}(T).
\]
Let $v\in S^{2r+1}$, one has $T_v(w,z)=(w,zv)$ for $w\in \C^{P-1},z\in \C^{r+1}$. Using the characteristic map, one has
 \[\Phi(v)(a)=(a,\sqrt{1-\|a\|^2}v), \qquad a\in D^{2P-2}.\]
 Fix $v_0\in S^{2r+1}$. Set $C=\Phi(v_0)(D^{2P-2})\cong D^{2P-2}$ and let $\rho: S^{2N-1} \to S^{2N-1} / C$ be a homotopy equivalence. Define
 \[\Psi: R^{-1}(s_0) \longrightarrow \Omega^{2P-2}(S^{2N-1}/C), \qquad \Phi(h)([a])=\rho(h(a)).\]
It follows from \cite[Proposition 4.3.1(v)]{MS} and \cite[Proposition 4.3.5(ii)]{MS} that $\Psi$ is a  homotopy equivalence. Next, the adoint of $\Psi \circ \Phi$
 is
 \[F:\Sigma^{2P-2}S^{2r+1}\longrightarrow S^{2N-1}/C,\qquad F([a,v])= (\Psi \circ \Phi)(v)[a]=[(a,\sqrt{1- \|a\|^2}v)].\]
Then $F$ is a homeomorphism from the definition. Recall that the unit of the $2P-2$-fold suspension–loop adjunction at $S^{2r+1}$ is defined by 
\[\eta^{2P-2}: S^{2r+1} \longrightarrow \Omega^{2P-2}S^{2N-1}, \qquad
\eta^{2P-2}(v)(u)=[u,v].\]
It follows that 
\[\Psi\circ \Phi=\Omega^{2P-2}F \circ \eta^{2p-2}.\]
Thus, $R^{-1}(s_0)\simeq \Omega^{2P-2}S^{2N-1}$. 
 
Finally, we prove the $4r+1$-connectivity for $\lambda_{P,N}$ by induction on $P$. Assume that $\lambda_{P-1,N}$ is $4r+5$-connected.
Freudenthal suspension \cite[Corollary 4.24]{HAT} gives
$(4r+1)$-connectivity for
$\eta^{2P-2}$.
By \cite[Theorem 4.41]{HAT},
the homotopy exact sequences implies the $4r+1$-connectivity of the middle map $\lambda_{P,N}$ in \eqref{eq:fibrations}.
\end{proof}

The following result shows the stable Euler class is a complete obstruction to bundle embeddings over low-dimensional bases.
\begin{proposition}
\label{prop:low dimension}
Let $E,W$ be Hermitian bundles of ranks $P,N$ over a finite CW
complex $Z$. Write $\pi_Z:\PP(E)\to Z$ and let $\CL$ be the
tautological line. If $r:=N-P \geq 0$ and $\dim Z\le4r+1$, then
\begin{equation}\label{eq:metastable}
 E\hookrightarrow W
 \quad\Longleftrightarrow\quad
 \eu\bigl((\CL^*\otimes\pi_Z^*W)_{\R}\bigr)=0
 \quad\text{on }\PP(E).
\end{equation}
\end{proposition}
\begin{proof}
An embedding gives the nowhere-zero section
$(x,\ell)\mapsto T_x|_\ell$, so the stable cohomotopy Euler class vanishes by Proposition \ref{prop:stable cohomotopy euler class} (3).

For the converse, suppose that the Euler class is zero.
The fiber bundle $\PP(E)$ over $Z$ has fiber $\CP^{p-1}$. By \cite[Proposition 2.28]{HVBK}, 
one has 
\[
 \dim_{\R}\PP(E)\leq \dim Z+ \dim_{\R} \CP^{p-1}
 \leq 4r+1+ 2P-2 \leq 4N-3.
\]
Since  the vector bundle $(\CL^*\otimes\pi_Z^*W)_{\R}$  over $\PP(E)$ has real rank $2N$. Applying \cite[Part II, Proposition 4.16(a)]{CJ}, there exists 
a nowhere-zero section $s\in \Gamma(\PP(E),\CL^*\otimes\pi_Z^*W)$. Normalizing it, we assume that $s\in \Gamma(\PP(E),S(\CL^*\otimes\pi_Z^*W)) $.

For each $x\in Z$, define
\[I_x=\{T \in\Hom_{\C}(E_x,W_x):T^*T= \id_{E_x} \}, \qquad J_x=\Gamma(\PP(E_x), S(\CL_x^*\otimes\pi_Z^*W_x)).
\] 
Set
\[
\CI=\coprod_{x\in Z}\mathcal I_x,
\qquad
\CJ=\coprod_{x\in Z}\mathcal J_x,
\]
with natural projections $\pi_{\CI}$ and $\pi_{\CJ}$ to $Z$. Equip $\CI$ and $\CJ$ with the bundle topologies induced by local unitary frames of $E$ and $W$. Then the projections are fiber bundles over $Z$, with local trivializations
\[
\CI|_U\cong U\times V_P(\C^N),
\qquad
\CJ|_U\cong U\times J_{P,N}
.\]
 For $g\in U(P), h\in U(N), T\in V_P(\C^N) $ and $\ell\in\CP^{P-1}$, we have
\[
(hTg^{-1})|_\ell
=
h\circ\bigl(T|_{g^{-1}\ell}\bigr)
\circ\bigl(g^{-1}|_\ell\bigr).
\]
Thus, the map $\lambda_{P,N}$ is $U(P)\times U(N)$-equivariant. Consequently, the maps $\id_U\times\lambda_{P,N}$
are compatible and define a continuous bundle map
\[
\Lambda:\CI\longrightarrow \CJ,
\qquad
\Lambda_x(T)(\ell)=T|_\ell.
\]
Note that the unit section $s\in \Gamma(\PP(E),S(\CL^*\otimes\pi_Z^*W))$ induces a continuous section $\sigma\in \Gamma(Z,\CJ)$ defined by
$\sigma(x)(\ell)=s(x,\ell)$. Now we 
define
\[
\CM=
\{
(x,T,\gamma): x\in Z,
T\in\CI_x,\gamma\in \CJ_x^I,\gamma(0)=\Lambda_x(T),\gamma(1)=\sigma(x)
\},
\qquad
q(x,T,\gamma)=x.
\]

We now claim $q:\CM \to  Z$ is a fibration. Indeed,
set
\[D=\{(s_0,s_1,w)\in \CJ \times \CJ \times Z^I:\pi_{\CJ}(s_0)=w(0),\pi_{\CJ}(s_1)=w(1) \}.\] Define
\
\begin{align*}
    \Delta &:\CJ^I \longrightarrow D,
   \qquad \gamma \longmapsto \bigl(\gamma(0),\gamma(1),\pi_{\CJ}\circ\gamma\bigr), \\
\beta &: \CI \longrightarrow D, \qquad T \longmapsto \bigl(\Lambda(T),\sigma(x),c_x\bigr), 
\end{align*}
where $x=\pi_{\CI}(T), c_x(t)=x$.  
Applying \cite[Theorem 4.3.1(iv)]{MS} with $i:\partial I \hookrightarrow I$ and $p=\pi_{\CJ}$, we have $\Delta$ is a fibration. Define $\rho:\CM \to\CI , \rho(x,T,\gamma)=T$. Because $\CM \cong\CI \times _D \CJ^{I}$ via $(x,T,\gamma) \mapsto (T,\gamma)$, the map $\rho$ is the pullback of $\Delta$ along $\beta$. Thus $q=\pi_{\CI} \circ \rho$ is a fibration.

We finally show that $q$ admits a section.
For each $x\in Z$, the fiber is
\[
q^{-1}(x)
\cong
\operatorname{hofib}_{\sigma(x)}(\Lambda_x).
\]
It follows from Lemma~\ref{lem:connectivity} that $\Lambda_x$ is $4r+1$-connected, which implies fibers  are $4r$-connected. Since $\dim Z \le 4r+1$, by the obstruction theory \cite[Theorem 4.11]{C}, there are no obstructions to constructing a section inductively on the skeleta of $Z$.
Thus
$q$ admits a continuous section $x\mapsto(x,T_x,\gamma_x)$. Hence, the projection 
$x\mapsto T_x$ is a  continuous section  in $\Gamma(Z,\CI)$, which induces a complex-linear isometric bundle embedding $T=(T_x): E\hookrightarrow W$. 
\end{proof}

\subsection{Projectively flat bundles on a torus}

Recall that a Hermitian vector bundle of rank $n$ is called \emph{projectively flat} if its
associated principal $\PU(n)$-bundle admits a flat connection.
On a torus this is equivalent to admitting a unitary connection with scalar curvature.
In this subsection, let
$T=\R^D/\Gamma$, where $\Gamma\cong\Z^D$ is a full lattice. For a complex vector bundle $V$ of positive rank on $T$, we call the class $\omega :=c_1(V) / \rank V\in H^2(T;\Q)$ its \emph{slope}. Under  the identification 
$H^2(T;\Q)\cong\Alt^2(\Gamma,\Q)$ 
(see \cite[Example 3.13]{HAT}), we 
define
\[
 \chi_\omega(v,w)=e^{2\pi i\omega(v,w)},\qquad
 \Gamma_\omega=\rad\chi_\omega.
\]

The following lemma is a uniqueness and decomposition statement for projectively flat bundles on a torus. 
\begin{lemma}\label{lem:classification}
Let $V\to T$ be a projectively flat Hermitian bundle with rank $n>0$
and slope $\omega$. 
Then $[\Gamma:\Gamma_\omega]=d_\omega^2$ for some $ d_\omega\mid n$, and
there exists a projectively flat rank-$d_\omega$ bundle $U_\omega$ of slope
$\omega$, depending only on $\omega$ up to isomorphism such that
 \[V\cong U_\omega^{\oplus n/d_\omega}.\]
\end{lemma}

\begin{proof}  
Choose a projectively flat unitary connection $\nabla$ on $V$ with curvature $R^\nabla=\alpha\,\mathrm{id}_V$. Let $\Omega$ be the translation-invariant representative of $\omega$. Then one has $\alpha+2\pi i \Omega=\mathrm d\beta$ for some scalar 1-form $\beta$. Now consider new connection and associated curvature \[\nabla_0:=\nabla -\beta \id _V, \qquad R^{\nabla_0}= -2\pi i \Omega \id_V.\] 
Let \(q:\mathbb R^D \to T\) be the quotient map. Set $a_x(v)=-\pi i q^*\Omega(x,v)$. 
 Since $\Omega$ is a constant-coefficient 2-form, one has $\text{d}a= - 2\pi i q^*\Omega$. Using Cartan’s second structure equation, we obtain that the connection $\nabla':= q^*\nabla_0 -a I_n$
is flat. As $\R^D$ is simply connected, we may choose a global parallel unitary frame for $\nabla'$, in which
\[q^* \nabla_0=\text{d} +a I_n.\]
For $\lambda\in\Gamma$, let $t_\lambda(x)=x+\lambda$ be the corresponding deck transformation of $q$. 
In the chosen unitary frame, the action of $t_{\lambda}$ on $q^*V$ induces an isomorphism of Hermitian vector bundles 
\begin{equation}\label{equivalence V}
    V\cong(\mathbb R^D\times\mathbb C^n)/{\sim},
\qquad
(x,z)\sim(x+\lambda,g_\lambda(x)z).
\end{equation}
where \(g_\lambda:\mathbb R^D\to U(n)\) is the corresponding smooth factor of automorphy (see \cite[section 4.7]{K}). Then the connection transformation formula yields
\[a I_n = g_{\lambda}^{-1}(t_{\lambda}^*a)I_n g_{\lambda}+g_{\lambda}^{-1} \text{d} g_{\lambda}.\]
It follows that $\text{d} g_{\lambda}= \pi i \Omega(\lambda,\text{d}x) g_{\lambda}$. By the connectedness of $\R^D$, we have
    \[g_{\lambda}(x)=e^{i\pi \Omega(\lambda, \text{d}x)}U_{\lambda}, \qquad U_{\lambda}=g_{\lambda}(0)\in U(n),\]
where $U_{\lambda}$ is independent of $x$. Moreover, the cocycle identity yields 
\[U_{\lambda}U_{\mu}=\sigma(\lambda,\mu)U_{\lambda+ \mu}, \qquad \sigma(\lambda, \mu )= e^{-\pi i \Omega(\lambda, \mu)}. \]

 We now decompose $V$.
Write $\C^n =\bigoplus_{j=1}^m W_j $ as an orthogonal direct sum of  irreducible invariant subspaces for the family $\{U_{\lambda}\}_{\lambda \in \Gamma}$. Let $\CA= C^*(\Gamma,\sigma)$ with canonical generators $u_{\lambda}$. Let $\rho_j:\CA \longrightarrow \End_{\C}(W_j)$ be the irreducible representation on $W_j$ defined by $\rho_j(u_{\lambda})=U_{\lambda}|_{W_j}$.  
 Let $\gamma \in \Gamma_\omega$, one has $U_{\lambda}U_{\mu}=U_{\mu} U_{\lambda}$ for all $\lambda \in \Gamma$. By Schur's Lemma,
 $\rho_j$ has a central character $\varphi_j:Z(\CA) \longrightarrow \C$ determined by
$\rho_j(z)=\varphi_j(z)\id_{W_j}
$
 and a unique scalar $\xi_j(\gamma)=\varphi_j(u_{\gamma})$ such that
 $U_\gamma|_{W_j}= \xi_j(\gamma) \id_{W_j}$ for $\gamma \in \Gamma_{\omega}$.
Set \[\CA_{\varphi_j}=\CA / \overline{\langle u_{\gamma}-\xi_j(\gamma)1_{\CA}:\gamma \in \Gamma_{\omega} \rangle }.\]
It follows from \cite[section 1]{ER} that $\CA_{\varphi_j} \cong M_{d_{\omega}}(\C)$ with $d_{\omega}^2=[\Gamma:\Gamma_{\omega}]$.
Thus $\dim W_j =d_{\omega}$ and $m=n/d_{\omega}$. Denoted by $g_{\lambda}(x)=e^{\pi i \Omega(\lambda,x)}U_{\lambda}|_{W_j}$. Define 
\[V_j=(\mathbb R^D\times W_j)/{\sim},
\qquad
(x,z)\sim(x+\lambda,g_{\lambda}^{(j)}(x) z).\] 
It follows from \eqref{equivalence V} that $V \cong \bigoplus_{j=1}^{n/d_{\omega}} V_j$. 
From our construction, the restriction of $q^*\nabla_0$ to $\R^D\times W_j$ descends to a connection $\nabla_j$ on $V_j$, with curvature
$R^{\nabla_j}=-2\pi i\,\Omega\,\mathrm{id}_{V_j}.$
As $\rank V_j=\dim_{\mathbb C}W_j=d_\omega$, one has $c_1(V_j)=[i/2\pi \Tr R^{\nabla_j}]=d_{\omega}\omega$. Thus each bundle $V_j$ is projectively flat and has slope $\omega$.

Finally, we show that $V_j \cong V_1$ for all $1\leq j \leq n/d_{\omega}$. Set $\eta_j(\gamma)=\xi_j(\gamma)/\xi _1(\gamma)$ for $\gamma \in \Gamma_{\omega}$. Then $\eta_j$ is a character of $\Gamma_{\omega}$. Extending it to a character $\chi_j$ on $\Gamma$. Let $\rho_1^{\chi_j}$ be a irreducible representation of $\mathcal A$ on $W_1$ determined by
\[
\rho_1^{\chi_j}(u_\lambda)
=\chi_j(\lambda)\rho_1(u_\lambda),
\qquad \lambda\in\Gamma.
\] Since the irreducible representations $\rho_1^{\chi_j}$ and $\rho_{j}$ have the same central character $\varphi_j$ and $\CA_{\varphi_j} \cong M_{d_{\omega}}(\C)$, they are unitarily equivalent. So we choose unitary bases such that
\[U_\lambda|_{W_j}=\chi_j(\lambda)U_\lambda|_{W_1}.\]
Extending $\chi_j$ to $\R^D$, still denoted by $\chi_j$. One has \[
\chi_j(x+\lambda)\,g_\lambda^{(1)}(x)
=g_\lambda^{(j)}(x)\,\chi_j(x).
\]
Therefore, multiplication by $\chi_j(x)$ induces to a smooth bundle isomorphism
\[
\Psi_j:V_1\longrightarrow V_j,\qquad
[x,z]_1\longmapsto[x,\chi_j(x)z]_j.
\]
Taking $U_{\omega}=V_1$, we have already obtained the desired decomposition of $V$. Since $\Omega$ and $\sigma$ depend only on $\omega$, the bundle $U_{\omega}$ depends only on $\omega$.
\end{proof}

\begin{corollary}\label{cor:support}
Suppose $\Gamma=\Gamma_0\oplus\Gamma_1$ and $V\to T$ is projectively flat,
with slope $\omega$ satisfying
\[
 \omega(v,w)=0,\qquad v\in\Gamma_0,\ w\in\Gamma.
\]
Then $V$ is isomorphic to the pullback of a bundle on
$T_1=(\Gamma_1\otimes_{\Z}\R)/\Gamma_1$ under the product projection
$T\to T_1$.
\end{corollary}

\begin{proof}
Let $T_0=(\Gamma_0\otimes_{\Z}\R)/\Gamma_0$. Then $T_0 \times T_1 \cong T$ via $([x_0],[x_1])\mapsto [x_0 +x_1]$. Define
\[p:T_0 \times T_1 \longrightarrow T_1, \qquad (t_0,t_1)\longmapsto t_1.\]
\[i:T_1\longrightarrow T_0 \times T_1 , \qquad t_1\longmapsto (0,t_1).\]
Consider the bundle $\widetilde{V}=p^* i^* V$. It has $\rank \tilde V =n$ and is  projectively flat. It follows that $c_1(\widetilde{V})/n= p^* i^* \omega$. Since $H^2(T;\Q)\cong\Alt^2(\Gamma,\Q)$. Take $u=u_0+u_1,v=v_0+v_1$ with $u_i,v_i \in \Gamma_i, i=0,1$. Under the assumption, one has 
$\omega(u,v)=\omega(u_1,v_1).$ It follows that $(p^* i^* w)(u,v)=\omega_1(u,v)=\omega(u,v)$. Therefore, we have  $c_1(\widetilde{V})/n= \omega$.
By Lemma \ref{lem:classification}, one has $V\cong \widetilde{V}=p^*(i^*V)$. Taking $i^*V$ as the bundle on $T_1$ proves the assertion.
\end{proof}

Let $E,F$ be projectively flat bundles on $T$, with
ranks $P,Q$ and slopes $\alpha,\beta$. Denote by $\delta=\beta-\alpha$. 
Set $g=\gcd(P,Q)$. For $g>1$, let $v_p(g)$ be the exponent of prime $p$ in the prime factorization of $g$.
Denoted by $e(g)$ the largest exponent in the prime factorization of $g$. Set $e(1)=1$.
Define
\[
 K=\{v\in\Gamma:\delta(v,w)=0\text{ for every }w\in\Gamma\},
\]
\begin{equation}\label{group}
    H=\{f_v:\Gamma \longrightarrow \T \mid f_v(w)=e^{2\pi i \alpha (v,w)}, v\in K \}
\end{equation}
Note that $\alpha \in \Alt(\Gamma,\Q)$ implies  that $H$ is finite abelian group. Thus its minimum number of generators is defined by
\[
 s(H)=\max_{p\text{ prime}}
       \dim_{\mathbb F_p}(H/pH),
\]
with $s(\{1\})=0$.

The following proposition gives an upper bound on the dimension of the torus after tensoring both bundles with the same line bundle.
\begin{proposition}\label{prop:reduction} Let $E,F$ be projectively flat Hermitian bundles on $T$, with
ranks $P,Q$ and slopes $\alpha,\beta$, respectively. For $\delta=\beta-\alpha$, suppose that $\delta^t\neq 0$ and $\delta^{t+1}=0$.
Set $g=\gcd(P,Q)$.
There are a line bundle
$L\to T$ and a projection $q:T\to T'$ onto a torus such that $q$ admits a section and
\[
 E\otimes L^{-1}\cong q^*E',\qquad
 F\otimes L^{-1}\cong q^*F',\]
\[ \dim T'\le2t+s(H)\le2t+2e(g).\]
\end{proposition}

\begin{proof}
First we decompose $\Gamma$ and $K$. Because $\delta^t\neq 0$ and $\delta^{t+1}=0$, its alternating form has rank $2t$. It follows that $\rank K =D-2t$.
We claim the subgroup $K$ is primitive. Indeed if $mv\in K$ for a nonzero integer $m$,
then $m\delta(v,w)=0$ in $\Q$ for every $w$, so $v\in K$. Thus  $\Gamma /K$ is torison-free. It follows that there exists a subgroup $S$ such that 
\[
 \Gamma=K\oplus S,\qquad \rank S=2t.
\]
Note that
\[
 H\cong K/(K\cap\rad\chi_\alpha)
       =K/(K\cap\rad\chi_\beta).
\]
Thus $H$ embeds into both finite groups
$\Gamma/\rad\chi_\alpha$ and $\Gamma/\rad\chi_\beta$.
By Lemma \ref{lem:classification}, their orders are
$d_\alpha^2,d_\beta^2$, where $d_\alpha\mid P$ and $d_\beta\mid Q$.
It follows that
$ |H|\mid\gcd(d_\alpha^2,d_\beta^2)\mid g^2$.
Then for each prime $p$, the $p$-primary part of $H$ has order at most
$p^{2v_p(g)}$. Hence $s(H)\le2e(g)$.
Denote by $N=K\cap\rad\chi_\alpha,a=D-2t$. Let $\vec e$ and $\vec n$ be the basis of $K$ and $N$, respectively. Then $\vec n = \vec e A$ for some $A \in M_a(\Z)$.
Applying Smith normal form to $A$, one has 
\[uAv=B=\diag(d_1,\dots,d_a), \qquad u,v\in \GL_a(\Z), \qquad 1 \le d_1 |d_2 |\dots |d_a.\]
Let $\vec k = \vec e u^{-1}=(k_1,\dots,k_a), \vec m= \vec n v$. Then $\vec m = \vec k B$. It follows that $H=K/N=\oplus_{i=1}^a \Z/d_i\Z$ and $|i:d_i >1|=s(H)$.
Suppose $d_1=\dots =d_{a-s(H)}=1$. Define
\[K_0=\Z_{k_1}\oplus \dots \oplus \Z_{k_{a-s(H)}} \subseteq N , \qquad K_1=\Z_{k_{a-s(H)+1}}\oplus \dots \oplus \Z_{k_a}. \]
Consequently,
\[
 K=K_0\oplus K_1,\qquad \rank K_1=s(H)\le2e(g),
\]
and for every $v\in K_0,w\in\Gamma$, one has
$\alpha(v,w)=\beta(v,w)\in\Z$.

Then we construct a line bundle $L$.
Under the decomposition $\Gamma=K_0\oplus(K_1\oplus S)$, we write $v=v_0+v',w=w_0+w' \in \Gamma$, where $v_0,w_0 \in K_0$, $v',w' \in K_1 \oplus S$. Define
\[\ell(v,w)=\alpha(v_0,w)+\alpha(v',w_0)\in \Alt(\Gamma,\Z) \cong H^2(T;\Z).\]
Then $\ell(v,w)=\alpha(v,w)=\beta(v,w)$ if $v$ or $w\in K_0$ and $\ell_{(K_1 \oplus S) \times (K_1\oplus S)}=0$. By \cite[Proposition 3.10]{HVBK}, there exists a line
bundle $L$ such that $c_1(L)=\ell$. 

Finally we consider bundles $E\otimes L^*$ and $F\otimes L^*$. They  are projectively flat and have rank $P$ and $Q$, respectively.
The slopes of $E\otimes L^*$ and $F\otimes L^*$ are
$\alpha-\ell$ and $\beta-\ell$. Note that $(\alpha-\ell)(v,w)=(\beta-\ell)(v,w)=0$ for $v$ or $w\in K_0$. Applying Corollary \ref{cor:support} with $\Gamma_0=K_0, \Gamma_1 =K_1+S$, there exist  bundles $E',F' \to T'$ such that
\[E\otimes L^{-1}\cong q^*E',\qquad
 F\otimes L^{-1}\cong q^*F'.\]
Moreover, $\dim T' =\rank ( K_1 \oplus S) \le 2e(g)+2t$.
\end{proof}
\subsection{Embeddings over compact abelian bases}

In this subsection, we return to the compact abelian base $X$ and establish our  main Theorem \ref{thm:main}. We begin with the following lemma.

\begin{lemma}\label{lem:descended projectively flat}
Let $X=\varprojlim_i X_i$ be a compact abelian group, where $X_i$ are the compact abelian Lie quotients of $X$. Denote by $q_i:X\to X_i$ the canonical projections. Let $E\to X$ be a Hermitian vector bundle of rank $n\geq 1$, and let $Q$ be a reduction of the associated principal $\PU(n)$-bundle to a finite subgroup $J\subset\PU(n)$. Then there exist a Hermitian bundle $E_i\to X_i$ and a $J$-reduction $Q_i$ of its associated principal $\PU(n)$-bundle such that \[E\cong q_i^*E_i, \qquad Q \cong q_i^*Q_i. \] Moreover, $E_i$ is projectively flat on each torus component of $X_i$. 
\end{lemma}
\begin{proof}
Let $L$ be the inverse image of $J$ under the quotient map $\U(n)\to\PU(n)$. The inverse image of $Q$ under the projection
$
\Fr_{\U}(E)\longrightarrow
\Fr_{\U}(E)/\U(1)$
is a principal $L$-bundle $P\to X$ satisfying
\[
E\cong P\times_L\mathbb C^n,\qquad Q\cong P/\mathrm U(1).
\]
Since $L$ is a compact Lie group. Let $EL\to BL$ be a universal principal $L$-bundle with $BL$ a CW complex, and let $f:X\to BL$ classify the princial $L$-bundle $P$.
As in Section \ref{subsec:euler}, there is  an index $i$ and and a map $f_i: X_i\to BL$ such that $f\simeq f_i\circ q_i$ by \cite[Proposition 6.2]{KSS}. Set \[P_i=f_i^*EL, \qquad E_i=P_i\times_L\C^n,\qquad Q_i=P_i/\U(1).\] It follows that $P\cong q_i^*P_i$ as principal $L$-bundles and $Q_i$ is a $J$-reduction of the associated principal $\PU(n)$-bundle of $E_i$. The isomorphism $P\cong q_i^*P_i$ induces $E\cong q_i^*E_i$ and $Q \cong q_i^*Q_i$.

  Finally, we show that $E_i$ is projectively flat on each torus component of $T\subset X_i$. 
  Take the local connection forms to be zero with respect to local sections of $Q_i|_T$.  Since the transition functions take values in the finite group $J$, they are locally constant. It follows from the connection transformation formula that the zero forms are  compatible on overlaps and define a flat connection on the principal $\PU(n)$-bundle associated with $E_i|_T$. 
\end{proof}
\begin{remark} \label{rmk:descanded bundles}
    Let $E_a\to X_a$ be the bundle chosen in subsection \ref{subsec:euler} and $E_b\to X_b$ the bundle obtained in the preceding lemma. Since $q_a^*E_a\cong E\cong q_b^*E_b$. Applying \cite[Proposition 6.2]{KSS} to the classifying maps into $BU(n)$, there exists $j\ge a,b$ such that
\[
\gamma_{ja}^*E_a\cong\gamma_{jb}^*E_b.
\]
Thus, after passing to $X_j$, we use the same bundle in both constructions, equipped with the $J$-reduction.
\end{remark}

\begin{theorem}\label{thm:compact bunlde embedding}
Let $E,F$ be positive-rank Hermitian bundles of ranks $P,Q$ on a compact
abelian group $X$. Suppose that the principal $\PU(P)$- and $\PU(Q)$-bundles associated with $E$ and $F$, respectively, admit a reduction to a finite subgroup. Then, for every $k\ge1$,
\begin{equation}\label{eq:compactcomplete}
 E\hookrightarrow F^{\oplus k}
 \quad\Longleftrightarrow\quad
 \eu\bigl((\CL^*\otimes\pi_Y^*F^{\oplus k})_{\R}\bigr)=0,
\end{equation}
\end{theorem}
\begin{proof} 
Necessity was proved in proposition \ref{prop:embedding necessity}. 
For sufficiency, suppose that the stable cohomotopy Euler class vanishes. Write $X=\varprojlim_i X_i$, where $X_i$ are the compact abelian Lie quotients of $X$. We also write $N=kQ$, $r=N-P$ and $\delta=c_1(F)/Q-c_1(E)/P$. Suppose that the height of $\delta$ is $h$. We also suppose $E \cong q_i^*E_i,F \cong q_i^*F_i$. Define $\delta_j=c_1(F_j)/Q-c_1(E_j)/P$ for $j\ge i$.

 It follows from Proposition \ref{prop:euler chern}(i) that $r\geq h\geq 0$.
  If $r=0$, then $kQ=P$ and $h=0$. The continuity of \v{C}ech cohomology implies 
$\delta_j=0$ for some $j\geq i$. It follows that the restrictions of $E_j$ and $F_j^{\oplus k}$ to each torus component $T$ of $X_j$ have same rank and slope. By Lemma \ref{lem:classification}, one has $E_j|_T \cong F_j^{\oplus k}|_T $. The isomorphisms on the torus components of $X_j$ implies $E_j\cong F_j^{\oplus k}$. Pulling back along $q_j$ yields $E\cong F^{\oplus k}$.

Now we assume $r>0$. Since projective flatness is preserved under pullback. By Lemma \ref{lem:descended projectively flat} and \eqref{eq: stable cohonmotopu euler class} and the continuity of \v{C}ech cohomology, we 
choose an index $j\geq i$ such that
$E \cong q_j^*E_j$ and  $F \cong q_j^* F_j$ are projectively flat on each torus component of $X_j$, moreover $\eu(\xi_{k,j})=0$ and  $\delta_j^{h+1}=0$. Let $T$ be a torus component of $X_j$. Write $t=\height(\delta_j|_T)$. Then $t \leq h$.
 Applying Proposition \ref{prop:reduction} to $E_j|_T$ and $F_j |_T$, there exist a line bundle
$L\to T$ and a projection $q:T\to T'$ onto a torus such that $q$ admits a section $s$ and
\[
 \widetilde{E}:=E_j|_T\otimes L^{*}\cong q^*E',\qquad \widetilde{F}:=
 F_j|_T\otimes L^{*}\cong q^*F',\]
\[ \dim T'\le2t+s(H)\le2t+2e(g),\]
where $g=\gcd(P,Q)$.  Let $\widetilde\pi:\PP(\widetilde{E})\to T$ and $\pi':\PP(E')\to T'$ be the
projective bundles with tautological line bundle $\widetilde{\CL}$ and $\CL'$, respectively. Then $\eu(\widetilde{\CL}^*\otimes\widetilde{\pi}^*\widetilde{F}^{\oplus k})_{\R})=0$ by Remark \ref{rmk:tensor line euler}.  
Under the identification $\PP(\widetilde E)\cong T\times_{T'}\PP(E')$, the projection map $q$ induces the projection 
\[
\widehat q:\mathbb P(\widetilde E)\longrightarrow\mathbb P(E'),
\qquad (x,y')\longmapsto y',
\] Set $e'=\eu((\CL'^*\otimes\pi'^*F'^{\oplus k})_{\R})$. It follows that
\[\widehat{q}^* e'=\eu(\widetilde{\CL}^*\otimes\widetilde{\pi}^*\widetilde{F}^{\oplus k})_{\R})=0.\] The section $s:T'\to T$ of $q$ induces a section $\widehat{s}(y'):=(s(\pi'(y')),y'), y' \in \PP(E')$  of $\widehat{q}$. Hence
\[e'=(\widehat{q}\circ \widehat{s})^*e'=\widehat{s}^*\widehat{q}^* e'=0.\]


It remains to check the dimension range for
Proposition~\ref{prop:low dimension}.  Since $r>0$ and $g \mid r$, we have $r\geq g\geq e(g)$. Consequently
 \[\dim T'\le2t+2e(g)\le2h+2r\le4r.\]
The last equality follows from Proposition \ref{prop:euler chern}(i).
Applying Proposition \ref{prop:low dimension}, one has $E'\hookrightarrow F'^{\oplus k}$.
Pulling  back along $q$ and tensoring the line bundle $L$ yield $E_j|_T\hookrightarrow F_j|_T^{\oplus k}$. Combining the finitely  many
components and pulling back to $X$, we obtain $E\hookrightarrow F^{\oplus k}$.
\end{proof}

Finally, we establish our main theorem.
\begin{proof}[Proof of Theorem \ref{thm:main}]
In Theorem \ref{thm:embedding-frame}, we have proved (i)--(iii). 

Now we verify that
the bundles $E$ and $F$ constructed in Section \ref{sec:construction}  satisfy the finite reduction hypothesis of Theorem \ref{thm:compact bunlde embedding}.
By the construction of the the matrix algebra bundle $\CA \cong \End(F)$ in \eqref{eq:matrixbundle} and  the identification $\PU(Q)\cong\Aut^*(M_Q(\C)), M \mapsto \Ad M$, the structure group of the bundle $\End(F)$ reduces to the subgroup 
\[J_F:=\{[W_\eta]:\eta\in K_A\}\subset\PU(Q),\] 
where $[W_\eta]=\{zW_\eta:z \in \U(1)\}$.
Then $J_F$ is finite as $K_A$ is a finite group. 
Note that the transition functions $\Ad(g_{ab})$ of $\End(F)$ correspond to the transition functions $[g_{ab}]$ of the principal $\PU(Q)$-bundle associated to $F$, here $g_{ab}$ are unitary transition functions for $F$ and  their images in $\PU(n)$ are $[g_{ab}]$. Consequently, the principal $\PU(Q)$-bundle associated to $F$ admits a $J_F$-reduction. Changing $\Lambda$ to $\Lambda^\circ$, one has a finite group $J_E \subset \PU(P)$ and $E$ has a finite projective reductions.
Applying Theorem \ref{thm:compact bunlde embedding}, one obtain (iii) $\Leftrightarrow$ (iv). 
In our conventions, condition (iv) is equivalent to (v). 

Finally, we prove that $h_{\Lambda}^{\mathbb{S}}$ is independent of the
splitting bundles. Let $F,\widetilde F$ be two splittings of the fixed matrix algebra
bundle $\CA$. Then the intertwiner bundle
$L=\Hom_{\CA}(F,\widetilde F)$ is a line bundle and
$\widetilde F\cong F\otimes L$. Substituting $\widetilde F\cong F\otimes L$ into \eqref{eq:compatibleE} and \eqref{eq:sections-E} yields $\widetilde E^*\cong L^*\otimes E^*$, and hence $\widetilde E\cong E\otimes L$. Then Remark \ref{rmk:tensor line euler} implies   independence of the splitting bundles. 
\end{proof}

\section{The Euclidean factor and the minimum number of windows}\label{sec:heights}
\subsection{Chern data of the vector bundle}

We use integral \v{C}ech cohomology for Chern classes \cite[Section~4]{Schochet}
and write $c_t(V)=\sum_j c_j(V)t^j$. We consider rational coefficients for the Chern
character and normalized first Chern classes.

\begin{lemma}\label{lem:exp}
Let $V\to X$ be a complex vector bundle of rank $n\ge1$ over a compact Hausdorff
space. Let $p:Y\to X$ be a covering of degree $d\ge1$. If
\[
 p^*(\End V)\cong Y\times M_n(\C)
 \qquad\text{as complex algebra bundles over }Y,
\]
then in rational \v{C}ech cohomology
\begin{equation}\label{eq:exp}
 \operatorname{ch}(V)=n\exp\!\left(\frac{c_1(V)}{n}\right),\qquad
 c_t(V)=\left(1+\frac{c_1(V)}{n}t\right)^n.
\end{equation}
\end{lemma}
\begin{proof}
By hypothesis, $\End(p^*V)\cong Y\times M_n(\C)$. For each standard matrix unit
$E_{ij}\in M_n(\C)$,
denote by $e_{ij}$ the section corresponding to $y\mapsto(y,E_{ij})$ under this isomorphism.
Let $L=e_{11}(p^*V)$. Since $\sum_{i=1}^n e_{ii}=1$ and
$e_{i1}:L\xrightarrow{\sim}e_{ii}(p^*V)$, we have $p^*V=\bigoplus_{i=1}^n e_{ii}(p^*V)\cong L^{\oplus n}$.
By naturality of Chern classes and the Whitney sum formula,
$p^*c_1(V)=c_1(L^{\oplus n})=n c_1(L)$.
Since $L$ is a line bundle, $c_j(L)=0$ for $j>1$. Substituting $c_1(L)=p^*c_1(V)/n$ gives
\[
 \begin{aligned}
 p^*\operatorname{ch}(V)&=n e^{c_1(L)}=n e^{p^*c_1(V)/n}
            =p^*\!\left(n e^{c_1(V)/n}\right),\\
 p^*c_t(V)&=c_t(L)^n=(1+c_1(L)t)^n
            =\left(1+\frac{p^*c_1(V)}{n}t\right)^n
            =p^*\!\left(\left(1+\frac{c_1(V)}{n}t\right)^n\right).
 \end{aligned}
\]
Since $p$ is a covering of degree $d$, each $x\in X$ has an open neighborhood $U$
with $p^{-1}(U)=\bigsqcup_{j=1}^d U_j$
and local inverses $s_j=(p|_{U_j})^{-1}:U\to U_j$.
Recall that in degree $k\ge0$ the transfer for $p$ is given by
\[
 \operatorname{tr}_p:\check H^k(Y;\Q)\longrightarrow\check H^k(X;\Q),
 \qquad [c]\longmapsto[b],\qquad b|_U=\sum_{j=1}^d s_j^*c .
\]
Since $p\circ s_j=\mathrm{id}_U$, we have $\operatorname{tr}_p p^*=d\,\mathrm{id}$.
Thus $p^*$ is injective over $\Q$, which gives \eqref{eq:exp}.
\end{proof}

\begin{remark}
Lemma~\ref{lem:exp} applies to both bundles constructed in Section~\ref{sec:compatible-splittings}.
By Proposition~\ref{prop:cover}, the restriction map $p_A:\widehat\Lambda\to\widehat R$,
$\chi\mapsto\chi|_R$, has degree $Q^2$. For the rank-$Q$ bundle $F$ of Theorem~\ref{thm:splitting-F},
Theorem~\ref{prop:symbol}\textup{(ii)} gives $p_A^*(\End F)\cong p_A^*\CA\cong\widehat\Lambda\times M_Q(\C)$.
For the rank-$P$ bundle $E$, the same result holds with the restriction map
$\widehat{\Lambda^\circ}\to\widehat R$ of degree $P^2$.
\end{remark}

With $\alpha=c_1(E)/P$ and $\beta=c_1(F)/Q$, \eqref{eq:exp} gives
\begin{align}
 \operatorname{ch}(E)&=Pe^\alpha, & c_t(E)&=(1+\alpha t)^P,\label{eq:cE}\\
 \operatorname{ch}(F)&=Qe^\beta,  & c_t(F)&=(1+\beta t)^Q.\label{eq:cF}
\end{align}
For $\mathcal H=\Hom(E,F)\cong F\otimes E^*$ and $\delta_\Lambda=\beta-\alpha$, we obtain
\begin{equation}\label{eq:Hchern}
 \operatorname{ch}(\mathcal H)=PQe^{\delta_\Lambda},\qquad c_1(\mathcal H)=P c_1(F)-Q c_1(E)=PQ\,\delta_\Lambda.
\end{equation}

\subsection{Chern Classes and Stable Euler Obstructions} In this subsection,
let $E,F\to X$ be complex vector bundles of positive ranks $P,Q$ over a compact abelian group $X$. Write $N=kQ$. Suppose $\eu((\CV^{\oplus k})_{\R})=0$. By subsection \ref{subsec:euler},
there is $Y_j$ at which $\eu(\xi_{j,k})=0$.
 By \cite[ Part II, paragraph preceding  Definition 4.3]{CJ},
there is a natural homomorphism
\[
h_\xi\colon
\omega_{Y_j}^0\{Y_j\times S^0;S_{Y_j}^\xi\}
\longrightarrow H^{2N}(Y_j;\mathbb Z),
\qquad
\eu(\xi_{j,k})\longmapsto e(\xi_{j,k})=c_N(\CL_j^*\otimes\pi_j^*(F_j^{\oplus k})).
\]
Here $h_\xi$ is the stable Hurewicz map followed by the Thom isomorphism determined by the orientation of $\xi_{j,k}$ and $e(\xi_{j,k})$ is  the ordinary Euler class. It follows that  $ c_N(\CL_j^*\otimes\pi_j^*(F_j^{\oplus k}))=0$. Pulling back along the canonical map $Y\to Y_i$, we obtain 
\begin{equation} \label{eq:euler chern}
    c_N(\CV^{\oplus k})=0 \in\check H^{2N}(Y;\mathbb Z).
\end{equation}

\begin{proposition}\label{prop:euler chern}
Let $E,F\to X$ be complex vector bundles of positive ranks $P,Q$, respectively, over a compact abelian group $X$. Suppose that their Chern classes satisfy \eqref{eq:cE},\eqref{eq:cF} and $\delta=c_1(F)/Q-c_1(E)/P$ has finite height $h$.
For each $k\geq1$, the following assertions hold.
\begin{enumerate}[label=\textup{(\roman*)},nosep]
\item The rational class $c_N(\CV^{\oplus k})$ vanishes if and only
if $kQ\geq P+h$. In particular this inequality is necessary for
$\eu((\CV^{\oplus k})_{\R})=0$.
\item If the projective frame bundles of $E,F$ admit reductions to
finite subgroups, then $kQ\geq P+h$ implies $E\hookrightarrow F^{\oplus k}$.
\end{enumerate}
\end{proposition}

\begin{proof}
\textup{(i)} Set $u=c_1(\CL^*)$, $\alpha=c_1(E)/P$ and $\beta=c_1(F)/Q$.
 Applying  the projective bundle formula to each $Y_j$ obtained in subsection \ref{subsec:euler} and passing to $Y$ by continuity of \v{C}ech cohomology, we obtain  an  $\check H^*(X;\mathbb Q)$-basis $1,u,\ldots,u^{P-1}$ for $\check H^*(Y;\mathbb Q)$ and $u$ satisfies the relation
$\sum_{a=0}^P \pi^*c_a(E)\,u^{P-a}=0$.
Under the hypothesis $c_a(E)=\binom Pa\alpha^a$, the relation implies $(u+\pi^*\alpha)^P=0$. Set $z=u+\pi_Y^*\alpha$.  We obtain $z^P=0$. 
By the splitting principle and \eqref{eq:cF},
\[
 \check H^*(Y;\Q)=\check H^*(X;\Q)[z]/(z^P),\qquad
 c_N(\CV^{\oplus k})=(u+\pi_Y^*\beta)^N=(z+\pi_Y^*\delta)^N.
\]
If $N<P$, the coefficient of $z^N$ is one. Otherwise the
coefficient of $z^{P-1}$ is $\binom{N}{P-1}\delta^{N-P+1}$.
It vanishes precisely when $N-P\geq h$, in which case all lower
coefficients vanish as well. The necessary bound follows from \eqref{eq:euler chern}.

 \textup{(ii)}
Write $r:=kQ-P\geq h$. By Lemma~\ref{lem:descended projectively flat}
and Remark~\ref{rmk:descanded bundles}, $E,F$ descend to bundles $E_j,F_j$
on a $X_j$ and are projectively flat on each component.
Since $\delta^{r+1}=0$, by continuity of \v{C}ech cohomology we may
choose $j$ such that $(c_1(F_j)/Q-c_1(E_j)/P)^{r+1}=0$.
Fix a torus component $T$ and write $E,F$ for the restrictions of
$E_j,F_j$. We also write $W=F^{\oplus k}$, $N=kQ$,
$\alpha=c_1(E)/P$, $\beta=c_1(W)/N=c_1(F)/Q$ and
$t=\max\{i:(\beta-\alpha)^i\ne0\}$. Then $t\leq r$.
The direct sum of $k$ copies of the same connection makes $W$
projectively flat. If $r=0$, then $P=N$ and $\alpha=\beta$. It follows from Lemma~\ref{lem:classification} that $E\cong W$.

Suppose $r>0$. Set $g=\gcd(P,Q)$ and apply Proposition~\ref{prop:reduction} to $E,F$.
Then it suffices to work on the torus
corresponding to $K_1\oplus S$ in its proof. This preserves $t$
and the group $H$ in \eqref{group}.  Since $t\leq r$, $s(H)\leq2e(g)$ and $e(g)\leq g\leq P=N-r$. With the same notation for the reduced pair, one has
\[
 D=\dim T=2t+s(H)\leq 2r+2e(g)\leq2N,
\]
Thus, it suffices to represent $x=[W]-[E]\in K^0(T)$ by a bundle $C$
of rank $r$, since $D\leq2N$ then gives $E\oplus C\cong W$.
We use here and below the bijection
\[
 [Z,BU(n)]\ \longrightarrow\ \{y\in K^0(Z):\rank y=n\},
 \qquad \dim Z\leq2n,
\]
which follows for a finite CW complex $Z$ from the fibrations
$S^{2j+1}\to BU(j)\to BU(j+1)$ for $j\geq n$.

If $D\leq2r+2$, take a bundle $V$ of rank $r+1$ with
$[V]=x+[\mathbf{1}]$, where $\mathbf{1}$ is the trivial line bundle.
Since $(\beta-\alpha)^{r+1}=0$, we have
\[
 c_u(V)=\frac{(1+\beta u)^N}{(1+\alpha u)^P}
 =\sum_{j=0}^{r}\binom{N}{j}(\beta-\alpha)^j u^j(1+\alpha u)^{r-j}.
\]
Thus $c_{r+1}(V)=0$ integrally, as \(H^*(T;\Z)\) is torsion-free.
This is the only possible obstruction to a section of the unit sphere
bundle of $V$, whose fiber is $S^{2r+1}$. Hence
$V\cong\mathbf{1}\oplus C$ and $[C]=x$.

If $D>2r+2$, then $e(g)\geq2$, so $p^2\mid g$ for some prime $p$.
Since $F$ and $W$ have the same slope, replacing $F$ by $W$
leaves $t$ and $H$ unchanged. Applying Proposition~\ref{prop:torus-complement}, we obtain the required bundle  $C$.

Finally, pulling back and tensoring the line bundle on each component yield
$E_j\hookrightarrow F_j^{\oplus k}$, and hence  we obtain $E\hookrightarrow F^{\oplus k}$ on $X$.
\end{proof}

\subsection{Decomposition of the vector bundle in terms of the Euclidean factor}\label{sec:computation}
\subsubsection{Projection representation of $\mathcal{H}$ }

By {\eqref{eq:Hchern}}, $\delta_\Lambda=c_1(\mathcal H)/(PQ)$, where
$\mathcal H=\Hom(E,F)$ over $X=\widehat R$.
From a Parseval Gabor frame on $R$ with $M$ windows, we construct a continuous
matrix-valued projection $\mathsf P:X\to M_M(\mathbb C)$ and prove that
$\mathcal H\cong\operatorname{Ran}\mathsf P$.

For $r\in R$, denote by $V_r$ the operator $\kappa(r)^{-1}\pi(r)$ representing $v_r$
in Proposition~{\ref{prop:center}}.
The Heisenberg module $\CM_R$ is finitely generated. Fix $g_1,\ldots,g_M\in S_0(G)$ such that
\[
 \sum_{i=1}^M\sum_{r\in R}|\langle f,V_rg_i\rangle|^2
 =\sum_{i=1}^M\sum_{r\in R}|\langle f,\pi(r)g_i\rangle|^2
 =\|f\|_2^2 \qquad(f\in L^2(G)).
\]
For $f\in S_0(G)$ and $x\in X$, define $Z_Rf\in C(X,\mathbb C^M)$ and
$\mathsf P\in M_M(C(X))$ by
\begin{align}
 (Z_Rf)_i(x)&=\sum_{r\in R}\langle f,V_rg_i\rangle x(r),
 \label{eq:zakgeneral}\\
 \mathsf P_{ij}(x)&=(Z_Rg_j)_i(x)
 =\sum_{r\in R}\langle g_j,V_rg_i\rangle x(r).
 \label{eq:projection}
\end{align}
The coefficients are in $\ell^1(R)$, so both series converge uniformly.
Since $\{V_rg_i\}_{r,i}$ is a Parseval frame and $V_s^*V_r=V_{r-s}$, for $f,g\in S_0(G)$ we have
\begin{equation}\label{eq:centralisometry}
 \sum_{r\in R}\langle f,V_rg\rangle x(r)
 =\sum_{i=1}^M (Z_Rf)_i(x)\overline{(Z_Rg)_i(x)} .
\end{equation}
Since $V_r^*=V_{-r}$, \eqref{eq:projection} gives $\mathsf P^*=\mathsf P$.
Taking $g=g_j$ in \eqref{eq:centralisometry} gives $\mathsf P Z_Rf=Z_Rf$,
and hence $\mathsf P^2=\mathsf P$ by \eqref{eq:projection}.

\begin{proposition}\label{prop:central-gram-bundle}
Let $H_f=\Theta(f)$ as in Theorem~{\ref{thm:heisenberg-bimodule}}.
For $f,g\in S_0(G)$ and $x\in X$,
\begin{equation}\label{eq:centralnorm}
 \sum_{r\in R}\langle f,V_rg\rangle x(r)
 = E_R({}_A\langle f,g\rangle)(x)
 = \frac1Q\Tr_{F_x}\!\big(H_f(x)H_g(x)^*\big).
\end{equation}
And there is a unitary bundle isomorphism
\begin{equation}\label{eq:centralbundle}
 J:\mathcal H\xrightarrow{\ \cong\ }\operatorname{Ran}\mathsf P,\qquad
 J_x(H_f(x))=(Z_Rf)(x).
\end{equation}
In particular, $\operatorname{rank}\mathsf P(x)=PQ$ for every $x\in X$.
\end{proposition}
\begin{proof}

By {\eqref{eq:central-expectation}},
$\sum_{r\in R}\langle f,V_rg\rangle x(r)=E_R({}_A\langle f,g\rangle)(x)$.
By {\eqref{eq:central-trace}} and Theorem~{\ref{thm:heisenberg-bimodule}},
\[
 E_R({}_A\langle f,g\rangle)(x)
 =\frac1Q\Tr_{F_x}\!\bigl(\sigma_A({}_A\langle f,g\rangle)(x)\bigr)
 =\frac1Q\Tr_{F_x}\!\bigl(H_f(x)H_g(x)^*\bigr).
\]

Fix $x\in X$. By {\eqref{eq:compatibility}} and density, $\mathcal H_x=\{H_f(x):f\in S_0(G)\}$.
By \eqref{eq:centralisometry} and \eqref{eq:centralnorm},
\[
 \|(Z_Rf)(x)\|^2=\frac1Q\Tr_{F_x}\!\big(H_f(x)H_f(x)^*\big).
\]
Since $\mathsf P Z_Rf=Z_Rf$, $J_x(\mathcal H_x)\subseteq\operatorname{Ran}\mathsf P(x)$.
Let $e_1,\ldots,e_M$ be the standard orthonormal basis of $\mathbb C^M$. By \eqref{eq:projection},
\[
 J_x(H_{g_j}(x))=\mathsf P(x)e_j,\qquad
 \operatorname{Ran}\mathsf P(x)=\operatorname{span}\{\mathsf P(x)e_j:1\le j\le M\}.
\]
Thus $J_x$ is onto. Finally, \eqref{eq:zakgeneral} and \eqref{eq:centralnorm} give
\[
 J_x(T)=\left(\frac1Q\Tr_{F_x}\!\big(T H_{g_i}(x)^*\big)\right)_{i=1}^M
 \qquad(T\in\mathcal H_x).
\]
Each $H_{g_i}$ is a continuous section, so $J$ is continuous.
\end{proof}

\subsubsection{The height theorem and two preliminary facts}\label{ht:sec:preliminary}

Recall that $\delta_\Lambda=c_1(\mathcal H)/(PQ)$ and
the height $h_\Lambda=\max\{k\ge0:\delta_\Lambda^k\ne0\}$, with $\delta_\Lambda^0=1$.

\begin{theorem}\label{thm:height}
Let $G=\R^a\times G_0$, where $G_0$ contains a compact open subgroup.
For every rational lattice $\Lambda\subset G\times\widehat G$, we have
\[
h_\Lambda=a.
\]
In particular, $\delta_\Lambda^{a+1}=0$.
\end{theorem}
We prove Theorem~{\ref{thm:height}} in subsection {\ref{ht:sec:conclusion}}.

We use the following consequence of
Pontryagin duality and the cohomology formula of Hofmann and Mostert
\cite[Theorem~1]{HM}.

\begin{lemma}\label{lem:restriction-injective}
Let $A$ be a discrete abelian group and $A_*\subset A$ a finitely generated subgroup.
The restriction map $q:\widehat A\to\widehat{A_*}$, $x\mapsto x|_{A_*}$, is onto,
and the pullback
\[
 q^*:H^*(\widehat{A_*};\Q)\longrightarrow\check H^*(\widehat A;\Q)
\]
is injective in every degree.
\end{lemma}

A full lattice $\Delta\subset\R^{2a}$ is isotropic if and only if
$\xi\cdot y-\eta\cdot x\in\Z$ for all $(x,\xi),(y,\eta)\in\Delta$.
 Apply the construction
of \S{\ref{sec:compatible-splittings}} with $G=\R^a$ and $\Lambda=\Delta$, and denote
the resulting compatible bundles by $E_\Delta$ and $F_\Delta$.
Since $R=\Delta\cap\Delta^\circ=\Delta$, both bundles lie over $\widehat\Delta$.
As in {\eqref{eq:hom-bundle}}, set $\mathcal H_\Delta=\Hom(E_\Delta,F_\Delta)$. Write $m_\Delta=\rank\mathcal H_\Delta$
and $\delta_\Delta=c_1(\mathcal H_\Delta)/m_\Delta$.

\begin{lemma}\label{ht:lem:euclidean}
The rank is $m_\Delta=\operatorname{covol}(\Delta)\in\N$. If $a\ge1$, then
\[
 \delta_\Delta^a\ne0,\qquad \delta_\Delta^{a+1}=0.
\]
For $a=0$, $\mathcal H_\Delta$ is a line over a point and its height is zero.
\end{lemma}
\begin{proof}
For $a=0$, $\mathcal H_\Delta$ is a line over a point. For $a\ge1$, Remark~{\ref{rem:zak-pair}}
reduces $\Delta$ to $\prod_{i=1}^a\Delta_i$, where $\Delta_i=n_i\Z\times\Z$ and $n_i\in\N$ by isotropy.
For $\Lambda=\Delta_i$, $\mathcal H_{\Delta_i}$ is isomorphic over $\widehat{\Delta_i}$ to the
rank-$n_i$ bundle $\Hom(E^{\mathcal Z},F^{\mathcal Z})$ in~{\eqref{eq:zak-section-spaces}}.
The transition of $\det(\mathcal H_{\Delta_i})$ under $u_i\mapsto u_i+1$ is
$(\det C_{n_i}(v_i))^{-1}=(-1)^{n_i-1}e^{-2\pi\mathrm i v_i}$, where $\omega_i(n_i)=e^{2\pi\mathrm i v_i}$.
Thus $c_1(\mathcal H_{\Delta_i})=-[du_i\wedge dv_i]$.

Since $\mathcal H_\Delta\cong\boxtimes_{i=1}^a\mathcal H_{\Delta_i}$, we have $m_\Delta=\prod_i n_i=\operatorname{covol}(\Delta)$.
Denote by $\eta_i$ the pullback of $[du_i\wedge dv_i]$ along the projection $\widehat\Delta\to\widehat{\Delta_i}$.
The tensor product formula gives
\[
 \delta_\Delta=-\sum_{i=1}^a\frac{\eta_i}{n_i},\qquad
 \delta_\Delta^a=\frac{(-1)^a a!}{\prod_i n_i}\,\eta_1\cdots\eta_a\ne0,
\]
since $\eta_1\cdots\eta_a$ is the orientation class of $\widehat\Delta$.
The next power vanishes by dimension.
\end{proof}

\subsubsection{Lattice decomposition via compact open subgroups}\label{ht:sec:reduction}

Fix a decomposition $G=\R^a\times G_0$ and a compact open subgroup
$U\le G_0$. Write $K=\R^{2a}\times K_0$, where $K_0=G_0\times\widehat G_0$.
Let $\pi_E$ and $\pi_0$ be the time-frequency shifts on $\R^a$ and $G_0$, respectively.
Translation and modulation on $\R^a\times G_0$ give $\pi(z,w)=\pi_E(z)\otimes\pi_0(w)$.
Hence the cocycle and commutator factor as $c=c_Ec_0$ and $b=b_Eb_0$.
Denote the annihilator of $U$ by $U^\perp=\{\eta\in\widehat G_0:\eta|_U=1\}$.
Let $\operatorname{pr}_{\R^{2a}}:K\to\R^{2a}$ be the projection $(z,w)\mapsto z$.
We define
\begin{equation}\label{ht:eq:reduction-data}
 L=U\times U^\perp,\qquad \mathcal O=\R^{2a}\times L,\qquad
 R_*=R\cap\mathcal O,\qquad \Delta=\operatorname{pr}_{\R^{2a}}(R_*).
\end{equation}
For $w=(y,\eta)\in K_0$, $b_0(w,L)=1$ exactly when
$\eta\in U^\perp$ and $y\in(U^\perp)^\perp=U$. Thus $L$ is  isotropic for $b_0$ and
$\mathcal O=\{k\in K:b(k,(0,l))=1\text{ for all }l\in L\}$.

\begin{lemma}\label{ht:lem:lattice}
Let $L,\mathcal O,R_*$ and $\Delta$ be as in \eqref{ht:eq:reduction-data}.
Then $R_*$ is a lattice in $\mathcal O$, and  $\Delta$ is an isotropic
full lattice in $\R^{2a}$, hence $\Delta\cong\Z^{2a}$.
The projection $\tau=\operatorname{pr}_{\R^{2a}}|_{R_*}:R_*\to\Delta$
has finite kernel $F_{\rm fin}=R\cap(\{0\}\times L)$ and admits a homomorphic
section $s:\Delta\to R_*$ such that
\begin{equation}\label{ht:eq:splitting}
 R_*=F_{\rm fin}\oplus s(\Delta).
\end{equation}
This splitting induces an isomorphism 
\[
 X_*:=\widehat{R_*}\xrightarrow{\ \sim\ }\widehat{F_{\rm fin}}\times\widehat\Delta,
 \qquad y\longmapsto (y|_{F_{\rm fin}},y\circ s).
\]
In particular, $R_*$ is finitely generated and $X_*$ is a finite disjoint union
of copies of $\widehat\Delta\cong\T^{2a}$. The restriction map from $X=\widehat R$,
\begin{equation}\label{ht:eq:restriction}
 q:X\longrightarrow X_*,\qquad q(x)=x|_{R_*},
\end{equation}
is surjective.
\end{lemma}
\begin{proof}
By Pontryagin duality, $U^\perp\cong\widehat{G_0/U}$ is compact and
$\widehat G_0/U^\perp\cong\widehat U$ is discrete. 
Thus $L$ is compact and open
in $K_0$, and $\mathcal O$ is open in $K$.
Since $K/R$ is compact, the quotient map $q_R:K\to K/R$, $z\mapsto z+R$, is open.
Thus $q_R(\mathcal O)$ is an open subgroup of $K/R$, hence closed and compact.
The restriction $q_R|_{\mathcal O}$ is open and has kernel $R_*$, so
$\mathcal O/R_*\cong q_R(\mathcal O)$ is compact. As $R$ is closed and discrete in $K$,
$R_*$ is closed and discrete in $\mathcal O$. Thus $R_*$ is a lattice in $\mathcal O$.

Let $B$ be an arbitrary compact subset of $\R^{2a}$. 
The set $R_*\cap(B\times L)$ is closed
in the compact set $B\times L$ and discrete, hence finite. Therefore
\[
 \Delta\cap B=\operatorname{pr}_{\R^{2a}}\bigl(R_*\cap(B\times L)\bigr),
 \qquad |\Delta\cap B|<\infty.
\]
Thus $\Delta$ is closed and discrete in $\R^{2a}$.

Since $\operatorname{pr}_{\R^{2a}}(R_*)=\Delta$, projection onto $\R^{2a}$ induces the continuous surjection
\[
 \bar\tau:\mathcal O/R_*\longrightarrow\R^{2a}/\Delta,\qquad
 (z,w)+R_*\longmapsto z+\Delta
\]
from the compact group $\mathcal O/R_*$. Hence $\R^{2a}/\Delta$ is compact.
By the classification of Euclidean discrete subgroups, for some $0\le k\le 2a$,
\[
 \Delta\cong\Z^k,\qquad \R^{2a}/\Delta\cong\T^k\times\R^{2a-k}.
\]
Compactness forces $k=2a$, so $\Delta$ is a full lattice. Taking $B=\{0\}$ above gives
$|F_{\rm fin}|=|R_*\cap(\{0\}\times L)|<\infty$.

For $l=(u,\chi),\,l'=(u',\chi')\in L$, $c_0(l,l')=\overline{\chi'(u)}=1$,
so $b_0|_{L\times L}=1$. For $r=(\delta,w),\,r'=(\delta',w')\in R_*$,
\[
 1=b(r,r')=b_E(\delta,\delta')b_0(w,w')=b_E(\delta,\delta'),
\]
since $R=\Lambda\cap\Lambda^\circ$ and $w,w'\in L$. Thus $\Delta$ is isotropic.

Choose $\delta_1,\ldots,\delta_{2a}\in\Delta$ such that $\Delta=\bigoplus_{i=1}^{2a}\Z\delta_i$.
Since $\tau(R_*)=\Delta$, choose $r_i\in R_*$ with $\tau(r_i)=\delta_i$ for each $i$, let $r_i=(\delta_i,w_i)$.
These  determine the homomorphism
\[
 s:\Delta\longrightarrow R_*,\qquad
 s\Bigl(\sum_i n_i\delta_i\Bigr)=\sum_i n_i r_i,\qquad \tau\circ s=\id_\Delta .
\]
Thus $s(\delta)=(\delta,\ell(\delta))$ with $\ell(\sum_i n_i\delta_i)=\sum_i n_iw_i$.
The isomorphism in \eqref{ht:eq:splitting} and its inverse are
\[
 F_{\rm fin}\times\Delta\longrightarrow R_*,\quad (f,\delta)\longmapsto f+s(\delta),
 \qquad r\longmapsto\bigl(r-s(\tau(r)),\tau(r)\bigr).
\]
Since $F_{\rm fin}$ is finite and $\Delta\cong\Z^{2a}$, $R_*$ is finitely generated.
Under the  isomorphism, $(\rho,\chi)$ is the character
$f+s(\delta)\mapsto\rho(f)\chi(\delta)$ of $R_*$.
Every character of $R_*$ extends to $R$, so $q$ is surjective.
\end{proof}

\subsubsection{Decomposition of the vector bundle via adapted Parseval frames}

Let $D=K_0/L$ and choose representatives
$\zeta:D\to K_0$ with $\zeta(d)+L=d$. For Haar measure $\mu_0$ on $G_0$, we define
\begin{equation}\label{ht:eq:basis-vectors}
 \phi=\mu_0(U)^{-1/2}\mathbf 1_U,\qquad
 e_d=\pi_0(\zeta(d))\phi\quad(d\in D).
\end{equation}
Denote the projection onto $K_0$ by $\operatorname{pr}_0:K\to K_0$,
$(z,w)\mapsto w$. The homomorphism $\alpha:R\to D$,
$r\mapsto\operatorname{pr}_0(r)+L$, induces the action $\mathfrak a:R\times D\to D$, $(r,d)\mapsto d+\alpha(r)$.

\begin{lemma}\label{ht:lem:basis}
\textup{(i)} The vectors $(e_d)_{d\in D}$ defined in \eqref{ht:eq:basis-vectors}
belong to $S_0(G_0)$ and form an orthonormal basis of $L^2(G_0)$.
For every $d\in D$, $w\in K_0$ and $l\in L$,
\begin{equation}\label{ht:eq:stabilizer-character}
 \pi_0(w)\C e_d=\C e_{d+(w+L)},\qquad
 \pi_0(l)e_d=b_0(l,\zeta(d))e_d .
\end{equation}

\textup{(ii)} For the action $\mathfrak a$ of $R$ on $D$, every $d\in D$ satisfies
\[
 R\cdot d=\{\mathfrak a(r,d):r\in R\}=d+\alpha(R),\qquad
 \operatorname{Stab}_R(d)=\{r\in R:\mathfrak a(r,d)=d\}=R_* .
\]
The number of orbits is $J=|D/\alpha(R)|<\infty$.

\textup{(iii)} Choose one representative $d_j$ from each orbit, so that $D=\bigsqcup_{j=1}^J(d_j+\alpha(R))$.
The map
\begin{equation}\label{ht:eq:orbit-bijection}
 \{1,\ldots,J\}\times R/R_*\longrightarrow D,\qquad
 (j,t+R_*)\longmapsto d_j+\alpha(t)
\end{equation}
is a bijection. For $1\le j\le J$, denote $\zeta(d_j)$ by $z_j$ and $e_{d_j}$ by $\psi_j$.
\end{lemma}
\begin{proof}
For $\zeta(d)=(y,\omega)$ we have
$e_d(t)=\mu_0(U)^{-1/2}\omega(t)\mathbf 1_{y+U}(t)$.
Distinct cosets of $U$ are disjoint. On a fixed coset $y+U$, translation to $U$
gives the normalized characters of $U$ up to constant phases, since
$\widehat G_0/U^\perp\cong\widehat U$. Thus we have
\begin{equation}\label{ht:eq:compact-open-basis}
 L^2(G_0)=\widehat{\bigoplus}_{d\in D}\C e_d,\qquad
 h=\sum_{d\in D}\langle h,e_d\rangle e_d\quad\text{in }L^2(G_0).
\end{equation}
Since $\pi_0(l)\phi=\phi$ for $l\in L$ and $w+\zeta(d)\in\zeta(d+(w+L))+L$, we have $ \pi_0(w)\C e_d
 =\C\pi_0(w+\zeta(d))\phi=\C e_{d+(w+L)}$ and $\pi_0(l)e_d
 =b_0(l,\zeta(d))e_d$.
 
Moreover,
\[
 \langle\phi,\pi_0(y,\omega)\phi\rangle
 =\frac{\mathbf 1_U(y)}{\mu_0(U)}\int_U\overline{\omega(t)}\,d\mu_0(t)
 =\mathbf 1_L(y,\omega).
\]
As $L$ is compact, this self short-time Fourier transform is integrable.
Hence $\phi$ and its time-frequency shifts $e_d$ belong to $S_0(G_0)$.

For every $d\in D$, $d+\alpha(r)=d$ exactly when $\operatorname{pr}_0(r)\in L$,
so $\operatorname{Stab}_R(d)=R\cap\mathcal O=R_*$. The map
\[
 K/(R+\mathcal O)\longrightarrow D/\alpha(R),\qquad
 (z,w)+(R+\mathcal O)\longmapsto(w+L)+\alpha(R)
\]
is an isomorphism with inverse $(w+L)+\alpha(R)\mapsto(0,w)+(R+\mathcal O)$.
Since $K/R$ is compact, the continuous surjection
\[
 K/R\to K/(R+\mathcal O),\qquad k+R\longmapsto k+(R+\mathcal O)
\]
has compact image. As $R+\mathcal O$ is open, this quotient is also discrete.
Thus $|D/\alpha(R)|=|K/(R+\mathcal O)|<\infty$.
Each $d\in D$ lies in a unique orbit $d_j+\alpha(R)$.
Within that orbit, $d_j+\alpha(t)=d_j+\alpha(t')$ if and only if
$t-t'\in\ker\alpha=R_*$, so $d$ determines a unique coset $t+R_*$.
\end{proof}

To compute the action of $R_*$ on $L^2(\R^a)\otimes\C\psi_j$ via $r\mapsto V_r$, let
$\nu_j(l)=b_0(l,z_j)$ for $l\in L$. For the section $s(\delta)=(\delta,\ell(\delta))$ in
{\eqref{ht:eq:splitting}}, define $\kappa_E(\delta)=\kappa(s(\delta))$ and
$V^E_\delta=\kappa_E(\delta)^{-1}\pi_E(\delta)$ for $\delta\in\Delta$.
Since $c_0|_{L\times L}=1$, for $f,f'\in F_{\rm fin}$ and $\delta,\delta'\in\Delta$,
\[
 \frac{\kappa_E(\delta)\kappa_E(\delta')}{\kappa_E(\delta+\delta')}
 =c_E(\delta,\delta'),\qquad
 \kappa(f+s(\delta))=\kappa(f)\kappa_E(\delta),\qquad
 \kappa(f+f')=\kappa(f)\kappa(f').
\]
Thus $V^E$ is a unitary representation of $\Delta$, and the formulas
\[
 \xi_j(f)=\kappa(f)^{-1}\nu_j(\operatorname{pr}_0 f),\qquad
 \mu_j(\delta)=\nu_j(\ell(\delta))
\]
define characters $\xi_j\in\widehat{F_{\rm fin}}$ and $\mu_j\in\widehat\Delta$.
By \eqref{ht:eq:stabilizer-character}, for $u\in L^2(\R^a)$,
\begin{equation}\label{ht:eq:stabilizer-action}
 \begin{aligned}
 V_{f+s(\delta)}(u\otimes\psi_j)
 &=\kappa(f+s(\delta))^{-1}\pi_E(\delta)u
       \otimes\nu_j(\operatorname{pr}_0 f+\ell(\delta))\psi_j\\
 &=\xi_j(f)\mu_j(\delta)(V^E_\delta u)\otimes\psi_j .
 \end{aligned}
\end{equation}

Since $\Delta$ is a full lattice, its Heisenberg module $\CM_\Delta$ is finitely
generated. The proof of Corollary~{\ref{thm:finite-generators}} applied to
$\CM_\Delta$ gives windows $f_1,\ldots,f_N\in S_0(\R^a)$ such that
\[
 \sum_{\delta,k}|\langle u,V^E_\delta f_k\rangle|^2
 =\sum_{\delta,k}|\langle u,\pi_E(\delta)f_k\rangle|^2
 =\|u\|_2^2\qquad (u\in L^2(\R^a)).
\]
For $a=0$, take $N=1$ and $f_1=1\in\C$. Define
\begin{equation}\label{ht:eq:adapted-windows}
 g_{j,k}=|F_{\rm fin}|^{-1/2}f_k\otimes\psi_j
 \qquad(1\le j\le J,\ 1\le k\le N).
\end{equation}
These windows belong to $S_0(G)$ by the tensor-product property of $S_0$.

\begin{lemma}\label{ht:lem:adapted-parseval}
For the windows $g_{j,k}$ in \eqref{ht:eq:adapted-windows}, the family
$\{V_rg_{j,k}:r\in R,\ 1\le j\le J,\ 1\le k\le N\}$ is a Parseval frame for $L^2(G)$.
\end{lemma}
\begin{proof}
Choose representatives $T\subset R$ for $R/R_*$. By
\eqref{ht:eq:stabilizer-character} of Lemma~\ref{ht:lem:basis},
$V_t(L^2(\R^a)\otimes\C\psi_j)=L^2(\R^a)\otimes\C e_{d_j+\alpha(t)}$.
By \eqref{ht:eq:compact-open-basis} and \eqref{ht:eq:orbit-bijection}, we have
\[
 L^2(G)=\widehat{\bigoplus}_{t\in T,\,1\le j\le J}V_t\bigl(L^2(\R^a)\otimes\C\psi_j\bigr).
\]
Thus every $h\in L^2(G)$ has a unique expansion
\[
 h=\sum_{t,j}V_t(u_{t,j}\otimes\psi_j),\qquad
 u_{t,j}\in L^2(\R^a),\qquad \|h\|_2^2=\sum_{t,j}\|u_{t,j}\|_2^2.
\]
For $r\in R$, let $t$ be the unique element of $T\cap(r+R_*)$. Applying
{\eqref{ht:eq:splitting}} to $r-t\in R_*$ gives the unique decomposition
$r=t+f+s(\delta)$, with $\delta=\tau(r-t)$ and $f=r-t-s(\delta)\in F_{\rm fin}$.
Since $V_r=V_tV_{f+s(\delta)}$, orthogonality and
\eqref{ht:eq:stabilizer-action}--\eqref{ht:eq:adapted-windows} give
\[
 \begin{aligned}
 \langle h,V_rg_{j,k}\rangle
 &=\langle V_t(u_{t,j}\otimes\psi_j),V_tV_{f+s(\delta)}g_{j,k}\rangle\\
 &=|F_{\rm fin}|^{-1/2}\overline{\xi_j(f)\mu_j(\delta)}
   \langle u_{t,j},V^E_\delta f_k\rangle .
 \end{aligned}
\]
The Euclidean Parseval identity now gives
\[
 \sum_{r,j,k}|\langle h,V_rg_{j,k}\rangle|^2
 =\sum_{t,j}\frac{1}{|F_{\rm fin}|}\sum_{f\in F_{\rm fin}}
   \sum_{\delta,k}|\langle u_{t,j},V^E_\delta f_k\rangle|^2
 =\sum_{t,j}\|u_{t,j}\|_2^2=\|h\|_2^2 .
\]
Hence $\{V_rg_{j,k}\}_{r,j,k}$ is a Parseval frame for $L^2(G)$.
\end{proof}

The windows $g_{j,k}$ generate a Parseval Gabor frame on $R$ by Lemma~\ref{ht:lem:adapted-parseval},
and the windows $f_k\in S_0(\R^a)$ were chosen to generate a Parseval Gabor frame on $\Delta$.
Applying~{\eqref{eq:projection}} to these two families, we define the Gram projections
$\mathsf P:X\to M_{JN}(\C)$ and $\mathsf P_\Delta:\widehat\Delta\to M_N(\C)$ by

\begin{align}
 [\mathsf P(x)]_{(j,k),(j',k')}
 &=\sum_{r\in R}\langle g_{j',k'},V_rg_{j,k}\rangle x(r) \qquad(x\in X),
 \label{ht:eq:adapted-gram}\\
 [\mathsf P_\Delta(\chi)]_{kk'}
 &=\sum_{\delta\in\Delta}\langle f_{k'},V^E_\delta f_k\rangle\chi(\delta) \qquad(\chi\in\widehat\Delta).
 \label{ht:eq:euclidean-gram}
\end{align}
Taking the $JN$ windows $(g_{j,k})$ of Lemma~\ref{ht:lem:adapted-parseval} in
{\eqref{eq:projection}} gives precisely $\mathsf P$ in \eqref{ht:eq:adapted-gram}.
Hence {\eqref{eq:centralbundle}} of Proposition~{\ref{prop:central-gram-bundle}} gives
the unitary bundle isomorphism $J:\mathcal H\xrightarrow{\ \cong\ }\operatorname{Ran}\mathsf P$.

\begin{proposition}\label{ht:prop:projection}
For $\mathsf P$ and $\mathsf P_\Delta$ defined in \eqref{ht:eq:adapted-gram} and
\eqref{ht:eq:euclidean-gram}, respectively, we have
\begin{equation}\label{ht:eq:projection-factorization}
 \mathsf P=\widetilde{\mathsf P}\circ q,
\end{equation}
where $q:X\to X_*$ is the restriction map in {\eqref{ht:eq:restriction}} and
$\widetilde{\mathsf P}:X_*\to M_{JN}(\C)$ is given by
$\widetilde{\mathsf P}(\rho,\chi)=\diag_{1\le j\le J}
\bigl(\mathbf 1_{\{\rho=\xi_j\}}\mathsf P_\Delta(\chi\mu_j^{-1})\bigr)$.
Consequently, $\mathcal H\cong q^*\widetilde{\mathcal H}$, where
$\widetilde{\mathcal H}=\operatorname{Ran}\widetilde{\mathsf P}$ has fibers $ \widetilde{\mathcal H}_{(\rho,\chi)}
 \cong\bigoplus_{j:\,\xi_j=\rho}\operatorname{Ran}\mathsf P_\Delta(\chi\mu_j^{-1}).$
\end{proposition}

\begin{proof}
By \eqref{ht:eq:orbit-bijection}, $d_j+\alpha(r)=d_{j'}$ exactly when $j=j'$ and $r\in R_*$.
Thus \eqref{ht:eq:stabilizer-character} and \eqref{ht:eq:stabilizer-action} give
\begin{equation}\label{ht:eq:adapted-coefficient}
 \langle g_{j',k'},V_rg_{j,k}\rangle=
 \begin{cases}
 \dfrac{\delta_{j,j'}}{|F_{\rm fin}|}\,\overline{\xi_j(f)\mu_j(\delta)}
 \langle f_{k'},V^E_\delta f_k\rangle, & r=f+s(\delta)\in R_*,\\[3pt]
 0, & r\notin R_*.
 \end{cases}
\end{equation}
For $q(x)=(\rho,\chi)$ we have $x(f+s(\delta))=\rho(f)\chi(\delta)$.
With $\mathsf P$ and $\mathsf P_\Delta$ as defined in \eqref{ht:eq:adapted-gram} and
\eqref{ht:eq:euclidean-gram}, respectively, \eqref{ht:eq:adapted-coefficient} gives
\[
 \begin{aligned}
 [\mathsf P(x)]_{(j,k),(j',k')}
 &=\delta_{j,j'}\left(\frac{1}{|F_{\rm fin}|}
   \sum_{f\in F_{\rm fin}}\rho(f)\overline{\xi_j(f)}\right)
   [\mathsf P_\Delta(\chi\mu_j^{-1})]_{kk'}\\
 &=\delta_{j,j'}\mathbf 1_{\{\rho=\xi_j\}}[\mathsf P_\Delta(\chi\mu_j^{-1})]_{kk'}
 =[\widetilde{\mathsf P}(q(x))]_{(j,k),(j',k')},
 \end{aligned}
\]
by character orthogonality on $F_{\rm fin}$. This proves \eqref{ht:eq:projection-factorization}.
By Proposition~{\ref{prop:central-gram-bundle}}, we obtain
\[
 \mathcal H\cong q^*\widetilde{\mathcal H}.
\]
\end{proof}

\subsubsection{The normalized Chern class of the vector bundle}\label{ht:sec:conclusion}

By Theorem~{\ref{ht:prop:projection}}, the $j$th block of
$\widetilde{\mathsf P}$ at $(\rho,\chi)\in X_*=\widehat{F_{\rm fin}}\times\widehat\Delta$ is
\[
 P_j(\rho,\chi)=\mathbf 1_{\{\rho=\xi_j\}}\mathsf P_\Delta(\chi\mu_j^{-1}).
\]
Define $t_j:\widehat\Delta\to\widehat\Delta$ by $t_j(\chi)=\chi\mu_j^{-1}$
and $i_\rho:\widehat\Delta\to X_*$ by $i_\rho(\chi)=(\rho,\chi)$.
Since $\mathcal H_\Delta=\operatorname{Ran}\mathsf P_\Delta$, taking the ranges of
the blocks gives
\[
 \widetilde{\mathcal H}_{(\rho,\chi)}
 \cong\bigoplus_{j:\,\xi_j=\rho}\operatorname{Ran}\mathsf P_\Delta(\chi\mu_j^{-1})
 \cong\bigoplus_{j:\,\xi_j=\rho}(t_j^*\mathcal H_\Delta)_\chi .
\]
We obtain
\begin{equation}\label{ht:eq:bundle-blocks}
 i_\rho^*\widetilde{\mathcal H}\cong\bigoplus_{j:\,\xi_j=\rho}t_j^*\mathcal H_\Delta .
\end{equation}

Since $\widehat\Delta\cong\T^{2a}$, each translation $t_j$ is homotopic to
$\id_{\widehat\Delta}$. Thus $c_1(t_j^*\mathcal H_\Delta)=t_j^*c_1(\mathcal H_\Delta)=c_1(\mathcal H_\Delta)$.

Let $n_\rho=\#\{j:\xi_j=\rho\}$, $m_\Delta=\rank\mathcal H_\Delta$ and
$m=\rank\mathcal H=PQ$. By Lemma~{\ref{ht:lem:lattice}}, $q$ is onto, and
by Propostion~{\ref{ht:prop:projection}}, $\mathcal H\cong q^*\widetilde{\mathcal H}$.
Taking ranks in \eqref{ht:eq:bundle-blocks}, we obtain
\begin{equation}\label{ht:eq:multiplicities}
 n_\rho m_\Delta=\rank(i_\rho^*\widetilde{\mathcal H})=m,\qquad
 n_\rho=\frac{PQ}{m_\Delta}>0
 \quad(\forall \rho\in\widehat{F_{\rm fin}}).
\end{equation}
By \eqref{ht:eq:bundle-blocks} and the Whitney sum formula,
\[
 i_\rho^*c_1(\widetilde{\mathcal H})
 =\sum_{j:\,\xi_j=\rho}c_1(t_j^*\mathcal H_\Delta)
 =n_\rho c_1(\mathcal H_\Delta).
\]
Combing with \eqref{ht:eq:multiplicities}, we have
\[
 i_\rho^*\!\left(\frac{c_1(\widetilde{\mathcal H})}{m}\right)
 =\frac{c_1(\mathcal H_\Delta)}{m_\Delta}=\delta_\Delta .
\]
For the projection $\operatorname{pr}_{\widehat\Delta}:X_*\to\widehat\Delta$,
$(\rho,\chi)\mapsto\chi$, we have $\operatorname{pr}_{\widehat\Delta}\circ i_\rho=\id_{\widehat\Delta}$.
Thus $i_\rho^*\operatorname{pr}_{\widehat\Delta}^*\delta_\Delta=\delta_\Delta$ for every $\rho$.
Since $X_*=\bigsqcup_\rho i_\rho(\widehat\Delta)$, we have

$c_1(\widetilde{\mathcal H})/m=\operatorname{pr}_{\widehat\Delta}^*\delta_\Delta$.
Applying $q^*$ to both sides and using naturality of $c_1$ and {\eqref{eq:Hchern}}, we obtain
\begin{equation}\label{ht:eq:normalized-identity}
 \delta_\Lambda=\frac{c_1(\mathcal H)}{m}
 =q^*\!\left(\frac{c_1(\widetilde{\mathcal H})}{m}\right)
 =q^*\operatorname{pr}_{\widehat\Delta}^*\delta_\Delta .
\end{equation}

\begin{proof}[Proof of Theorem~{\ref{thm:height}}]
By Lemma~{\ref{lem:restriction-injective}}, $q^*$ is injective. Also
$i_\rho^*\operatorname{pr}_{\widehat\Delta}^*=\id$, so
$q^*\operatorname{pr}_{\widehat\Delta}^*$ is injective.
For $a\ge1$, Lemma~{\ref{ht:lem:euclidean}} and \eqref{ht:eq:normalized-identity} give
\[
 \delta_\Lambda^a=q^*\operatorname{pr}_{\widehat\Delta}^*(\delta_\Delta^a)\ne0,
 \qquad
 \delta_\Lambda^{a+1}=q^*\operatorname{pr}_{\widehat\Delta}^*(\delta_\Delta^{a+1})=0.
\]
Hence $h_\Lambda=a$. For $a=0$, $\widehat\Delta$ is a point, so
$\delta_\Delta=0$. Then \eqref{ht:eq:normalized-identity} gives $\delta_\Lambda=0$,
and $\delta_\Lambda^0=1$ gives $h_\Lambda=0$.
\end{proof}

Now we are ready to prove Theorem \ref{cor:main cor}.
\begin{proof}[Proof of Theorem \ref{cor:main cor}]
The compatible bundles satisfy \eqref{eq:cE} and \eqref{eq:cF}
and have finite projective reductions by the proof of
Theorem~\ref{thm:main}. By Theorem~\ref{thm:height} their slope
difference has height \(a\). Proposition~\ref{prop:euler chern}
and Theorem~\ref{thm:main} therefore give a \(k\)-window frame
exactly when \(kQ\geq P+a\). Taking the least such integer \(k\)
and using \(\covol(\Lambda)=P/Q\) proves the formula.
\end{proof}

\begin{remark}\label{rmk:euclidean case}
For \(G=\R^a\), sufficiency also follows directly from
\(\dim X=2a\) and the \(2(kQ-P)\)-connectivity of the Stiefel fiber
in the proof of Proposition~\ref{prop:low dimension}
\cite[Theorem~4.11]{C}. The minimum is attained with Schwartz windows.
Indeed, \(\mathcal S(\R^a)\) is dense in \(S_0(\R^a)\), and the inclusion of \(S_0(\R^a)\) into the Heisenberg module
is continuous \cite{AE}. The approximation argument in the proof of
Theorem~\ref{thm:embedding-frame} therefore applies to Schwartz
windows as well.
\end{remark}

\begin{remark}\label{rmk:under hypotheses}
For the bundles of Theorem~\ref{thm:main}, the vanishing of
\(c_{kQ}(\CV^{\oplus k})\) in rational cohomology is equivalent
to the vanishing of \(\eu((\CV^{\oplus k})_{\R})\).
Indeed, the former gives \(kQ\geq P+a\) by
Proposition~\ref{prop:euler chern}\textup{(i)} and
Theorem~\ref{thm:height}. Part~\textup{(ii)} and
Proposition~\ref{prop:embedding necessity} then give the latter.
The converse follows from \eqref{eq:euler chern}.
\end{remark}

\appendix
\section{Complements of projectively flat bundles on tori}\label{app:complement}
\addtocontents{toc}{\protect\setcounter{tocdepth}{1}}
\begingroup
\setlength{\emergencystretch}{2em}
\def\F{\mathbb F}
\def\Sph{\mathbb S}
\def\KO{\mathrm{KO}}
\def\ko{\mathrm{ko}}
\def\KSp{\mathrm{KSp}}
\def\A{\mathcal A}
\def\ch{\operatorname{ch}}
\def\eps{\varepsilon}

\def\Ext{\operatorname{Ext}}
In this appendix, we mainly establish Proposition \ref{prop:torus-complement} that is used in the proof of Proposition \ref{prop:euler chern}.
Let $E,W$ be projectively flat Hermitian bundles on a torus
$T=\R^D/\Gamma$ of positive ranks $P,N$ and slopes $\alpha,\beta$,
respectively. Set $r=N-P$, $\delta=\beta-\alpha$,
$t=\max\{i:\delta^i\ne0\}$, and let $H$ be as in \eqref{group}.

\begin{proposition}\label{prop:torus-complement}
Suppose $r>0$, $t\leq r$ and $D=2t+s(H)>2r+2$.
There exists a complex vector bundle \(C\) of rank \(r\) on \(T\)
such that \([C]=[W]-[E]\) in \(K^0(T)\).
\end{proposition}

For a prime $p$, define $h_p=\dim_{\F_p}H[p]$, where
$H[p]=\{x\in H:px=0\}$. By the proof of
Proposition~\ref{prop:reduction}, we have
\begin{equation}\label{eq:redsize}
 s(H)=\max_p h_p,\qquad p^{h_p}\mid \#H\mid\gcd(P,N)^2,\qquad
 p^{\lceil h_p/2\rceil}\mid\gcd(P,r).
\end{equation}
Since \(s(H)>2r+2-2t\geq2\), some \(h_p\geq3\). Thus
\(p^2\mid r\) for some prime \(p\). Also \(h_p\leq 2v_p(r)\) for every \(p\), whence \(D\leq4r\).

We shall use pairs \(U,V\) with \([V]-[U]=[W]-[E]\).
An embedding \(U\hookrightarrow V\) then gives \(C\) as its orthogonal
complement. For \(r=4\) we split a trivial plane off a rank-six bundle (Section~\ref{app:four}).
For \(r\ne4\) we add the same summand to \(E,W\) and use
Lemmas~\ref{lem:filter} and \ref{lem:adams} to prove the vanishing
of the stable Euler class at each prime (Section~\ref{app:general}).

\subsection{The Euler class and a divisibility property}
Let \(U,V\) be complex bundles of positive ranks on a finite CW complex \(Z\) with \(\rank V-\rank U=r\). Define
\(\pi:Y=\PP(U)\to Z\) and \(\xi=(\CL^*\otimes\pi^*V)_{\R}\).
Choose \(\eta\) such that \(\eta\oplus\xi\cong\eps_{\R}^m\). By
\eqref{eq:twisted cohomotopy}, we have
\[
 \omega_Y^0\{S_Y^0;S_Y^\xi\}
 \cong\omega_Y^0\{S_Y^\eta;S_Y^{\eps_{\R}^m}\}
 \cong[B(U,V),\Sph],\qquad
 B(U,V)=\Sigma^{-m}\operatorname{Th}(\eta).
\]
Indeed, the inverse of fiberwise suspension by \(\eta\) is suspension
by \(\xi\) followed by \(m\) desuspensions. Collapsing the infinity
section gives the second isomorphism. Under these identifications,
\(\eu(\xi)\) corresponds to the \(m\)-fold desuspension \(e(U,V)\) of
\[
 \operatorname{Th}(\eta)\xrightarrow{\,v\mapsto(v,0)\,}
 \operatorname{Th}(\eta\oplus\xi)\cong Y_+\wedge S^m\longrightarrow S^m .
\]
This construction commutes with pullbacks. By multiplicativity of
Thom classes, the image of \(e(U,V)\) in ordinary cohomology is the
Euler class of \(\xi\) under the Thom isomorphism, and similarly in
\(\KO\) when \(\xi\) is spin. Moreover,
\[
 \dim B(U,V)\leq\dim Z+2(\rank U-1)-2\rank V=\dim Z-2r-2 .
\]
By Proposition~\ref{prop:low dimension}, if \(\dim Z\leq4r+1\) then
\begin{equation}\label{eq:detect}
 U\hookrightarrow V\quad\Longleftrightarrow\quad e(U,V)=0 .
\end{equation}

The following observation applies also to the tori obtained after
a finite covering and a further application of Proposition~\ref{prop:reduction}.
We write \(\lambda^j\) for the \(j\)-th exterior power.

\begin{lemma}\label{lem:common}
If \(h_p\geq3\), there is an integral basis \(x_1,\ldots,x_D\) of
\(H^1(T;\Z)\) such that for \(A=E,W\),
\[
 \ch(A)\bmod p\in(\bar x_1),\qquad c_1(A)\in pH^2(T;\Z).
\]
If \(p=2\), then \(\lambda^2 A\in2K^0(T)\) as well.
\end{lemma}
\begin{proof}
Fix \(0\ne x\in H[p]\subseteq H^1(T;\F_p)\),
identifying \(1/p\bmod\Z\) with \(1\in\F_p\). By the K\"unneth formula
and \(K^1(S^1)\cong H^1(S^1;\Z)\), we have, with the grading modulo two,
\[
 \ch:K^*(T)\xrightarrow{\cong}\bigwedge\nolimits_{\Z}H^1(T;\Z).
\]
For \(A=E,W\) of rank \(n\) and slope \(\gamma\), write
\(\gamma=\sum_i q_i y_i y'_i\) in the alternating normal form with
respect to an integral basis, omitting zero blocks. Set
\[
 H_\gamma=\{\gamma(v,\cdot)\bmod\Z:v\in\Gamma\},\quad
 \lambda_i=\max\{0,-v_p(q_i)\},\quad I=\{i:\lambda_i>0\}.
\]
By Lemma~\ref{lem:classification} and the normal form, we have
\[
 H[p]\subseteq H_\gamma[p]
 =\operatorname{span}_{\F_p}\{\bar y_i,\bar y'_i:i\in I\},\qquad
 2\sum_i\lambda_i=v_p(|H_\gamma|)\leq2v_p(n).
\]
In particular \(2|I|\geq h_p\geq3\). Since
\[
 \ch(A)=n\prod_i(1+q_i y_i y'_i),\qquad
 v_p\left(n\prod_{i\in J}q_i\right)\geq\sum_{i\in I\setminus J}\lambda_i,
\]
each term nonzero modulo \(p\) contains \(\prod_{i\in I}y_i y'_i\)
and hence is divisible by \(x\) modulo \(p\). Also \(p\mid c_1(A)\)
as \(|I|\geq2\). Lifting elementary transvections from \(\F_p\) to
\(\Z\), we choose an integral basis \(x_1,\ldots,x_D\) with \(\bar x_1=x\).
For \(p=2\), the induced connection on \(\lambda^2 A\) has twice
the scalar curvature form of \(A\). Hence
\[
 \ch(\lambda^2 A)=\binom{n}{2}\prod_i(1+2q_i y_i y'_i),\qquad
 v_2\binom{n}{2}-\sum_i\max(\lambda_i-1,0)
 \geq |I|-1\geq1.
\]
Thus \(\ch(\lambda^2 A)\) is even, as required.
\end{proof}

\subsection{The case of rank difference four}\label{app:four}
\begin{proof}[Proof of Proposition~\ref{prop:torus-complement} for \(r=4\)]
By \eqref{eq:redsize}, one has $3\leq h_2\leq4$, $h_p=0$ for $p\ne2$
and $D\leq12$. Take a rank-six bundle \(V\) with
\([V]=2+[W]-[E]\), using \(D\leq 2\cdot6\). It suffices to find
two everywhere linearly independent sections of \(V\).

Since \(\delta^5=0\), one obtain
\[
 c_u(V)=\frac{(1+\beta u)^N}{(1+\alpha u)^P}
 =\sum_{j=0}^4\binom{N}{j}(\delta u)^j(1+\alpha u)^{4-j}.
\]
Hence \(c_5(V)=c_6(V)=0\) integrally. It follows  from Lemma~\ref{lem:common} that \(c_1(V)\) is even
and \(\lambda^2 E,\lambda^2 W\in 2K^0(T)\).
Also \(E^2,EW\in2K^0(T)\)
by the common factor \(\bar x_1\). Comparing coefficients of \(s^2\) in
\(\lambda_s(V)\lambda_s(E)=(1+s)^2\lambda_s(W)\), we obtain
\[
 \lambda^2 V=1+2(W-E)+\lambda^2 W-WE+E^2-\lambda^2 E
 \equiv 1\pmod{2K^0(T)}.
\]

Let \(\eps^2\) be the trivial complex plane bundle. To show that
\(\eps^2\hookrightarrow V\), we set \(Y=\PP(\eps^2)=T\times\CP^1,\ J=\CL^*\)
and \(L=J\otimes V\), omitting the pullbacks. Choose a line bundle
\(D_0\) on \(T\) with \(D_0^{\otimes2}\cong\det V\). Then
\[
 c_6(L)=c_6(V)+c_1(J)c_5(V)=0,\quad
 \det L\cong J^6\otimes\det V\cong(J^3\otimes D_0)^{\otimes2}.
\]
The square root \(J^3\otimes D_0\) determines a spin structure on \(L_{\R}\).

We claim that the following composite is injective.
\[
 [B(\eps^2,V),\Sph]\longrightarrow
 \ko^0(B(\eps^2,V))\longrightarrow\KO^0(B(\eps^2,V))
 \cong\KO^{12}(Y)\cong\KSp^0(Y).
\]
Indeed, \(\dim B(\eps^2,V)\leq D-10\leq2\) and \(\Sph\to\ko\)
is \(3\)-connected \cite[Lemma~6.11]{tgAK}. This gives the
first injection. For a spin complement \(\eta\) of rank \(m-12\),
\(\operatorname{Th}(\eta)\) has no cells below dimension \(m-12\). Hence
its periodic Thom class lifts uniquely to \(\ko^{m-12}(\operatorname{Th}(\eta))\)
in reduced cohomology, and the lift restricts to a generator on each fiber.
By the Thom isomorphisms and the stable splitting
\(Y_+\simeq_{\rm st}(S^0\vee S^1)^{\wedge D}\wedge(S^0\vee S^2)\),
the second map is the direct sum, over the sphere summands \(S^j\), of
\[
 \ko^{12}(S^j,*)=\pi_{j-12}\ko\longrightarrow
 \pi_{j-12}\KO=\KO^{12}(S^j,*).
\]
For \(j<12\) the domain is zero and for \(j\geq12\) the map is an isomorphism.

Denote by \(e\) the image of \(e(\eps^2,V)\) in \(\KSp^0(Y)\).
Restricting Clifford multiplication to the zero section gives
\(\pm e=[S^+]-[S^-]\), where \(S^\pm\) are the quaternionic half-spin
bundles \cite[Theorem~10.9(a)]{tgEH}. Let \(c:\KSp^0(Y)\to K^0(Y)\)
and \(q:K^0(Y)\to\KSp^0(Y)\) be the forgetful map and quaternionification,
respectively. The representation of
\(\widetilde U(6)=\{(A,z)\in U(6)\times U(1):z^2=\det A\}\)
on \(\bigwedge^*\C^6\) is given by \(z^{-1}\bigwedge^* A\) \cite{tgM}.
Consequently,
\[
 \begin{aligned}
 L_j&=(J^3 D_0)^{-1}\otimes\lambda^j L
      =J^{j-3}\otimes D_0^{-1}\otimes\lambda^j V,\qquad 0\leq j\leq6,\\
 c(S^+)&=\bigoplus_{j\ {\rm even}} L_j,\qquad
 c(S^-)=\bigoplus_{j\ {\rm odd}} L_j .
 \end{aligned}
\]
The quaternionic structure is antilinear and commutes with the lifted
circle action on \(J\). Thus it interchanges the weight spaces \(L_j,L_{6-j}\)
of weights \(j-3,3-j\). For \(j<3\), \(L_j\oplus L_{6-j}\) represents
\(q(L_j)\). On \(L_3\) the circle acts trivially, so its quaternionic
transition functions depend only on \(V,D_0\) over \(T\).

Let \(i:T\to Y,\ t\mapsto(t,z_0)\), and let \(\rho:Y\to T\) be the
projection. Since \(\dim T\leq12\), \(c_6(V)=0\) gives a nowhere-zero section of \(V\), so
\(i^*e=0\). Let \(y=J-1\). Since \(y^2=0\) and the term \(L_3\)
cancels upon subtracting the pullback from the slice, we have
\[
 \begin{aligned}
 \pm(e-\rho^*i^*e)
 &=q\left(D_0^{-1}\sum_{j=0}^2(-1)^j(J^{j-3}-1)\lambda^jV\right)\\
 &=q\bigl(yD_0^{-1}(-3+2V-\lambda^2V)\bigr)\in2\KSp^0(Y).
 \end{aligned}
\]
Write \(e=2a\). For the Chern roots \(u_j\) of \(L\), we obtain
\[
 \ch(c(e))=\pm\exp(-c_1(L)/2)\prod_{j=1}^6(1-e^{u_j})=0
\]
as \(c_6(L)=0\). Since \(K^0(Y)\) is torsion-free and \(qc=2\), we have
\(2c(a)=c(e)=0\), whence \(c(a)=0\) and \(e=qc(a)=0\).
By injectivity and \eqref{eq:detect}, one has  \(V\cong\eps^2\oplus C\).
Consequently \([C]=[V]-2=[W]-[E]\).
\end{proof}

\subsection{A filtration for two bundles on a torus}

For a pair of ranks \(P'\) and \(N'=P'+r\), the Thom isomorphism
and the projective bundle formula give, naturally in the base \(Z\),
\begin{equation}\label{eq:thom-group}
 H^i(B(U,V);\F_p)\cong
 \bigoplus_{j=0}^{P'-1} H^{i+2N'-2j}(Z;\F_p).
\end{equation}
For \(i\geq0\) the least degree on the right is \(i+2r+2\).
This accounts for the degree in the following lemma.

\begin{lemma}\label{lem:filter}
Let \(T_p\) be a torus of dimension \(D_p\leq4r\) and \(U_p,V_p\)
bundles on \(T_p\) of ranks \(P'\geq4r\) and \(N'=P'+r\), where \(r>0\).
Suppose that for some integral basis \(x_1,\ldots,x_{D_p}\) of
\(H^1(T_p;\Z)\), both Chern characters modulo \(p\) belong to
\((\bar x_1)\). Set \(\ell=\lfloor(r+1)/(p+1)\rfloor\).
There are finite CW complexes and maps
\[
 T_p\xrightarrow{\varphi}Z_0\subseteq Z_1\subseteq\cdots\subseteq Z_\ell
\]
such that \(Z_0\) has only even cells, \(U_p,V_p\) are pullbacks
of bundles on \(Z_\ell\), and the inclusions \(\iota_s:Z_s\hookrightarrow Z_{s+1}\)
satisfy
\begin{equation}\label{eq:ii-filter}
 \iota_s^*:H^j(Z_{s+1};\F_p)\longrightarrow H^j(Z_s;\F_p)
 \quad\text{is zero for }j\geq2r+2,\quad 0\leq s<\ell.
\end{equation}
\end{lemma}
\begin{proof}
Write
\[
 \ch(U_p)=P'+\sum_{i\in I_U}a_i x_{I_i},\qquad
 \ch(V_p)=N'+\sum_{i\in I_V}a_i x_{I_i},
\]
using disjoint index sets \(I_U,I_V\). Here \(a_i\in\Z\setminus\{0\}\),
\(x_I\) is the ordered product of the \(x_j\) for \(j\in I\), and
\(|I_i|=2j_i>0\). Put
\[
 \ell_i=v_p(a_i)+\left\lfloor\frac{j_i}{p+1}\right\rfloor,\qquad
 \mathcal D=\{\sigma\subseteq I_U\cup I_V:
       I_i\cap I_{i'}=\varnothing\text{ for distinct }i,i'\in\sigma\}.
\]
Since \(p\nmid a_i\) implies \(1\in I_i\), we have
\(\#\{i\in\sigma:p\nmid a_i\}\leq1\) for \(\sigma\in\mathcal D\).
Hence for \(\varnothing\ne\sigma\in\mathcal D\),
\[
 \sum_{i\in\sigma}\ell_i
 \geq|\sigma|-1+\sum_{i\in\sigma}\left\lfloor\frac{j_i}{p+1}\right\rfloor
 \geq\left\lfloor\frac{\sum_{i\in\sigma}j_i}{p+1}\right\rfloor .
\]

Let \(u_j\in\widetilde K^0(S^{2j})\) be the Bott generator with
\(\ch(u_j)\) the chosen generator of \(H^{2j}(S^{2j};\Z)\).
Write \(j_i=(p+1)b_i+c_i,\ 0\leq c_i\leq p\) and \(v_i=v_p(a_i)\).
Consider the sequence of based cellular maps
\[
 S^{2j_i}=X_{i,0}\xrightarrow{f_{i,1}}\cdots\xrightarrow{f_{i,\ell_i}}
 X_{i,\ell_i}=(BU^{(2p+2)})^{\wedge b_i}\wedge S^{2c_i}.
\]
The first \(v_i\) maps have degree \(p\) on \(S^{2j_i}\).
In \(S^{2j_i}=(S^{2p+2})^{\wedge b_i}\wedge S^{2c_i}\), apply a cellular
representative \(S^{2p+2}\to BU^{(2p+2)}\) of \(u_{p+1}\) to one of
the first \(b_i\) factors at a time. Denoting by \(w\) the reduced universal
class on this skeleton of \(BU\), we have
\[
 w_i=\frac{a_i}{p^{v_i}}w^{\boxtimes b_i}\boxtimes u_{c_i}
 \in\widetilde K^0(X_{i,\ell_i}),\qquad
 (f_{i,\ell_i}\circ\cdots\circ f_{i,1})^*w_i=a_i u_{j_i},
\]
where factors with exponent or index zero are omitted and the empty
composite is the identity. Each \(X_{i,n}\) has one vertex, only even
cells and dimension at most \(2j_i\). The inclusion
\(BU^{(2p+2)}\subseteq BU\) induces a cohomology isomorphism through
degree \(2p+2\) since \(BU\) has only even cells. Products of positive
classes pull back to zero on \(S^{2p+2}\), and
\[
 c_{p+1}(u_{p+1})=(-1)^p p!\,\ch_{p+1}(u_{p+1})\equiv0\pmod p.
\]
By the K\"unneth formula, \(\widetilde H^*(f_{i,n};\F_p)=0\) for all \(i,n\).

Let \(M_i(n)\) be the union of the first \(n\) mapping cylinders
with the basepoint interval collapsed, \(M_i(0)=X_{i,0}\). Set
\[
 Z_s=\bigcup_{\substack{\sigma\in\mathcal D,\ 0\leq n_i\leq\ell_i\\
                   \sum_{i\in\sigma}n_i\leq s}}
 \left(\prod_{i\in\sigma}M_i(n_i)\times
             \prod_{i\notin\sigma}\{*\}\right)
 \subseteq\prod_i M_i(\ell_i).
\]
Then \(Z_0\) has only even cells. Identify \(T_p\) with
\(\prod_{j=1}^{D_p}S^1_j\) by the chosen basis. For each \(j\), choose
open arcs \(O_{ij}\subset S^1_j\), \(i\) with \(j\in I_i\), having
pairwise disjoint closures. Put \(O_i=\prod_{j\in I_i}O_{ij}\).
Composing the coordinate projection with the quotient map, we obtain
\[
 \varphi_i:T_p\longrightarrow T_{I_i}=\prod_{j\in I_i}S^1_j
 \longrightarrow T_{I_i}/(T_{I_i}\setminus O_i)\cong S^{2j_i},
 \qquad \ch(\varphi_i^*u_{j_i})=x_{I_i},
\]
with the appropriate orientation. For \(i\ne i'\) and
\(I_i\cap I_{i'}\ne\varnothing\), we have
\(\varphi_i^{-1}(S^{2j_i}\setminus\{*\})\cap
\varphi_{i'}^{-1}(S^{2j_{i'}}\setminus\{*\})=\varnothing\).
Thus \(\varphi=(\varphi_i)_i:T_p\to Z_0\) is well defined.

Let \(\psi:T_p\to Z_\ell\) be the composite and define
\[
 \rho_i:Z_\ell\hookrightarrow\prod_j M_j(\ell_j)
 \xrightarrow{\operatorname{pr}_i} M_i(\ell_i)
 \longrightarrow X_{i,\ell_i},
\]
where the last arrow retracts the full telescope onto its last space.
Then \(\psi^*\rho_i^*w_i=a_i\varphi_i^*u_{j_i}\). It follows that
\[
 [U_p]=\psi^*\left(P'+\sum_{i\in I_U}\rho_i^*w_i\right),\qquad
 [V_p]=\psi^*\left(N'+\sum_{i\in I_V}\rho_i^*w_i\right)
\]
by injectivity of \(\ch\) on \(T_p\). Since
\[
 \dim Z_\ell\leq\max_{\sigma\in\mathcal D}
 \sum_{i\in\sigma}(2j_i+1)\leq 3D_p/2\leq6r<2P'\leq2N',
\]
the two classes in parentheses are represented by bundles
\(\widetilde U,\widetilde V\) on \(Z_\ell\), with
\(\psi^*\widetilde U\cong U_p,\ \psi^*\widetilde V\cong V_p\).

We now prove \eqref{eq:ii-filter}. Take cellular chains over \(\F_p\)
and assign level \(n\) to the positive-dimensional cells of \(X_{i,n}\) and the prisms
joining \(X_{i,n-1}\) to \(X_{i,n}\). Since the cellular differentials
on the \(X_{i,n}\) vanish, \((f_{i,n})_\#=0\) on reduced chains.
For each positive-dimensional cell \(x\) of \(X_{i,n-1}\) and its
suitably oriented prism \(y_x\),
\[
 \partial x=0,\qquad\partial y_x=x-(f_{i,n})_\#x=x .
\]
Hence \(\widetilde C_*(M_i(\ell_i);\F_p)\) is the direct sum of
the complexes \(\F_p y_x\xrightarrow{\partial}\F_p x\) and the
one-term complexes given by the positive-dimensional cells of
\(X_{i,\ell_i}\). Splitting off the vertices, we obtain
\[
 \widetilde C_*(Z_s;\F_p)=
 \bigoplus_{\varnothing\ne\sigma\in\mathcal D}
 \left(\bigotimes_{i\in\sigma}\widetilde C_*(M_i(\ell_i);\F_p)
 \right)_{\text{total level}\,\leq s}.
\]
In each tensor summand containing a two-term complex, fix one such
factor, say the \(i\)-th. Set \(h(x)=y_x,\ h(y_x)=0\) on this factor and
\[
 H(z_1\otimes\cdots\otimes z_k)
 =(-1)^{\sum_{j<i}\deg z_j}\,
 z_1\otimes\cdots\otimes h(z_i)\otimes\cdots\otimes z_k .
\]
Since \(H\) increases the total level by at most one, on this summand
\[
 \partial H+H\partial=(\iota_s)_\#:C_*^{\leq s}\longrightarrow C_*^{\leq s+1}.
\]
For a tensor \(z\) of cells from the one-term complexes,
\[
 2r+2\leq\deg z\leq2\sum_{i\in\sigma}j_i
 \ \Longrightarrow\
 \sum_{i\in\sigma}\ell_i\geq
 \left\lfloor\frac{\sum_{i\in\sigma}j_i}{p+1}\right\rfloor\geq\ell.
\]
Thus no such \(z\) occurs in these degrees at level \(s<\ell\).
This proves \eqref{eq:ii-filter} by duality.
\end{proof}

\subsection{A vanishing lemma for stable maps}

\begin{lemma}\label{lem:adams}
Let \(p\) be a prime and \(r,b,d\) positive integers with \(r\ne4\), \(p^b\mid r\),
\(1\leq d\leq2b-2\) and \(\ell=\lfloor(r+1)/(p+1)\rfloor\).
Suppose that a map of spectra admits a factorization
\[
 x:B\longrightarrow B_0\xrightarrow{b_1}B_1
 \longrightarrow\cdots\xrightarrow{b_\ell} B_\ell
 \longrightarrow \Sph_{(p)} ,
\]
where \(B\) is a finite CW spectrum of dimension at most \(d\)
and \(H^0(B;\Z_{(p)})\) is torsion-free.
Suppose \(H^{\rm odd}(B_0;\F_p)=0\) and
\(b_j^*:H^i(B_j;\F_p)\to H^i(B_{j-1};\F_p)\) is zero for \(i\geq0\)
and \(1\leq j\leq\ell\). If the image of \(x\) in \(H^0(B;\Z_{(p)})\)
is zero, then \(x=0\).
\end{lemma}

\begin{proof}
Write \(H^*(-)=H^*(-;\F_p)\) and let \(\A_p\) be the Steenrod algebra.
Write \(e_{s,i}=\dim_{\F_p}\Ext_{\A_p}^{s,s+i}(\F_p,\F_p)\).
For \(1\leq i\leq d\) we have
\begin{equation}\label{eq:ii-ext}
 e_{\ell,i}=0\quad(i\text{ even}),\qquad e_{s,i}=0\quad(s>\ell).
\end{equation}
Indeed, by \cite[Proposition~3.3]{tgM}, one has \(e_{s,i}=0\) for
\(0<i<L_p(s)\), where
\[
 L_2(s)=2s-3,\qquad L_p(s)=(2p-2)s-2\quad(p>2).
\]
As \(d>0\), we have \(b\geq2\). From \(p^b\mid r\) we obtain
\[
 \ell\geq\left\lfloor\frac{p^b+1}{p+1}\right\rfloor
 \geq\begin{cases}
 b,&p\geq3,\ b\geq2,\\
 b+1,&p=2,\ b\geq4,
 \end{cases}
\]
the last inequalities following by induction on \(b\).
In both cases \(d\leq2b-2<L_p(\ell)\). For \(p=2,\ b=2,3\),
\(r\ne4\) gives \(r\geq8\). Hence \(\ell\geq3,\ d\leq4<L_2(4)\).
If \(\ell=3\), the remaining values are
\[
 (e_{3,1},e_{3,2},e_{3,3},e_{3,4})=(0,0,1,0)
\]
by the minimal resolution in \cite[Chapter~2]{tgH}. This proves
\eqref{eq:ii-ext}.
For \(p=2,\ r=4,\ d=2\), one would have \(\ell=1\) and \(e_{2,2}=1\)
by the same resolution.

Take a minimal mod \(p\) Adams resolution of \(\Sph_{(p)}\)
as in the proof of \cite[ Proposition~3.2]{tgM}. With \(A_0=\Sph_{(p)}\),
its fiber sequences are
\[
 A_{s+1}\xrightarrow{j_s}A_s\xrightarrow{a_s}R_s,\qquad
 R_s=\bigvee_{i\geq0}(\Sigma^i H\F_p)^{\vee e_{s,i}} .
\]
Here \(a_s^*:H^*R_s\to H^*A_s\) is a minimal free cover.
In particular \(j_s^*=0\). The wedges are degreewise finite
and equivalent to the corresponding products. We have \(e_{s,0}=1\)
by discussion preceding \cite[Proposition~3.3]{tgM}.

Let \(J_s:A_s\to A_0\) denote the composite. We first check that
\[
 \pi_i A_s=0\quad(i<0),\qquad
 (J_s)_*:\pi_0 A_s\xrightarrow{\cong}p^s\Z_{(p)}.
\]
Each \(\pi_0 A_s\) is finitely generated over \(\Z_{(p)}\) and has
rank one, by the fiber sequences. If \(A_s\) is connective, then
\(\Hom(\pi_0 A_s,\F_p)=H^0 A_s=\F_p\), generated by the degree-zero
component of \(a_s\). Thus \(\pi_0 A_s\cong\Z_{(p)}\) and
\(\pi_0 a_s\) is onto. Starting with \(A_0\), this proves connectivity
by induction. It also shows that \((j_s)_*\) maps \(\pi_0 A_{s+1}\)
isomorphically onto \(p\pi_0 A_s\).

Normalize the zeroth Postnikov projection \(q_s:A_s\to H\Z_{(p)}\)
by sending the generator over \(p^s\) to \(1\). Then \(q_0J_s=p^s q_s\).
Consequently every lift \(x_s:B\to A_s\) of \(x\) satisfies
\[
 p^s q_sx_s=q_0x=0\quad\Longrightarrow\quad q_sx_s=0
 \quad\text{in }H^0(B;\Z_{(p)}).
\]
The degree-zero component of \(a_s\) is reduction of \(q_s\) modulo \(p\)
up to a unit. Thus this component of \(a_sx_s\) vanishes.

Starting with the last map \(u_0:B_\ell\to A_0\) in the factorization,
we obtain lifts
\[
 u_s:B_{\ell-s}\to A_s,\qquad j_su_{s+1}=u_s b_{\ell-s}
 \quad(0\leq s<\ell),
\]
since \(a_s u_s b_{\ell-s}=0\) by the hypothesis on \(b_{\ell-s}^*\).
Put \(x_\ell:B\to B_0\xrightarrow{u_\ell}A_\ell\).
The components of \(a_\ell x_\ell\) in positive odd degrees factor
through \(H^{\rm odd}(B_0)=0\). Those in positive even degrees
vanish by \eqref{eq:ii-ext} and \(\dim B\leq d\).
Hence \(x_\ell\) lifts to \(A_{\ell+1}\).
For \(s>\ell\), \eqref{eq:ii-ext} leaves only the degree-zero
component through degree \(d\), so the lifts continue for all \(s\).

To see that \(x=0\), fix \(n\geq1\) and set
\(M_n=\operatorname{cofib}(p^n:\Sph_{(p)}\to\Sph_{(p)})\).
By Serre's finiteness theorem the homotopy groups of \(M_n\) are
finite \(p\)-groups. Refine the Postnikov tower of \(\tau_{\leq d}M_n\)
using composition series of these groups. This expresses \(\tau_{\leq d}M_n\)
as a finite succession of extensions of suspensions of \(H\F_p\).
If \(Y\) is built from \(k\) such factors,
every map \(A_s\to Y\) becomes zero on precomposition with
\(A_{s+k}\to A_s\). Indeed, \(j_s^*=0\) proves this for one factor.
For a fiber sequence \(Y'\to Y\to\Sigma^iH\F_p\), precomposition with
\(j_s\) gives a lift to \(Y'\), and induction applies.
Apply this to \(A_0\to M_n\to\tau_{\leq d}M_n\).
Since \(x\) lifts to every \(A_s\), its image in
\([B,\tau_{\leq d}M_n]\) is zero. As \(\dim B\leq d\), the map
\([B,M_n]\to[B,\tau_{\leq d}M_n]\) is an isomorphism. By exactness,
\[
 x\in\bigcap_{n\geq1}p^n[B,\Sph_{(p)}]=0 ,
\]
since \(B\) is finite and \([B,\Sph_{(p)}]\) is finitely generated
over \(\Z_{(p)}\).
\end{proof}

\subsection{The remaining rank differences}\label{app:general}

\begin{proof}[Proof of Proposition~\ref{prop:torus-complement} for \(r\ne4\)]
Set \(m=4r\) and
\[
 U=E^{\oplus m},\qquad V=W\oplus E^{\oplus(m-1)},\qquad
 P'=\rank U=mP,\qquad N'=\rank V=P'+r.
\]
Then \([V]-[U]=[W]-[E]\) and \(P'\geq4r\), as required in
Lemma~\ref{lem:filter}. Since \(D\leq4r\), it suffices by
\eqref{eq:detect} to prove \(e(U,V)=0\).
As \(B(U,V)\) is finite, we have
\[
 [B(U,V),\Sph]_{(p)}\cong[B(U,V),\Sph_{(p)}]
\]
for each prime \(p\). Fix \(p\) and choose \(c\geq1\), \(p\nmid c\),
annihilating the prime-to-\(p\) part of \(H\). For \(f:T\to T,\ x\mapsto cx\),
\(f^*|_{H^j(T;\F_p)}=c^j\id\). By the projective bundle formula and
the Thom isomorphism, \(B(f^*U,f^*V)\to B(U,V)\) induces an isomorphism
on mod \(p\) cohomology. Thus it is a \(p\)-local equivalence. Indeed,
the first nonzero \(p\)-local homotopy group of the finite cofiber,
if any, would give nonzero mod \(p\) cohomology by finite generation
and the stable Hurewicz theorem.

Replacing \((\alpha,\beta)\) by \((c^2\alpha,c^2\beta)\) leaves
\(\ker\delta\) unchanged and replaces \(H\) by \(c^2H\), its \(p\)-primary
subgroup. Applying Proposition~\ref{prop:reduction} to \(f^*E,f^*W\),
we obtain a projection \(g:T\to T_p\) with a section, a line bundle
\(M\) on \(T\) and bundles \(E_p,W_p\) on \(T_p\) such that
\[
 \begin{aligned}
 f^*E&\cong M\otimes g^*E_p,& f^*W&\cong M\otimes g^*W_p,\\
 f^*U&\cong M\otimes g^*U_p,& f^*V&\cong M\otimes g^*V_p,
 \end{aligned}
\]
where \(U_p=E_p^{\oplus m}\) and \(V_p=W_p\oplus E_p^{\oplus(m-1)}\).
Thus \(f^*e(U,V)=g^*e(U_p,V_p)\) under the identification of
Remark~\ref{rmk:tensor line euler}. The reduction preserves the height \(t\)
and the \(p\)-primary subgroup \(c^2H\), since the discarded directions
give zero rows after the twist. We write
\[
 D_p=\dim T_p=2t+h_p,\qquad b=\lceil h_p/2\rceil,\qquad
 d=D_p-2r-2\leq h_p-2\leq2b-2,\qquad p^b\mid r .
\]
Write \(\alpha_p,\beta_p\) for the slopes of \(E_p,W_p\) and
\(\delta_p=\beta_p-\alpha_p\). Since \(g\) has a section and
\(g^*\delta_p=c^2\delta\), we have \(\delta_p^{r+1}=0\).
On \(\pi:\PP(U_p)\to T_p\), set \(z=c_1(\CL^*)+\pi^*\alpha_p\).
As in Proposition~\ref{prop:euler chern}\textup{(i)}, \(z^{P'}=0\) and
\[
 c_{N'}(\CL^*\otimes\pi^*V_p)
 =z^{(m-1)P}(z+\pi^*\delta_p)^N
 =\sum_{j=0}^{r}\binom{N}{j}z^{P'+r-j}\pi^*\delta_p^j=0.
\]
This equality holds integrally since \(H^*(\PP(U_p);\Z)\) is torsion-free.
Set \(B=B(U_p,V_p)\). Thus \(H^0(B;\Z)\) is torsion-free and
the image of \(e(U_p,V_p)\) in this group is zero.
If \(d\leq0\), this gives \(e(U_p,V_p)=0\), since
\(\dim B\leq d\) and \(\pi_i\operatorname{fib}(\Sph\to H\Z)=0\)
for \(i\leq0\).

Suppose \(d>0\). Then \(h_p\geq3\). Applying Lemma~\ref{lem:common} to \(E_p,W_p\), both \(\ch(U_p)\) and \(\ch(V_p)\) modulo
\(p\) are divisible by the same \(\bar x_1\). Apply Lemma~\ref{lem:filter}
to \(U_p,V_p\) and write \(\widetilde U,\widetilde V\) for the resulting
bundles on \(Z_\ell\). Set \(B_s=B(\widetilde U|_{Z_s},\widetilde V|_{Z_s})\).
By naturality, \(e(U_p,V_p)_{(p)}\) factors as
\[
 B\longrightarrow B_0\longrightarrow\cdots\longrightarrow B_\ell
 \xrightarrow{e(\widetilde U,\widetilde V)_{(p)}}\Sph_{(p)} .
\]
It follows from \eqref{eq:thom-group} that \(H^{\rm odd}(B_0;\F_p)=0\) and
\eqref{eq:ii-filter} implies \(H^i(B_{s+1};\F_p)\to H^i(B_s;\F_p)\)
zero for \(i\geq0\). Lemma~\ref{lem:adams} now shows
\(e(U_p,V_p)_{(p)}=0\).

Since \(f^*\) is a \(p\)-local isomorphism and
\(f^*e(U,V)=g^*e(U_p,V_p)\), we have \(e(U,V)_{(p)}=0\)
for every prime \(p\). Hence \(e(U,V)=0\).
By \eqref{eq:detect}, \(V\cong U\oplus C\) for a bundle \(C\) of
rank \(r\), and \([C]=[V]-[U]=[W]-[E]\).
\end{proof}
\endgroup
\addtocontents{toc}{\protect\setcounter{tocdepth}{2}}

\section*{Acknowledgement}
During  the development of this work, the authors used ChatGPT 6 and 6.2 Astra for searching necessary references, examining mathematical arguments, and language editing.  The authors have checked and substantially revised all mathematical arguments generated by AI and take full responsibility for the final version.


\begin{thebibliography}{100}
\bibitem{tgAK}
G. Angelini-Knoll, C. Ausoni and J. Rognes,
\emph{Algebraic \(K\)-theory of real topological \(K\)-theory},
arXiv:2309.11463v4, 2026.

\bibitem{AE}
A. Austad and U. Enstad,
\emph{Heisenberg modules as function spaces},
J. Fourier Anal. Appl. \textbf{26} (2020), article~24.


\bibitem{AL}
A. Austad and F. Luef,
\emph{Modulation spaces as a smooth structure in noncommutative geometry},
Banach J. Math. Anal. \textbf{15} (2021), article~35.


\bibitem{BEV}
E. B\'edos, U. Enstad and J. T. van Velthoven,
\emph{Smooth lattice orbits of nilpotent groups and strict comparison of projections},
J. Funct. Anal. \textbf{283} (2022), article~109572.


\bibitem{B01}
R. Balan, \emph{Topological obstructions to localization results},
Proc. SPIE \textbf{4478} (2001).


\bibitem{B04}
B. Bekka, \emph{Square integrable representations, von Neumann algebras
and an application to Gabor analysis}, J. Fourier Anal. Appl.
\textbf{10} (2004), 325--349.

\bibitem{CP}
A. Caragea and G. Pfander, \emph{Schwartz-class Gabor windows and the
Balian--Low classification}, arXiv:2609.06255v3, 2026.


\bibitem{C}
R.L. Cohen, \emph{The Topology of Fiber Bundles},
lecture notes, Stanford University, 1998.

\bibitem{CJ}
M. C. Crabb and I. M. James,
\emph{Fibrewise Homotopy Theory},
Springer Monographs in Mathematics, Springer, 1998.
Part II, Proposition 4.16(a), p.~185.



\bibitem{CR}
M. C. Crabb and A. A. Ranicki,
\emph{The Geometric Hopf Invariant and Surgery Theory},
Springer Monographs in Mathematics, Springer, 2017.



\bibitem{DLT}
J.~de Dios Pont, L.~Liehr and M.~A.~Taylor, \emph{On the existence problem
of regular Gabor frames}, arXiv 2606.25052v1, 2026.

\bibitem{ER}
S. Echterhoff and J. Rosenberg,
\emph{Fine structure of the Mackey machine for actions of abelian groups
with constant Mackey obstruction},
Pacific J. Math. \textbf{170} (1995), no. 1, 17--52.

\bibitem{E20}
U. Enstad,
\emph{The Balian--Low theorem for locally compact abelian groups and vector bundles},
J. Math. Pures Appl. \textbf{139} (2020), 143--176.



\bibitem{E22}
U. Enstad, \emph{The density theorem for projective representations via
twisted group von Neumann algebras}, J. Math. Anal. Appl.
\textbf{511} (2022), 126072.


\bibitem{EJLO}
U. Enstad, M. S. Jakobsen, F. Luef and T. Omland,
\emph{Deformations and Balian--Low theorems for Gabor frames on the adeles},
Advances in Mathematics \textbf{410} (2022), 108771.


\bibitem{ETV}
U. Enstad, H. Thiel and E. Vilalta,
\emph{Criteria for the Existence of Schwartz Gabor Frames Over Rational Lattices},
Int. Math. Res. Not. IMRN 2025 (2025), no. 5, rnaf038.


\bibitem{EV}
U. Enstad and E. Vilalta,
\emph{$\mathcal Z$-stability of twisted group $C^*$-algebras of nilpotent groups},
arXiv:2503.18088, 2025


\bibitem{tgEH}
J.-H. Eschenburg and B. Hanke,
\emph{Bott--Thom isomorphism, Hopf bundles and Morse theory},
S\~ao Paulo J. Math. Sci. \textbf{15} (2021), 127--174.

\bibitem{F}H. G. Feichtinger. On a new Segal algebra. \textit{Monatsh. Math.} \textbf{92} (1981), 269–289.

\bibitem{Gayral}
V. Gayral, J.-H. Jureit, T. Krajewski and R. Wulkenhaar,
\emph{Quantum field theory on projective modules},
J. Noncommut. Geom. \textbf{1} (2007), no. 4, 431--496.


\bibitem{Gro01}
K. Gr\"ochenig, \emph{Foundations of Time-Frequency Analysis},
Applied and Numerical Harmonic Analysis, Birkh\"auser, Boston, 2001.


\bibitem{Gro11}
K. Gr\"ochenig, \emph{Multivariate Gabor frames and sampling of entire
functions of several variables}, Appl. Comput. Harmon. Anal.
\textbf{31} (2011), 218--227.


\bibitem{HAT}
A. Hatcher, \emph{Algebraic Topology}, Cambridge University Press, 2002.

\bibitem{HVBK}
A. Hatcher, \emph{Vector Bundles and K-Theory}, version 2.2 unpublished manuscript, Cornell University, 2017, Available at https://pi.math.cornell.edu/~hatcher/VBKT/VBpage.html.

\bibitem{tgH}
A. Hatcher,
\emph{Spectral Sequences in Algebraic Topology}, Unpublished book manuscript, Cornell University. Available at: http://www.math.cornell.edu/~hatcher/SSAT/SSATPage.html.

\bibitem{HM}
K. H. Hofmann and P. S. Mostert,
\emph{The cohomology of compact abelian groups},
Bull. Amer. Math. Soc. \textbf{74} (1968), 975--978.


\bibitem{J}
M.S. Jakobsen, On a (no longer) new Segal algebra: a review of the Feichtinger algebra, J. Fourier
Anal. Appl. 24 (6) (2018) 1579–1660.


\bibitem{JakobsenLemvig}
M. S. Jakobsen and J. Lemvig,
\emph{Co-compact Gabor systems on locally compact abelian groups},
J. Fourier Anal. Appl. \textbf{22} (2016), no.~1, 36--70.

\bibitem{JL}
M. S. Jakobsen and F. Luef,
\emph{Duality of Gabor frames and Heisenberg modules},
J. Noncommut. Geom. \textbf{14} (2020), no. 4, 1445--1500.


\bibitem{KSS}
J. R. Klein, C. L. Schochet, and S. B. Smith, Continuous trace $C^*$-algebras, gauge groups and rationalization, J. Topol. Anal. 1 (2009), no. 3, 261–288.

\bibitem{K}S. Kobayashi, Differential Geometry of Complex Vector Bundles, Publications of the Mathematical Society of Japan, vol. 15, Iwanami Shoten, Tokyo, and Princeton University Press, Princeton, NJ, 1987.


\bibitem{tgM}
H. B. Lawson, Jr. and M.-L. Michelsohn, \emph{Spin Geometry},
Princeton University Press, Princeton, NJ, 1989.

\bibitem{LMZ} R. Liu, X. Ma, and Y. Zheng. Full Gabor frames, its existence problem, and a
non-uniform Balian-low type theorem. arXiv preprint arXiv:2606.19800, 2026.

\bibitem{Luef}
F. Luef,
\emph{Projective modules over noncommutative tori are multi-window Gabor
frames for modulation spaces}, J. Funct. Anal. \textbf{257} (2009), 1921--1946.


\bibitem{MS}
J.P. May and J. Sigurdsson,
\emph{Parametrized Homotopy Theory},
Mathematical Surveys and Monographs, vol. 132,
American Mathematical Society, Providence, RI, 2006.

\bibitem{M}
J. C. Moore,
\emph{The double suspension and $p$-primary components of the homotopy
groups of spheres},
Bol. Soc. Mat. Mexicana (2) \textbf{1} (1956), 28--37.



\bibitem{RW}
I. Raeburn and D. P. Williams,
\emph{Morita Equivalence and Continuous-Trace $C^*$-Algebras},
Mathematical Surveys and Monographs \textbf{60}, Amer. Math. Soc., 1998.


\bibitem{Rieffel}
M.~A.~Rieffel, \emph{Projective modules over higher-dimensional
non-commutative tori}, Canad. J. Math. \textbf{40} (1988), 257--338.


\bibitem{Schochet}
C. L. Schochet,
\emph{The Dixmier--Douady invariant for dummies},
Notices Amer. Math. Soc. \textbf{56} (2009), 809--816.

\bibitem{TXL}
J.-L. Tu, P. Xu and C. Laurent-Gengoux,
\emph{Twisted $K$-theory of differentiable stacks},
Ann. Sci. \'Ecole Norm. Sup. \textbf{37} (2004), 841--910.


\bibitem{W}
C. T. C. Wall, \emph{Differential Topology},
Cambridge Studies in Advanced Mathematics, vol. 156,
Cambridge University Press, Cambridge, 2016.

\end{thebibliography}
\end{document}